\documentclass[11pt]{amsart}
\usepackage{amsmath,amssymb,amsthm,mathtools}
\usepackage{enumitem,booktabs,longtable,array,microtype}
\usepackage[hidelinks]{hyperref}
\hypersetup{pdftitle={Nonvarying and varying strata of Abelian differentials},pdfauthor={Dawei Chen}}
\usepackage[margin=1.06in]{geometry}
\setlist[enumerate]{font=\normalfont}
\numberwithin{equation}{section}
\newtheorem{theorem}{Theorem}[section]
\newtheorem{proposition}[theorem]{Proposition}
\newtheorem{lemma}[theorem]{Lemma}
\newtheorem{corollary}[theorem]{Corollary}

\theoremstyle{definition}

\theoremstyle{remark}
\newtheorem{remark}[theorem]{Remark}

\newcommand{\carea}{c_{\mathrm{area}}}
\newcommand{\Hm}{\mathcal H}

\newcommand{\Q}{\mathbb Q}
\newcommand{\Z}{\mathbb Z}
\newcommand{\Sym}{\mathfrak S}

\newcommand{\sig}{\sigma}

\newcommand{\hyp}{\mathrm{hyp}}
\newcommand{\nonhyp}{\mathrm{nonhyp}}

\newcommand{\OO}{\mathcal O}
\newcommand{\Spec}{\operatorname{Spec}}
\newcommand{\Proj}{\operatorname{Proj}}
\newcommand{\Cl}{\operatorname{Cl}}
\newcommand{\Res}{\operatorname{Res}}
\newcommand{\length}{\operatorname{length}}
\newcommand{\proofstep}[1]{\par\addvspace{.65\baselineskip}\noindent\textbf{#1}\par\nobreak\smallskip}
\title[Nonvarying and varying strata]{Nonvarying and varying strata of Abelian differentials}
\makeatletter
\def\@settitle{\begin{center}%
  \baselineskip14\p@\relax
  \bfseries\uppercasenonmath\@title\@title\par
  \vspace{4pt}%
  {\normalfont\small\itshape A nonvarying quest in a varying world\par}%
  \end{center}}
\makeatother
\author{Dawei Chen}
\address{Department of Mathematics, Boston College, Chestnut Hill, MA 02467, USA}
\email{dawei.chen@bc.edu}
\date{December 23, 2026}
\begin{document}
\begin{abstract}
A stratum of Abelian differentials is nonvarying if all Teichm\"uller curves in it have the same area
Siegel--Veech constant. This nonvarying phenomenon holds for a
number of strata in low genus and for hyperelliptic strata in arbitrary genus. Here we complete the classification by showing that
for $g\ge6$ every nonhyperelliptic stratum is varying. Moreover, we show
that every varying stratum admits a quasimodular counting space of dimension at least two, a nontrivial tautological class, and nonisomorphic Gorenstein singularities with
$\mathbb G_m$-action. Consequently, our results unify the descriptions of nonvarying strata
from the perspectives of Teichm\"uller dynamics, quasimodular forms, tautological rings, and singularity theory. We also show that in every genus $g\ge5$ there exist varying strata admitting non-tautological divisor classes and having Picard rank at least two.
\end{abstract}
\maketitle

\makeatletter
\newcommand{\hidebackmatterpages}{\def\@tocpagenum##1{\hss}}
\makeatother
\setcounter{tocdepth}{1}
\tableofcontents

\section{Introduction}\label{sec:intro}

This paper continues the study of strata of Abelian differentials
begun in joint work with M\"oller \cite{CM12, CM14} and developed
further by Yu and Zuo \cite{YZ13} and in joint work with Yu
\cite{CY26}. We investigate and unify a phenomenon of variation from the
viewpoints of Teichm\"uller dynamics, quasimodular forms, tautological rings, and singularity theory.

\subsection{Background and terminology}
A holomorphic Abelian differential on a Riemann surface determines a
\emph{translation structure} away from its zeros. Prescribing the zero orders
defines a stratum of Abelian differentials with \emph{period coordinates} and a natural
$\mathrm{GL}_2^+(\mathbb R)$-action. In particular, closed $\mathrm{GL}_2^+(\mathbb R)$-orbits give
\emph{Teichm\"uller curves}. Additionally, an Abelian differential determines a
canonical divisor on the underlying algebraic curve. These viewpoints connect Teichm\"uller dynamics with the geometry of moduli
spaces of curves. For introductions to strata and their dynamics, see
Zorich \cite{Zor06}, M\"oller \cite{Moller13}, Wright \cite{Wri15},
and Filip \cite{Fil24}; for their algebro-geometric and topological
aspects, see the survey of the author and Yu \cite{CYSurvey26}.

For $g\geq 2$, let $\mu = (m_1,\ldots,m_n)$ be a partition of $2g - 2$ into positive
integers. We denote by $\Hm(\mu)$ the full stratum with labeled zeros,
and by $\Hm(\mu)^\circ$ any one of its connected components, which we
also call a \emph{stratum} when no confusion is caused. By the
classification of Kontsevich--Zorich \cite[Theorems~1 and~2]{KZ03},
connected components of a disconnected stratum are distinguished by the
hyperelliptic structure or by odd or even spin parity. We use the
superscripts $\hyp$, $\nonhyp$, $\mathrm{odd}$, and $\mathrm{even}$
when a particular component needs to be specified.

There are several invariants associated with translation surfaces that can determine intrinsic properties of their $\mathrm{GL}_2^+(\mathbb R)$-orbit closures. Among them, the \emph{area Siegel--Veech constant} $\carea$ measures the growth rates of the number of area-weighted cylinders on translation surfaces; the \emph{sum of Lyapunov exponents} $L$ is the sum of the nonnegative Lyapunov exponents of the Hodge bundle under the Teichm\"uller geodesic flow; and the \emph{slope} $s$ of a Teichm\"uller curve measures the variation of complex structures versus the number of cusps. By Eskin--Kontsevich--Zorich \cite[Theorem~1]{EKZ14}, $\carea$ and $L$ determine each other for every $\mathrm{GL}_2^+(\mathbb R)$-orbit closure. Furthermore, by \cite[Proposition~4.5]{CM12}, $\carea$, $L$, and $s$ determine each other for every Teichm\"uller curve. We therefore discuss these invariants mainly in terms of $\carea$ below.

A stratum of holomorphic Abelian differentials is called \emph{nonvarying} if all Teichm\"uller curves in it have the same area
Siegel--Veech constant, and \emph{varying} otherwise. Following a numerical observation of Kontsevich and Zorich, the author and M\"oller \cite{CM12} showed that
a number of low-genus strata are nonvarying, while hyperelliptic strata were known to be nonvarying in arbitrary genus \cite[Section 2.3]{EKZ14}.
The proof in \cite[Sections 4--7]{CM12} utilizes divisors of Brill--Noether type disjoint from Teichm\"uller curves; a sequel work treats nonvarying strata of
 quadratic differentials \cite{CM14}. Yu and Zuo
obtained the corresponding nonvarying results from Harder--Narasimhan
filtrations of the Hodge bundle \cite{YZ13}. In particular, besides hyperelliptic strata, the varying and nonvarying
strata have already been determined in genera $g\le5$; see
\cite[Theorems~1.1--1.3 and Figures~1--5]{CM12} and \cite{YZ13}.

Based on numerical evidence, one expects that the nonvarying phenomenon terminates for nonhyperelliptic strata in $g\geq 6$. We now justify this expectation and further describe properties of the varying strata.

\subsection{Main results}
Our first main result completes the classification of nonvarying and varying strata for Abelian differentials.
\begin{theorem}[Varying strata]\label{thm:main}
For $g\ge6$, every nonhyperelliptic connected component
$\Hm(\mu)^\circ$ of a stratum of holomorphic Abelian differentials
is varying.
\end{theorem}

The proof is motivated by a comparison of two large-genus limits of area Siegel--Veech constants. Write $\carea(d,\mu)$ for the area Siegel--Veech constant of the Hurwitz space of connected degree-$d$ torus covers with one ramified point of order $m_i$ above each of $n$ distinct labeled branch points (see Section~\ref{sec:hurwitz}). The area Siegel--Veech constant $\carea(\mu)$ of the stratum is recovered from these Hurwitz area Siegel--Veech constants in the large-degree limit by weighted averaging \cite[Proposition~17.1]{CMZ18}. In \emph{minimal degree} $d = b + 1$, where $b = m_1 = \max\{m_i\}_{i = 1}^n$, we obtain the following asymptotic expansion.

\begin{proposition}[Minimal-degree asymptotics]\label{prop:minimal-asymptotics}
Put $A\coloneqq\prod_{i = 2}^n(1 - (m_i + 1)/b)$. As $b\to\infty$,
\begin{equation}\label{eq:minimal-asymptotics}
 \carea(b + 1,\mu) = \frac12 - \frac{3(1 + A)}{\pi^2 b} + O(b^{-2}),
\end{equation}
with an implied constant independent of the signature. The same expansion holds for the Hurwitz area Siegel--Veech constants restricted to each nonhyperelliptic connected component of $\Hm(\mu)$.
\end{proposition}

In comparison, the author with M\"oller, Sauvaget, and Zagier \cite[Theorem~1.5]{CMSZ20} proved that the area Siegel--Veech constant of the full stratum satisfies
\begin{equation}\label{eq:CMSZ-asymptotics}
 \carea(\mu) = \frac12 - \frac1{2(2g - 2 + n)} + O(g^{-2}).
\end{equation}
For a connected full stratum the two expansions explain variation already at the first correction to the common limit $1/2$. For the proof in all genera we compare the lowest weights and the initial coefficients of the Hurwitz generating series.

Theorem~\ref{thm:main} has the following consequences. First, the author and Yu \cite{CY26} associate a \emph{Gorenstein
singularity with $\mathbb G_m$-action} to every holomorphic differential through the construction of a test configuration. For each known nonvarying stratum, the resulting singularity is unique up to isomorphism \cite[Theorem~1.2 and its proof]{CY26}. We establish the converse.

\begin{corollary}[Varying singularities]\label{cor:singularities}
If $\Hm(\mu)^\circ$ is varying, the construction in \cite{CY26} gives at least two nonisomorphic Gorenstein
singularities with $\mathbb G_m$-action for differentials parameterized in
$\Hm(\mu)^\circ$. In particular, this holds for every
nonhyperelliptic component in $g\ge6$.
\end{corollary}

Next, let
$\mathbb P\Hm(\mu)^\circ$ denote a connected component of a
projectivized stratum of holomorphic differentials, and let
\[
 \eta\coloneqq c_1\bigl(\mathcal O_{\mathbb P\Hm(\mu)^\circ}(-1)\bigr),
\]
where $\mathcal O(-1)$ is the tautological line bundle associated with the projectivization. The author \cite{Chen24} showed that $\eta$ is trivial on every known nonvarying stratum. We prove the converse as well.
\begin{corollary}[Varying tautological classes]\label{cor:eta}
If $\Hm(\mu)^\circ$ is varying, then $\eta\ne0$ in $\operatorname{Pic}_{\Q}\bigl(\mathbb P\Hm(\mu)^\circ\bigr)$. In particular, the rational Picard group has positive rank for every
nonhyperelliptic component in genus $g\ge6$.
\end{corollary}

Another manifestation of the nonvarying phenomenon was observed in \cite[Section~17, pp.~1142--1143]{CMZ18}, where the ordinary and Siegel--Veech weighted Hurwitz generating series are proportional for several connected strata in low genus. A related observation for quadratic differentials, including the failure of proportionality for individual graph contributions, appears in \cite[Section~9]{GM20pillow}. Motivated by these observations, we associate to each stratum a \emph{quasimodular counting space $W(\Hm(\mu)^\circ)$}. We take the span of the ordinary Hurwitz series and two contributions to the weighted series, distinguished by Eisenstein factors of weight two and higher, and impose the initial vanishing given by ramification. We explain the construction for the individual components in Appendix~\ref{app:modular}.

\begin{corollary}[Varying quasimodular spaces]\label{cor:modular}
If $\Hm(\mu)^\circ$ is varying, then $\dim_{\Q} W(\Hm(\mu)^\circ)\ge2$. In particular, this holds for every nonhyperelliptic component in genus $g\ge6$.
\end{corollary}

Together with the known nonvarying cases, these results give four equivalent descriptions of nonvarying strata.
\begin{corollary}[Equivalent descriptions of nonvarying strata]\label{cor:equivalence}
For a stratum $\Hm(\mu)^\circ$, the following conditions are equivalent:
\begin{enumerate}
\item All Teichm\"uller curves in $\Hm(\mu)^\circ$ have the same area Siegel--Veech constant.
\item The Gorenstein singularity with $\mathbb G_m$-action associated to $\Hm(\mu)^\circ$ by the construction of \cite{CY26} is unique up to isomorphism.
\item The tautological divisor class $\eta$ vanishes in $\operatorname{Pic}_{\Q}(\mathbb P\Hm(\mu)^\circ)$.
\item The quasimodular space $W(\Hm(\mu)^\circ)$ is one-dimensional.
\end{enumerate}
\end{corollary}

Additionally, the author \cite{Chen19} showed that all tautological cycle classes $\lambda_i, \kappa_j, \psi_k$ pulled back from $\mathcal M_{g,n}$ to a stratum of holomorphic differentials $\mathbb P\Hm(\mu)^\circ$ can be generated by $\eta$. We call a divisor class \emph{non-tautological} in the rational Picard group (or in the second rational cohomology group) if it is not a rational multiple of the corresponding tautological class $\eta$. The rational Picard group of every varying stratum $\mathbb P\Hm(\mu)^\circ$ was speculated to be tautological of rank one generated by $\eta$ \cite[Remark~3.2]{Chen24}.
This speculation was motivated by the fact that the rational Picard group of $\mathcal M_g$ has rank one for $g\geq 3$.

For the minimal even spin stratum in genus six and both minimal spin strata in genus seven, we show that the rational Picard group and the second rational cohomology group have bases of non-tautological divisor classes obtained by imposing special \emph{Weierstrass semigroups} at the marked zero.

\begin{theorem}[Non-tautological divisor classes on minimal strata]\label{thm:non-taut}
In each of the following strata, the closures of the loci with the indicated Weierstrass semigroups are distinct divisors whose classes are each non-tautological and form a basis of both the rational Picard group and the second rational cohomology group:
\[
\begin{array}{c l}
\mathbb P\Hm(10)^{\mathrm{even}} & \langle3,7\rangle,\ \langle4,6,9\rangle\\
\mathbb P\Hm(12)^{\mathrm{odd}} & \langle3,8\rangle,\ \langle4,6,11\rangle,\ \langle5,6,9\rangle\\
\mathbb P\Hm(12)^{\mathrm{even}} & \langle4,7,10\rangle,\ \langle5,7,9,11\rangle.
\end{array}
\]
In particular, the respective ranks are two, three, and two.
\end{theorem}

The method also applies to strata with several zeros by considering deformations of multibranch Gorenstein singularities as in \cite{CY26}.

\begin{corollary}[Non-tautological divisor classes on strata with several zeros]\label{cor:multibranch}
The strata $\mathbb P\Hm(6,1,1)$ and $\mathbb P\Hm(9,1)$ each admit two non-tautological divisor classes which are linearly independent in the rational Picard group and the second rational cohomology group.
\end{corollary}

By attaching tails and bridges to the genus-five example we obtain non-tautological divisor classes in arbitrary genus.

\begin{corollary}[Non-tautological divisor classes in arbitrary genus]\label{cor:hyp-arbitrary}
For $g\ge5$ the hyperelliptic locus in $\mathbb P\Hm_g(2g-4,1,1)$ is a prime divisor. Its class and $\eta$ are linearly independent in the rational Picard group and the second rational cohomology group. Both groups have dimension at least four on a component of each of the strata
\[
 \mathbb P\Hm_{3a+1}(2a,2a,2a)\quad (a\ge2),\qquad
 \mathbb P\Hm_{2a+1}(a,a,a,a)\quad (a\ge3),
\]
and at least five on $\mathbb P\Hm_7(3,3,3,3)$.
\end{corollary}

We remark that earlier work on tautological class relations for strata of differentials
includes Sauvaget \cite[Section 7]{Sauvaget19}.
Devkota and Grushevsky studied non-tautological cohomology and boundary classes on compactified strata \cite[Theorems~1.2 and 1.3]{CDGM26}. To our knowledge, Theorem~\ref{thm:non-taut} and Corollary~\ref{cor:multibranch} give the first examples of open strata of holomorphic Abelian differentials with non-tautological divisor classes. 

\subsection{Outline of methods}\label{subsec:strategy}
Theorem~\ref{thm:main} extends ideas in \cite{CM12, CM14, CMZ18, CMSZ20, CL26}. To detect variation of area Siegel--Veech constants, we use torus covers in minimal degree. A full monodromy cycle forces connectedness of the cover and reduces the character sum to hook representations, yielding Proposition~\ref{prop:minimal-asymptotics}. On the other hand, if the stratum is nonvarying, the ordinary and Siegel--Veech weighted Hurwitz series are proportional. The same proportionality must hold in each quasimodular weight. In the lowest weight an even order gives rise to differentiation and an odd order contributes the character of a transposition. When there are odd orders, this reduces the comparison to the principal stratum. If the lowest weight determines a proportionality constant, we compare it with the ratio in minimal degree. We carry out the same argument for the two spin parities. For the two signatures admitting a hyperelliptic component we compare the first two degrees after subtracting its contribution.

Corollaries~\ref{cor:singularities}, \ref{cor:eta}, and~\ref{cor:modular} extend ideas in \cite{CY26, Chen24, CMZ18}; the equivalence in Corollary~\ref{cor:equivalence} follows using the classification of varying strata. For the quasimodular description, the initial vanishing imposed by ramification reduces the low-genus calculation to the first Fourier coefficient. 

Theorem~\ref{thm:non-taut} and Corollaries ~\ref{cor:multibranch} and \ref{cor:hyp-arbitrary} extend ideas in \cite{Chen19, Chen24,CCM24, BCM25, CY26}. For Theorem~\ref{thm:non-taut}, Weierstrass semigroups decompose the minimal strata into the generic locus and special divisors. The Pinkham compactification \cite{Pinkham74} of the generic locus has a unique divisorial boundary, which gives independence of the special divisor classes. The determinant of the pole or vanishing filtration relates their positive combination to the tautological class. The same argument for multibranch singularities, together with unirationality in low genus, gives Corollary~\ref{cor:multibranch}. For Corollary~\ref{cor:hyp-arbitrary} we restrict divisor classes to boundary strata of the multi-scale compactification with a fixed lower level. 
%To compute the Picard group and second cohomology for the minimal strata, we analyze the deformation base and the discriminant: its normalized one-node locus is unirational, while the monodromy interchanging two nodes controls the gluing of the local branches. The technical estimates and computations are given in the corresponding appendices.

\subsection*{Organization of the paper}
Section~\ref{sec:three-variations} explains the equivalent descriptions of nonvarying strata. Sections~\ref{sec:hurwitz} and~\ref{sec:verification} develop the torus-cover argument and prove Theorem~\ref{thm:main}. Section~\ref{sec:picard-seven} studies the Picard groups and second cohomology of the minimal spin strata in genera six and seven and extends the divisor constructions to strata with several zeros. To ensure readability, we present the core ideas and proofs in the main text, and give the technical details of the counting and deformation arguments in the appendices. 

\subsection*{AI usage disclosure}
Building on \cite{CM12, CM14, CMZ18, Chen19, CMSZ20, Chen24, CCM24, BCM25, CL26, CY26}, the author contributed various ideas and approaches, and ChatGPT carried out extensive computations and assisted in developing and checking the arguments. The author takes full responsibility for the final content.

\subsection*{Acknowledgements} During the preparation of this work, the author was funded in part by Simons Travel Support for Mathematicians. The author thanks Martin M\"oller and Fei Yu for inspiring collaborations and discussions on related topics over the years. The author also thanks Alex Eskin, Joe Harris, Curt McMullen, and Anton Zorich for first introducing him to the beautiful world of differentials through Teichm\"uller curves some two decades ago.

\section{Equivalent descriptions of nonvarying strata}\label{sec:three-variations}

In this section we prove Corollaries~\ref{cor:singularities}--\ref{cor:equivalence} by extending the ideas in \cite{CY26, Chen24, CMZ18}.

\subsection{The tautological class on the deformation locus of
a fixed singularity}
Let $(Y,q)$ be a Gorenstein singularity with $\mathbb G_m$-action of type $\mu$ arising from the
construction of \cite{CY26}. Let $\mathbb P\Hm(\mu)_{(Y,q)}$ be the projectivized locus of differentials of type $\mu$ that correspond to negatively graded smooth deformations
in the miniversal deformation space of $(Y,q)$. We first show that $\eta$ vanishes on $\mathbb P\Hm(\mu)_{(Y,q)}$. A special case of this vanishing result was already addressed in \cite[Theorem~8.3]{CY26} for monomial singularities $(Y,q)$.

\begin{lemma}[The fixed-singularity vanishing criterion]
\label{lem:fixed-singularity-vanishing}
In the above setting, the tautological divisor class $\eta$ vanishes in the rational Picard group of $\mathbb P\Hm(\mu)_{(Y,q)}$ for every $(Y, q)$.
\end{lemma}
\begin{proof}
By \cite[Theorems~2.6(iv) and 2.7]{CY26}, the projectivized locus of smooth fibers in the negatively graded miniversal deformation space of $(Y,q)$ 
maps onto $\mathbb P\Hm(\mu)_{(Y,q)}$. This map is finite by Appendix~\ref{app:mark}. Hence it suffices to prove the vanishing of $\eta$ on the former. 

The coordinate ring of the base is nonnegatively graded with degree-zero part $\mathbb C$. As in
\cite[proof of Theorem~5.2]{AFS16}, an
equivariant determinant line bundle corresponds to a graded
projective module of rank one and is determined by the character of
its central fiber.

Write
\[
 \ell\coloneqq\operatorname{lcm}(m_1 + 1,\ldots,m_n + 1),\qquad
 \kappa_\mu\coloneqq\frac1{12}\sum_{i = 1}^n\frac{m_i(m_i + 2)}{m_i + 1}.
\]
Let $\lambda_1$ be the first Chern class of the Hodge bundle
and let $\chi_1(Y)$ denote the character of the determinant of the space of differentials under the $\mathbb G_m$-action.
Since the weight of the tautological differential is $\ell$, the
character calculation gives
\begin{equation}\label{eq:three-variations-character}
 \lambda_1 = \frac{\chi_1(Y)}\ell\eta.
\end{equation}
Moreover, the divisor class relation
\[
 \lambda_1 = \kappa_\mu\eta
\]
holds on $\mathbb P\Hm(\mu)$ (see \cite[Section~3.4]{EKZ14} and \cite{Chen19}). Indeed, for the universal curve $\pi$ with zero sections $S_i$ and differential line $\mathcal L$, one has $\omega_\pi\simeq\pi^*\mathcal L\otimes\OO(\sum_i m_i S_i)$ and $\eta = (m_i + 1)\psi_i$. Expanding the square of the relative canonical class and using $\pi_*(S_i^2)=-\psi_i$ gives $\pi_*(c_1(\omega_\pi)^2) = 12\kappa_\mu\eta$. The Hodge class identity follows by Grothendieck--Riemann--Roch.
Consequently,
\begin{equation}\label{eq:three-variations-annihilator}
 \left(\frac{\chi_1(Y)}\ell - \kappa_\mu\right)\eta = 0
\end{equation}
on $\mathbb P\Hm(\mu)_{(Y,q)}$. It remains to show that the coefficient in \eqref{eq:three-variations-annihilator} is positive.

Let $a_i\coloneqq\ell/(m_i + 1)$, and take a smooth pointed canonical curve
$(C;p_1,\ldots,p_n)$ contained in $\mathbb P\Hm(\mu)_{(Y,q)}$. For $1\le j\le\ell$, let
\[
 A_j\coloneqq\sum_i\left\lfloor\frac{j - 1}{a_i}\right\rfloor p_i.
\]
The filtration of \cite[Section 4.1]{CY26} gives the character formula
\[
 \frac{\chi_1(Y)}\ell
 = \frac1\ell\sum_{j = 1}^{\ell}h^0(C,A_j).
\]
Moreover, $A_j + A_{\ell + 1 - j} = \sum_i m_ip_i\sim K_C$, and both
divisors are effective.
Riemann--Roch therefore implies
\[
 h^0(C,A_j) + h^0(C,K_C - A_j)
 \geq2 + \bigl|\deg A_j - (g - 1)\bigr|.
\]
Pairing $j$ with $\ell + 1 - j$ gives
\begin{equation}\label{eq:three-variations-bound}
 \frac{\chi_1(Y)}\ell\geq
 1 + \frac1{2\ell}\sum_{j = 1}^{\ell}
 \bigl|\deg A_j - (g - 1)\bigr|.
\end{equation}
For each $j$, the quantities
$\lfloor(j - 1)/a_i\rfloor - m_i/2$ have the same weak sign for
all $i$: they are nonpositive for $j - 1<\ell/2$ and nonnegative
for $j - 1\geq\ell/2$. Since $a_i$ divides $\ell$, each integer
$0,\ldots,m_i$ occurs exactly $a_i$ times among
$\lfloor(j - 1)/a_i\rfloor$. Hence
\[
 \frac1\ell\sum_{j = 1}^{\ell}
 \bigl|\deg A_j - (g - 1)\bigr|
 = \sum_i f(m_i),\qquad
 f(m)\coloneqq\begin{cases}
 (m + 1)/4,&m\text{ odd},\\[2pt]
 m(m + 2)/(4(m + 1)),&m\text{ even}.
 \end{cases}
\]
Finally, each $m\ge1$ satisfies
\[
 \frac{f(m)}2 - \frac{m(m + 2)}{12(m + 1)}
 =\begin{cases}
 \dfrac{m^2 + 2m + 3}{24(m + 1)},&m\text{ odd},\\[5pt]
 \dfrac{m(m + 2)}{24(m + 1)},&m\text{ even},
 \end{cases}
 >0.
\]
Together with \eqref{eq:three-variations-bound}, this proves that
\[
\frac{\chi_1(Y)}\ell - \kappa_\mu>0.
\]
\end{proof}

\subsection{Proofs of the corollaries}
The idea of proving Corollary~\ref{cor:eta} was already presented in \cite[Remark~3.1]{Chen24}. For the reader's convenience, below we explain it in detail.

\begin{proof}[Proof of Corollary~\ref{cor:eta}]
Let $X\coloneqq\mathbb P\Hm(\mu)^{\circ}$ be a varying component.
Let $X^{\mathrm{hor}}$
be the partial compactification obtained by allowing stable
differentials with horizontal simple-polar nodes, retaining only the
one-level part of the multi-scale compactification \cite{BCGGM}. All Teichm\"uller
curves have complete closures in this partial compactification, and
they meet only the horizontal boundary; see \cite[Corollary 3.2]{CM12}.
The residue theorem rules out a single separating horizontal node.
The normalization of a generic one-node differential thus belongs to
$\Hm_{g - 1}(\mu,-1,-1)$, and the classification of its connected components
\cite{KZ03, Boissy15} implies that the horizontal boundary $D_{\mathrm h}$
is irreducible in $X^{\mathrm{hor}}$; see \cite[proof of Proposition~A.1]{CDGM26}.

If $\eta|_X = 0$, then $\eta = c[D_{\mathrm h}]$ on $X^{\mathrm{hor}}$ for a constant $c$. The divisor class relation
\[
 12\lambda_1 = 12\kappa_\mu\eta+[D_{\mathrm h}]
\]
follows by the same calculation, since the universal differential has the prescribed zeros and is nonvanishing at the nodes as a section of the dualizing sheaf. The nodal term in Grothendieck--Riemann--Roch is $[D_{\mathrm h}]$. Since $\deg_{\overline T}\lambda_1>0$ for every Teichm\"uller curve $T\subset X$, the slope $\deg_{\overline T}[D_{\mathrm h}]/\deg_{\overline T}\lambda_1$ is independent of $T$. Hence so is the area Siegel--Veech constant by \cite[Proposition~4.5]{CM12}, a contradiction.
\end{proof}

\begin{proof}[Proof of Corollary~\ref{cor:singularities}]
Suppose that all points of $\mathbb P\Hm(\mu)^{\circ}$ give the same isomorphism class of
singularities under the construction of \cite{CY26}. By
\cite[Theorem~2.6(iv)]{CY26}, $\mathbb P\Hm(\mu)^{\circ}$ is contained in the corresponding
smooth negatively graded deformation locus $\mathbb P\Hm(\mu)_{(Y,q)}$.
Lemma~\ref{lem:fixed-singularity-vanishing} then gives $\eta|_{\mathbb P\Hm(\mu)^{\circ}} = 0$,
contrary to Corollary~\ref{cor:eta}.
\end{proof}

\begin{proof}[Proof of Corollary~\ref{cor:modular}]
By construction the ordinary and Siegel--Veech weighted Hurwitz series both belong to $W(\Hm(\mu)^\circ)$. For a varying stratum these series are linearly independent by the proof in Section~\ref{sec:verification}.
\end{proof}

\begin{proof}[Proof of Corollary~\ref{cor:equivalence}]
The implication $(2)\Rightarrow(3)$ follows from Lemma~\ref{lem:fixed-singularity-vanishing}, as in the proof of Corollary~\ref{cor:singularities}. The implication $(3)\Rightarrow(1)$ is the contrapositive of Corollary~\ref{cor:eta}. For $(1)\Rightarrow(2)$, Theorem~\ref{thm:main} (proved in Section~\ref{sec:verification}) and the known low-genus classification \cite{CM12, YZ13} show that every nonvarying stratum is either hyperelliptic or one of the nonvarying strata in genus at most five. For all these strata the associated singularity is unique by \cite[Theorem~1.2 and its proof]{CY26}. The same classification reduces $(1)\Rightarrow(4)$ to the dimension computations in Appendix~\ref{app:modular}, using the initial Fourier coefficient in low genus and the genus-zero ramification relation in the hyperelliptic case. Finally, $(4)\Rightarrow(1)$ is the contrapositive of Corollary~\ref{cor:modular}.
\end{proof}

\section{Detecting variation by torus covers}\label{sec:hurwitz}

\subsection{Ordinary torus covers and the varying criterion}\label{subsec:hurwitz-ordinary}
Fix $\mu = (m_1,\ldots,m_n)$, with $m_1\ge\cdots\ge m_n$. For $d\ge m_1 + 1$, consider connected degree-$d$ torus coverings with $n$ labeled branch points, such that the monodromy around the $i$th branch point has cycle type $(m_i + 1,1^{d - m_i - 1})$. Denote the corresponding Hurwitz space by $H_d(\mu)$, written as $H_d(\Pi)$ in \cite{CMZ18} for the prescribed list $\Pi$ of cycle types. The pullback of the standard torus differential has zero orders precisely $\mu$.

Let $N_d^0(\mu)$ be the connected Hurwitz count and $c_{-1}^0(d,\mu)$ its Siegel--Veech weighted count, in the convention of \cite[Section~3]{CMZ18}. The latter can be evaluated by the $T_{-1}$ hook-length moment. By \cite[Theorem~3.1]{CMZ18}, the area Siegel--Veech constant of the Hurwitz space (with its natural invariant measure) is
\begin{equation}\label{eq:hurwitz-carea}
\carea(d,\mu)
=\frac{3}{\pi^2}\frac{c_{-1}^0(d,\mu)}{N_d^0(\mu)}.
\end{equation}
In comparing the ratios of the counts we omit the factor $3/\pi^2$. We label the zeros and the branch points throughout. Passing to the finite unlabeled quotient does not change the area Siegel--Veech constant.

\begin{proposition}\label{prop:criterion}
Let $N_e(\mathcal C)$ and $C_e(\mathcal C)$ denote the connected ordinary and weighted counts in degree $e$ on a component $\mathcal C$ of $\Hm(\mu)$. If $\mathcal C$ is nonvarying, then
\[
 C_e(\mathcal C)=R N_e(\mathcal C)
\]
for every $e$, where $3R/\pi^2$ is the common area Siegel--Veech constant of its Teichm\"uller curves.
\end{proposition}
\begin{proof}
Suppose $N_e(\mathcal C)>0$. Take the finite $\mathrm{SL}_2(\Z)$-orbit of the configuration of labeled points $(i/n,0)$, $0\le i<n$, on the unit square torus. Over each configuration take all the above covers in $\mathcal C$ with their usual weights $1/|\operatorname{Aut}|$.

For a horizontal circle avoiding the branch values let $w_j$ be the cycle lengths of its monodromy. The average of $\sum_j1/w_j$ over the covers is independent of the circle and of the configuration. Indeed, we can first translate the circle to a fixed one and then move the labeled branch values in its complement. Hurwitz transport preserves the component and the weights. By the definition of the weighted count \cite[(26)--(28)]{CMZ18}, this average is $C_e(\mathcal C)/N_e(\mathcal C)$. Integrating over the height gives the same average for the sum of the moduli of the horizontal cylinders, since each cylinder of height $h$ and width $w$ contributes $h/w$.

Dilating by $n$ gives a finite invariant collection of square-tiled surfaces without changing the cylinder moduli. The weights are constant on each orbit. By \cite[Theorem~4]{EKZ14} the average on each orbit is $\pi^2/3$ times the area Siegel--Veech constant of the corresponding Teichm\"uller curve, proving the claim.
\end{proof}

Every component contains covers of the above type in some degree. Indeed, choose rational period coordinates with distinct images of the zeros modulo a lattice containing the absolute periods. This is possible by first choosing the absolute periods and then varying the relative ones.

\subsection{Hook representations in minimal degree}\label{sec:hooks}
To prove Proposition~\ref{prop:minimal-asymptotics} for the full stratum, take $d=m_1+1$. Since the monodromy around the first branch point is a full $d$-cycle, it acts transitively on the sheets and every such cover is connected.

For $0\le r\le d-1$, let
\[
\lambda_r\coloneqq(d - r,1^r)
\]
be the hook partition of $d$. Write $\chi_{\lambda_r}$ for the character of the corresponding irreducible $\Sym_d$-representation. If $\sig_k$ is a permutation consisting of one $k$-cycle and $d - k$ fixed points, then
\begin{equation}\label{eq:hook-character}
\sum_{r = 0}^{d - 1}\chi_{\lambda_r}(\sig_k)z^r
=(1 + z)^{d - k - 1}\bigl(1 - (-z)^k\bigr)
\end{equation}
for $k<d$. When $k=d$ the right-hand side is $(1 - (-z)^d)/(1 + z)$. This is the exterior-power character identity for the standard representation of $\Sym_d$.

Set $H_0^{(2)}\coloneqq 0$ and $H_j^{(2)}\coloneqq \sum_{a = 1}^j a^{-2}$ for $j\ge1$. Put
\begin{equation}\label{eq:tw}
 t_r\coloneqq\frac{(-1)^r}{\binom{d - 1}{r}}
       \prod_{i = 2}^n
       \frac{\chi_{\lambda_r}(\sig_{m_i + 1})}{\binom{d - 1}{r}},
 \qquad
 w_r\coloneqq H_r^{(2)} + H_{d - 1 - r}^{(2)} + \frac1{d^2}.
\end{equation}

\begin{proposition}[Minimal-degree character formula]\label{prop:hook}
For $d = m_1 + 1$ one has
\begin{equation}\label{eq:hook-ratio}
\frac{c_{-1}^0(d,\mu)}{N_d^0(\mu)}
=\frac{\sum_{r = 0}^{d - 1}t_rw_r}{\sum_{r = 0}^{d - 1}t_r}.
\end{equation}
Here $w_r$ is the $T_{-1}$ hook-length moment of $\lambda_r$.
\end{proposition}

\begin{proof}
By Murnaghan--Nakayama the full cycle contributes only the hooks $\lambda_r$, with $\chi_{\lambda_r}(\sig_d)=(-1)^r$. Since $\chi_{\lambda_r}(1)=\binom{d-1}r$, the Burnside formula \cite[Section~6]{CMZ18} gives the weights $t_r$ in \eqref{eq:tw} up to a common factor. The hook lengths are $d$, $1,\ldots,r$ and $1,\ldots,d-1-r$, giving $w_r$ by \cite[Section~13]{CMZ18}. Taking the ratio gives \eqref{eq:hook-ratio}.
\end{proof}

Recall from Proposition~\ref{prop:minimal-asymptotics} that
\begin{equation}\label{eq:A}
A\coloneqq\prod_{i = 2}^n\left(1 - \frac{m_i + 1}{d - 1}\right).
\end{equation}
Since $\sum_i m_i=2g-2$ is even, $t_0=t_{d-1}=1$. The standard representation and its sign twist give
\begin{equation}\label{eq:ends}
 t_1 = t_{d - 2}=-\frac{A}{d - 1},
 \qquad w_0 = w_{d - 1} = H_d^{(2)},
 \qquad w_1 - w_0 = 1 - \frac1{(d - 1)^2}.
\end{equation}

\begin{proof}[Proof of the full-stratum part of Proposition~\ref{prop:minimal-asymptotics}]
Write $b = d - 1$. Since $|\chi_\lambda(\sigma)|\le\dim V_\lambda$, we have $|t_r|\le\binom br^{-1}$. The sum of these bounds for $2\le r\le b - 2$ is $O(b^{-2})$ since, apart from $r=2,b-2$, each is at most $\binom b3^{-1}$. Also $|w_r - w_0|\le\zeta(2)$ uniformly. Thus the two outer pairs of hooks yield
\[
 \frac{c_{-1}^0(d,\mu)}{N_d^0(\mu)} = H_d^{(2)} - \frac{A}{b} + O(b^{-2}) = \frac{\pi^2}{6} - \frac{1 + A}{b} + O(b^{-2}).
\]
Multiplying by $3/\pi^2$ gives \eqref{eq:minimal-asymptotics}. The componentwise refinement follows from the spin and hyperelliptic estimates in Appendices~\ref{app:spin-coeff} and~\ref{app:exception-finite}.
\end{proof}

The expansions in \eqref{eq:minimal-asymptotics} and \eqref{eq:CMSZ-asymptotics} separate the two means for connected strata when $b$ is large. Indeed, put $x=(2g-2+n-1-b)/b$. For $x\le1$ we have $A\ge1-x$ and $(2-x)(1+x)\ge2$. For $x\ge1$ we have $A\ge-1/b$. In either case $3(1+A)/\pi^2-1/(2(1+x))$ is bounded below by a positive constant for large $b$.

\begin{remark}[Equality in the first two degrees]\label{rem:adjacent-equal}
For $\mu = (2g - 3,1)$ and $d = 2g - 2$, the first two Hurwitz area Siegel--Veech constants agree for every $g\ge3$:
\[
 \carea(d,\mu) = \carea(d + 1,\mu) = \frac{3}{\pi^2}\left(H_{g - 1}^{(2)} + \frac1{d^2}\right).
\]
Thus adjacent degrees alone do not always detect variation. See Proposition~\ref{prop:adjacent} for the calculation.
\end{remark}
\subsection{Spin-refined Hurwitz counts}\label{subsec:spin-hurwitz}
For $\mu=(2a_1,\ldots,2a_n)$ we separate the counts by spin parity. Write $k_i=2a_i+1$, so the minimal degree is $d=k_1$. For a connected cover with induced differential $\omega$ on $X$, put
\[
 \epsilon(X,\omega)\equiv
 h^0\!\left(X,\mathcal O_X\left(\frac12\operatorname{div}\omega\right)\right)
 \pmod2.
\]
Let $N_e,C_e$ be the ordinary and weighted connected counts in degree $e$ and $N_e^\Delta,C_e^\Delta$ the corresponding counts with sign $(-1)^\epsilon$. The counts of parity $\epsilon$ are
\begin{equation}\label{eq:spin-split}
 N_e^{\epsilon} = \frac{N_e + (-1)^{\epsilon}N_e^{\Delta}}2,
 \qquad
 C_e^{\epsilon} = \frac{C_e + (-1)^{\epsilon}C_e^{\Delta}}2.
\end{equation}
Appendix~\ref{app:spin-coeff} gives the character formulas. If the counts of parity $\epsilon$ include a hyperelliptic component, let $H_e$ be its count and $R_{\hyp}$ its ratio. By Proposition~\ref{prop:criterion} we subtract $H_e$ and $R_{\hyp}H_e$ from $N_e^\epsilon$ and $C_e^\epsilon$, respectively, to obtain the nonhyperelliptic counts.

\section{Proof of the classification of varying strata}\label{sec:verification}

Write $N=\sum_e N_e(\mathcal C)q^e$ and $C=\sum_e C_e(\mathcal C)q^e$ for a component $\mathcal C$ of $\Hm(\mu)$. By Proposition~\ref{prop:criterion} it suffices to show that $N$ and $C$ are linearly independent. For Corollary~\ref{cor:modular} we also need this independence for varying strata in low genus.

\begin{proof}[Proof of Theorem~\ref{thm:main}]
Let $d=m_1+1$. Suppose first that $\Hm(\mu)$ has no hyperelliptic component and let $r$ and $s$ be the numbers of odd and even parts of $\mu$, respectively. If $C=RN$, then $C_d=RN_d$ in minimal degree. By the direct sum decomposition of quasimodular forms by weight we also have
\[
                        C_{[w]}=R N_{[w]}
\]
in each weight $w$. We compare the two equalities using the lowest weight.

For $r>0$ the stratum is connected. Put $w=3r+2s$ and $D=q\,d/dq$. By \eqref{eq:lowest-reduction} the equality in weight $w$ reduces to
\[
 D^s C_{1^r}=\left(R-\sum_i\rho_{m_i+1}\right)D^s N_{1^r},
\]
where $N_{1^r},C_{1^r}$ are the series for the principal stratum with $r$ simple zeros. The correction $\rho_k$ depends only on the length of the cycle. For $r\ge4$ the two series are already distinguished by their coefficients in degrees two and three. For $r=2$ the stratum $\Hm_2(1,1)$ is nonvarying and we obtain
\[
                          R=\frac54+\sum_i\rho_{m_i+1}.
\]
The right-hand side exceeds the ratio in minimal degree by Appendix~\ref{app:lowest}.

For $r=0$ we apply the same argument to the ordinary and signed counts in \eqref{eq:spin-split}. The ratio $R$ is determined in weight $2n$ except for $(2^n)^{\mathrm{even}}$, where the first two weights vanish and we use weight $2n+4$. In each case Appendix~\ref{app:spin-coeff} shows that this ratio exceeds the one in minimal degree.

It remains to consider the nonhyperelliptic components of $\Hm(2g-2)$ and $\Hm(g-1,g-1)$. In these two cases the ratios in degrees $d$ and $d+1$ are distinct by Theorem~\ref{app:exception-finite:thm:final}. This proves the theorem.
\end{proof}

For $g\le5$ we use the classification in \cite{CM12,YZ13}. The argument of Appendix~\ref{app:lowest} includes all the varying strata with an odd order. Among the all-even signatures without a hyperelliptic component, the varying cases are $(2^3)^{\mathrm{even}}$, $(6,2)^{\mathrm{even}}$ and both spin components of $(4,2,2)$ and $(2^4)$. These are included in Appendix~\ref{app:spin-coeff}. For the two nonhyperelliptic components of $(4,4)$ the comparison is given in Appendix~\ref{app:exception-finite}.

\section{Non-tautological divisor classes}\label{sec:picard-seven}
In this section we prove Theorem~\ref{thm:non-taut} and Corollaries~\ref{cor:multibranch} and~\ref{cor:hyp-arbitrary}. We first treat the minimal spin strata, including the genus-six odd component for comparison.

\subsection{The Weierstrass divisors}
Let $X=\mathbb P\Hm(2g-2)^\epsilon$ for $g=6,7$ and $\epsilon=\mathrm{odd},\mathrm{even}$. A point of $X$ is a smooth nonhyperelliptic curve $C$ with a \emph{subcanonical point} $p$ such that $K_C\sim(2g-2)p$ and $\OO_C((g-1)p)$ has parity $\epsilon$. By \cite{KZ03}, $X$ is irreducible of dimension $2g-1$. We denote by $\mathcal M_{g,1}^S$ the locus of pointed curves with Weierstrass semigroup $S$ at the marked point.

The semigroup at a subcanonical point is symmetric with Frobenius number $2g - 1$. The following table lists the generic semigroup $\Gamma$ and the special semigroups in each of the four components. The genus-six cases were discussed in \cite[Examples~8.7 and~8.8]{CY26}; the dimensions and irreducibility follow from \cite[Proposition~4.1, Section~4.1 and Tables~1--2]{Stevens23}. See also Appendix~\ref{app:picard-seven}.
\[
\begin{array}{c c l l}
 g &\epsilon&\Gamma&\text{special semigroups}\\\hline
6&\mathrm{odd}&\langle6,7,8,9,10\rangle&\langle4,5\rangle\\
6&\mathrm{even}&\langle5,7,8,9\rangle&\langle3,7\rangle,\ \langle4,6,9\rangle\\
7&\mathrm{odd}&\langle7,8,9,10,11,12\rangle&\langle3,8\rangle,\ \langle4,6,11\rangle,\ \langle5,6,9\rangle\\
7&\mathrm{even}&\langle6,8,9,10,11\rangle&\langle4,7,10\rangle,\ \langle5,7,9,11\rangle
\end{array}
\]
Put $U=\mathcal M_{g,1}^{\Gamma}$. It is open by semicontinuity, being given by $h^0((g-1)p)=1$ for odd spin and $h^0((g-2)p)=1$ for even spin. For a special semigroup with smallest positive nongap $i$ let $D_i$ be the closure of its locus in $X$. We write $[D_i]$ for the class of the reduced divisor on the stack and use pullback to identify rational divisor classes on the coarse space and the stack. In each row the indices $i$ are distinct and the special loci are irreducible of dimension $2g-2$. Hence $X\setminus U=\bigcup_i D_i$ is a union of distinct prime divisors. In particular the locus for $\langle4,6,11\rangle$ has dimension twelve as corrected in \cite[Section~4.1]{Stevens23}, and the type of $\langle5,6,9\rangle$ is one by symmetry (Table~2 gives two).

\subsection{The divisorial boundary of the Pinkham compactification}\label{subsec:pinkham-boundary}
Let $C_\Gamma\coloneqq\Spec\mathbb C[\Gamma]$ be the affine monomial curve. Pinkham's negative-weight deformation theory \cite{Looijenga84, Pinkham74} identifies $U$ with its projectivized smooth deformation locus. All tangent weights are negative by Appendix~\ref{app:topology}, so the family is miniversal. Openness of versality \cite[Theorem~1.21]{Greuel} and scaling give versality at every nonzero parameter. In particular, the locus of smooth fibers is smooth. Since its grading quotient is the irreducible $U$ and the grading orbits are connected, there is a unique smoothing component. Let $T$ be this component with its reduced structure and $Z$ the normalization of $\Proj\mathbb C[T]$, with rational ample polarization $H\coloneqq\OO_Z(1)$.

The completed fibers are integral pointed curves $(Y,p)$ with semigroup $\Gamma$ and $\omega_Y\simeq\OO_Y((2g - 2)p)$ by \cite[Theorem~2.7 and Corollary~2.8]{CY26}. The polarized moduli correspondence \cite[Theorem~2.1 and Proposition~2.2]{Stevens25} identifies the graded marking with a cotangent framing at $p$. Forgetting the framing is the grading quotient. Thus the correspondence before normalization has one geometric point per isomorphism class, and normalization is finite.

By Proposition~\ref{prop:dim}, outside a locus of codimension at least three the only singular fibers have one node, two nodes or one ordinary cusp. In particular every boundary divisor is generically one-nodal. Normalizing at the node gives a differential in $\mathbb P\Hm_{g-1}(2g-2,-1,-1)$. The fixed semigroup and parity select an open locus in the corresponding nonhyperelliptic component (Appendix~\ref{app:discriminant}), irreducible if nonempty by \cite[Theorem~1.2 and Section~5.3]{Boissy15}. The deformation base is smooth at one-nodal fibers by versality. Thus normalization introduces no further branches and $Z\setminus U$ has at most one prime divisor.

If $f\in\OO(U)^*$, its divisor on $Z$ is supported on at most one prime divisor and is either effective or anti-effective. By normality and projectivity either $f$ or $f^{-1}$ extends to a constant. Thus $\OO(U)^*=\mathbb C^*$. Localization, using rational Weil and Cartier classes on the varieties with quotient singularities, gives
\begin{equation}\label{eq:loc}
0\longrightarrow\bigoplus_i\Q[D_i]\longrightarrow\operatorname{Pic}_{\Q}(X)\longrightarrow\operatorname{Pic}_{\Q}(U)\longrightarrow0.
\end{equation}
Moreover $\eta|_U = \psi|_U = 0$ by \cite[Theorem~8.3]{CY26}. The polarization $H$ restricts to a rational multiple of the cotangent framing class on $U$, by the graded marking at the point at infinity. Thus $H|_U = 0$. As $H$ is ample, there must be a boundary prime divisor $F$, and $\Q[F] = \Q[H]$ in $\Cl_{\Q}(Z)$.

\subsection{The tautological class and the Weierstrass divisors}\label{subsec:weierstrass-classes}
Let $\mathcal L\coloneqq\OO_X(-1)$ be the tautological line bundle, $\eta\coloneqq c_1(\mathcal L)$, and $\psi$ the cotangent class at $p$. The leading coefficient at the zero gives $\eta = (2g - 1)\psi$. For the Hodge bundle $\mathbb E$ with $\lambda\coloneqq c_1(\mathbb E)$, Grothendieck--Riemann--Roch gives $\lambda = g(g - 1)\psi/3$.

\proofstep{Odd spin.}

The generalized Weierstrass divisor of \cite[Proposition~7.1]{CCM24} is defined by the determinant of the evaluation map
\[
 \mathbb E/\mathcal L\longrightarrow\pi_*(\omega_\pi|_{(g - 1)p}).
\]
Its kernel has dimension $h^0(C,(g - 1)p) - 1$, and the target has successive cotangent powers $1,\ldots,g - 1$. Thus its class is
\begin{equation}\label{eq:det}
\left(\frac{g(g - 1)}6 + 2g - 1\right)\psi = \sum_i a_i[D_i],\qquad a_i>0.
\end{equation}
\proofstep{Even spin.}

In these genera $V\coloneqq\pi_*\OO((g - 1)p)$ has rank two. The leading pole coefficient defines a map of line bundles
\[
 V/\OO_X\longrightarrow L_p^{-(g - 1)},
\]
where $L_p$ is the cotangent line at $p$. Its zero divisor is supported precisely on the special semigroup loci. The pole filtration and relative Serre duality, using $\omega_\pi = \pi^*\mathcal L\otimes\OO((2g - 2)p)$, give
\[
 2c_1(V) + 2\eta = \lambda - \frac{g(g - 1)}2\psi.
\]
The zero divisor therefore has class
\begin{equation}\label{eq:det-even}
\frac{g(g + 11)}{12}\psi = \sum_i b_i[D_i],\qquad b_i>0.
\end{equation}
Its support is the Weierstrass divisor with extra vanishing in \cite[Section~5.3]{BCM25}. The effective class of their Theorem~5.8 restricts to twice the left-hand side of \eqref{eq:det-even}.

\proofstep{Divisor relations.}

The individual multiplicities in our two formulas are determined in Appendix~\ref{app:picard-seven}, yielding
\begin{equation}\label{eq:exact-divisor-seven}
\begin{array}{ccl}
 g&\epsilon&\text{divisor relation}\\\hline
6&\mathrm{odd}&[D_4] = 8\psi\\
6&\mathrm{even}&2[D_3]+[D_4] = \tfrac{17}{2}\psi\\
7&\mathrm{odd}&2[D_3]+[D_4]+[D_5] = 10\psi\\
7&\mathrm{even}&[D_4]+[D_5] = \tfrac{21}{2}\psi.
\end{array}
\end{equation}
By \eqref{eq:loc} and positivity of the coefficients in \eqref{eq:exact-divisor-seven}, whenever a row contains more than one divisor none of their classes is a multiple of $\eta$. Hence each is non-tautological by \cite[Theorem~1.1]{Chen19}. In the genus-six odd case the only special divisor is tautological, as also follows from \cite[Proposition~7.1]{CCM24}.

\medskip
\noindent\textit{Remark.} The two special divisors in each even spin component are disjoint. In a coordinate with $\omega=z^{2g-2}dz$, write the principal part of a local generator $f$ of $V/\OO_X$ as $\sum_{j=1}^{g-1}a_jz^{-j}$. On $a_{g-1}=0$ the identity $\Res(f^3\omega)=0$ gives
\[
 a_4^2a_3=0\quad(g=6),\qquad a_5(a_5a_3+a_4^2)=0\quad(g=7).
\]
In genus six $a_3$ is a unit along $D_3$, and in genus seven $a_5a_3+a_4^2$ is a unit along $D_4$. In either case the divisor with larger first nongap cannot meet the other.

In genus six the condition defining $D_3$ has expected codimension two in the orthogonal Grassmannian of maximal isotropic subspaces of the ten-dimensional space of principal parts. Indeed the Grassmannian has dimension ten, the choice of a line of pole order at most three has dimension two and the maximal isotropics containing it have dimension six. On the stratum the condition has codimension one, with $a_5$ vanishing twice along $D_3$ as in \eqref{eq:exact-divisor-seven}.
\medskip

\subsection{Picard groups and low-degree cohomology}\label{subsec:picard-cohomology}
\begin{proposition}\label{prop:seven-coh}
For each of the four components above,
\[
 H^1(U,\Q) = H^2(U,\Q) = H^1(X,\Q) = 0,\qquad
 \operatorname{Pic}_{\Q}(X)\xrightarrow{c_1}H^2(X,\Q) = \bigoplus_i\Q[D_i],
\]
where the Chern class map is an isomorphism.
\end{proposition}
\begin{proof}
Let $Z_2\subset Z$ consist of smooth, one-nodal, two-nodal and ordinary cuspidal fibers, with no other singularities. This is open by the local versal deformation models of nodes and cusps and properness of the completed family. The local bases there are smooth, so it is a smooth orbifold (we use its coarse space for rational cohomology). Put $F_2\coloneqq Z_2\setminus U$. Appendix~\ref{app:topology} proves
\[
 H^1(Z_2,\Q) = 0,\qquad H^2(Z_2,\Q) = \Q c_1(H).
\]
In Appendix~\ref{app:discriminant} we use the unirationality of the one-node locus and the monodromy interchanging the two nodes to show that $H^3_{F_2}(Z_2,\Q)=0$.

The support sequence now gives
\[
 0\longrightarrow H^1(U,\Q)\longrightarrow\Q[F_2]
 \longrightarrow H^2(Z_2,\Q)\longrightarrow H^2(U,\Q)\longrightarrow0.
\]
The middle map is nonzero since $F_2$ meets a general complete-intersection curve in $Z$ contained in $Z_2$. It is thus an isomorphism and $H^1(U,\Q)=H^2(U,\Q)=0$.

By purity, $H^2_{X\setminus U}(X,\Q) = \bigoplus_i\Q[D_i]$. Indeed, we may remove the singular and intersection loci of the divisors, of codimension at least two in $X$, and apply purity on smooth charts. The support sequence for $U\subset X$ then gives $H^1(X,\Q) = 0$ and $H^2(X,\Q) = \bigoplus_i\Q[D_i]$.

For injectivity of $c_1$, pass to the regular part of the coarse space of $X$ (discarding quotient singularities of codimension at least two does not change the first two rational cohomology groups or the rational divisor class group). Take a smooth projective compactification of this regular part. Its $H^1$ injects into that of the open variety and hence vanishes. A line bundle with rational Chern class zero on the open extends by divisor closure, and the Chern class of the extension is a rational combination of boundary classes by localization. Subtracting that combination and using injectivity of $c_1$ on the compactification proves the claim. Surjectivity follows from the divisor classes.
\end{proof}

\begin{proof}[Proof of Theorem~\ref{thm:non-taut}]
The divisor relations in \eqref{eq:exact-divisor-seven}, the independence in \eqref{eq:loc}, and Proposition~\ref{prop:seven-coh} give the asserted bases and non-tautologicality in both groups.
\end{proof}

In particular the genus-six odd component has rational Picard group and second rational cohomology group of rank one, generated by the tautological class.

\subsection{Extensions to strata with several zeros}\label{subsec:multibranch-divisors}
\begin{proof}[Proof of Corollary~\ref{cor:multibranch}]
We apply the argument of Sections~\ref{subsec:pinkham-boundary}--\ref{subsec:weierstrass-classes} to two multibranch singularities.

\proofstep{The generic graded rings.}

Work first with unordered zeros of equal order, and denote by $X_5$ and $X_6$ the projectivized strata of types $(6,1,1)$ and $(9,1)$, respectively. Write $p$ for the zero of highest order and $q,r$ (respectively $q$) for the simple zeros. Put
\[
 U_5\coloneqq\{h^0(3p) = 1\}\subset X_5,\qquad U_6\coloneqq\{h^0(5p) = 1\}\subset X_6.
\]
Both strata are irreducible by \cite{KZ03}, and the two opens are nonempty, as will also be seen from the constructions below. Their generic graded rings in the construction of \cite{CY26} have conductor exponents $(8,3,3)$ and $(11,3)$, respectively. In the branch polynomial rings (with pure branch monomials extended by zero on the other branches), they are
\begin{align*}
 R_5 &\coloneqq \mathbb C\cdot 1 + \mathbb C\cdot(u+v) + \langle t^4,t^5,t^6\rangle_{\mathbb C}
       + \{at^7+bu^2+cv^2\mid a+b-c=0\} + \mathfrak c_5,\\
 R_6 &\coloneqq \mathbb C\cdot 1 + \mathbb C\cdot(t^5+u) + \langle t^6,t^7,t^8,t^9\rangle_{\mathbb C}
       + \mathbb C\cdot(t^{10}+u^2) + \mathfrak c_6,
\end{align*}
where $\mathfrak c_i$ is the conductor ideal (in the respective normalization), and the branch weights are $(2,7,7)$ and $(1,5)$. In both cases $\delta=7$.

Indeed, on $U_5$ Riemann--Roch gives $h^0(3p+q)=h^0(3p+r)$ and $h^0(3p+q+r)=2$. If the former dimensions were two, the sum of the two section spaces, whose intersection is $H^0(3p)$, would have dimension three. Hence they are one. The leading line at weight seven has nonzero coefficients on both simple-zero branches. On $U_6$, $h^0(4p+q)=h^0(5p)=1$ and $h^0(5p+q)=2$, giving the coupled line at weight five. In the first case the dimensions at weights $7,8,10,12,14$ are $2,3,4,5,7$ by Riemann--Roch. In the second case they are $2,3,4,5,6,7$ at weights $5,6,7,8,9,10$. The residue theorem on $f\omega$ and $f^2\omega$ gives the top hyperplane and its isotropic coupled line, as in Appendix~\ref{app:weights}. Rescale the branch parameters to obtain the displayed rings. The listed pieces have colength seven, so there are no further restrictions. Conversely their filtrations give the defining conditions of $U_i$. This calculation applies unchanged to integral one-nodal curves with the indicated canonical divisor.

\proofstep{Independence of the special divisor classes.}

By Appendices~\ref{app:weights} and~\ref{app:mark} all tangent weights of $R_i$ are negative, and the graded automorphisms modulo grading are the allowed branch permutations. Let $Z_i$ be the normalization of the closure of $U_i$ in the projectivized deformation base modulo these permutations. The completed fibers are reduced connected Gorenstein curves by openness and scaling. The filtration gives the canonical divisor, and every component meets the marks by ampleness of the divisor at infinity.

Since $h+n-1=7$ in both cases, where $h$ is the genus and $n$ the number of zeros, Appendix~\ref{subsec:aux-boundary} shows that every boundary divisor is generically integral one-nodal. The induced differentials on the normalizations belong to the irreducible strata $\mathbb P\Hm_4(6,1,1,-1,-1)$ and $\mathbb P\Hm_5(9,1,-1,-1)$, respectively \cite[Theorem~1.2]{Boissy15}. By Appendix~\ref{app:mark} we obtain the one-node locus by gluing the poles and imposing the open condition defining $U_i$, with zeros of equal order and the two poles unordered. As in Section~\ref{subsec:pinkham-boundary}, versality gives smoothness of the base there before the finite quotient. Thus $Z_i\setminus U_i$ has at most one prime divisor, so $\OO(U_i)^*=\mathbb C^*$ and the prime divisors in $X_i\setminus U_i$ have independent classes.

\proofstep{Two divisors on $\mathbb P\Hm(6,1,1)$.}

The hyperelliptic locus with $p$ a Weierstrass point and $q,r$ a conjugate pair (so $6p+q+r\sim K_C$) is irreducible of dimension ten, hence is a divisor, and lies outside $U_5$.

Another divisor is obtained from the trigonal canonical scroll $\mathbb F_1$, with negative section $E$ and ruling fiber $F$. Take a smooth curve $C\sim 3E+5F$; by adjunction $K_C=(E+2F)|_C$. Choose a fiber $F_0$ and distinct points $p\in F_0$, $q,r\in E$, away from $E\cap F_0$, and impose $C|_{F_0}=3p$, $C|_E=q+r$. These restrictions, up to common scale, are uniquely specified on $E\cup F_0$ by compatibility at the intersection. They lift since $H^1(\mathbb F_1,\OO(2E+4F))=0$. The lifts form an affine space of dimension $h^0(2E+4F)=12$. General lifts are smooth by Bertini off the prescribed points and by the free normal derivative at each such point ($2E+4F$ is globally generated). The smooth curves are connected since $3E+5F$ is ample, and $(E+2F_0)|_C=6p+q+r$. The quadrics containing $C$ cut out its canonical scroll since $2(E+2F)-C=-E-F$ is not effective. Thus the locus is irreducible of dimension $1+3+12-6=10$, after quotienting by the automorphisms of the scroll. This divisor lies outside $U_5$ since $3p$ is a trigonal fiber, and is distinct from the hyperelliptic divisor.

To see $U_5\ne\varnothing$, use instead a smooth section $B\in|E+2F|$ and prescribe $C|_B=6p+q+r$. The lifts exist and general ones are smooth by the same argument with $2E+3F$. At $p$ the curve is tangent to $B$, hence transverse to the ruling. Since a genus-five trigonal curve has a unique trigonal pencil (by the Castelnuovo--Severi inequality), it has $h^0(3p)=1$.

\proofstep{Two divisors on $\mathbb P\Hm(9,1)$.}

Two special graded rings are the complete intersections
\[
 \mathbb C[x,y]/(x(y^3-x^5)),\qquad
 \mathbb C[x,y,z]/(x^3-yz,z^2-xy^2),
\]
with weights $(3,5)$ and $(4,5,7)$, respectively. Their branch parametrizations are $x=(t^3,0),\ y=(t^5,u)$ and $x=(t^4,0),\ y=(t^5,u),\ z=(t^7,0)$. In the second case the equations define a complete intersection, generically reduced on its two components, hence reduced. Both have conductor $(t^{11})\oplus(u^3)$, as one checks from products of the generators (the pure powers $t^{11},\ldots,t^{14}$ and $u^3$ occur, while neither pure top monomial of weight ten occurs). Their colength is seven.

The graded automorphisms are the common scalings, since the coupled generator forces $\beta=\alpha^5$ on the two normalization parameters. The two negative tangent dimensions are
\[
 \begin{array}{c|c|c|c}
 \text{equation weights}&\text{equation terms}&\text{coordinate terms}&\dim T^{1,-}\\ \hline
 18&15&3&12\\
 12,14&8+10&1+2+3&12.
 \end{array}
\]
Here the equation and coordinate terms count elements in the graded ring of weight strictly less than the corresponding equation or generator weight, using the complete-intersection Hilbert series. A negative derivation sends $x$ to zero since no term of smaller weight is supported on the first branch. Hence it vanishes on this branch, and its value on $y$ vanishes by the same argument on the second branch.

Complete intersections are unobstructed and general constant perturbations give smooth fibers. The pole filtration has dimensions six and seven at weights nine and ten, with both coefficients of the top line nonzero. Hence the completions have canonical type $(9,1)$ by the argument in Appendix~\ref{app:weights}. By Appendix~\ref{app:mark} forgetting the graded marking has finite fibers after projectivization. Thus the images are irreducible of dimension eleven, with first positive pole orders three and four at $p$, respectively. Their closures are distinct prime divisors outside $U_6$.

For nonemptiness of $U_6$, take a smooth plane quintic meeting a smooth conic $B$ in $9p+q$. The restriction map onto $H^0(B,\OO_B(5))$ is surjective and general lifts are smooth as above. Since $K_C=\OO_C(2)$, a canonical section vanishing to order at least five at $p$ corresponds to a quadric with the same vanishing along $B$ (the curves have contact nine there). Such a quadric must contain $B$, as $\deg\OO_B(2)=4$. Hence $h^0(K_C-5p)=1$, and Riemann--Roch gives $h^0(5p)=1$.

\proofstep{Non-tautologicality.}

As in Section~\ref{subsec:weierstrass-classes}, take the determinant of the evaluation map $\mathbb E/\mathcal L\to\pi_*(\omega_\pi|_A)$ with $A=3p+q$ and $5p$, respectively. In both cases the source and target have equal ranks, and Riemann--Roch and the computation of $h^0$ above show that the determinant vanishes precisely off $U_i$. In the first case, take the product of the determinants for $3p+q$ and $3p+r$ to descend to the unordered stratum. The divisor class is tautological by the cotangent filtration of the target. Thus a positive combination of all the special prime divisors is a multiple of $\eta$. Their independence implies that none of the constructed classes is a multiple of $\eta$.

\proofstep{Independence in cohomology.}

The two strata are unirational by \cite[Theorem~0.1]{Barros18}. We give the construction in these cases to make explicit the linear equivalence on the anticanonical curve. Let $S$ be the blow-up of $\mathbb P^2$ at $10-g$ general ordered points and put $L=-K_S$. Fixing the first four points in projective general position leaves two parameters for $g=5$ and none for $g=6$.

Take a smooth $B\in|L|$ with marked points $p,q$ for $g=5$ and $p$ for $g=6$. These data are rationally parametrized by choosing the points on $S$ first and then $B$ in the linear system through them, since $L$ is very ample. On the elliptic curve $B$ the remaining simple zero is uniquely determined by
\[
 6p+q+r\sim 2L|_B\quad(g=5),\qquad
 9p+q\sim 2L|_B\quad(g=6).
\]
It is distinct from the other marks for general choices since multiplication by a nonzero integer on $B$ is nonconstant.

Fix a section of $2L|_B$ with this divisor. Its lifts form an affine space under $H^0(S,L)$ since $H^1(S,L)=0$. A general lift cuts out a smooth curve $C$ by Bertini off $B$ and the free normal derivative at the marks. It is connected by ampleness and $K_C=L|_C$ by adjunction.

The resulting rational parameter spaces have dimensions $2+4+2+5=13$ and $5+1+6=12$. Since $H^1(S,-L)=0$, the anticanonical embedding restricts to the complete canonical embedding of $C$. In genus five such a curve is a complete intersection of three quadrics, and the surfaces containing it obtained as intersections of two of them are parametrized by an open subset of $\operatorname{Gr}(2,3)$.

In genus six the quintic del Pezzo surface is recovered from the linear syzygies of the canonical ideal: its five Pfaffian quadrics span the quadrics occurring in these syzygies, whereas the extra quadric cutting out $C$ on $S$ cannot occur (reduce a linear syzygy modulo the ideal of $S$). See also \cite[Proposition~4]{ABS19}. The marked canonical divisor determines $B$ as a hyperplane section. There are only finitely many ordered blow-downs since $S$ has only finitely many $(-1)$-curves, and fixing the first four points removes projective coordinate changes. Thus the fibers have dimension at most two and zero, respectively. The images have dimensions eleven and twelve, proving dominance by irreducibility.

A smooth projective compactification of the regular locus of $X_i$ is therefore unirational and has irregularity zero. As in the proof of Proposition~\ref{prop:seven-coh}, $c_1$ is injective on $\operatorname{Pic}_{\Q}(X_i)$. In particular $\operatorname{Pic}_{\Q}(X_i)=\operatorname{NS}_{\Q}(X_i)$, and the two classes remain independent and individually non-tautological in cohomology. The same holds on the labeled stratum since pullback from the finite quotient is injective in rational cohomology and preserves $\eta$.
\end{proof}

\subsection{Non-tautological divisor classes in arbitrary genus}\label{subsec:hyp-arbitrary}
\begin{proof}[Proof of Corollary~\ref{cor:hyp-arbitrary}]
It suffices to prove independence in rational cohomology. Put $T_a=\mathbb P\Hm_{a+2}(2a,1,1)$ for $a\ge3$. We start with the hyperelliptic divisor on $T_3$, which is non-tautological by the proof of Corollary~\ref{cor:multibranch}.

Under the hyperelliptic involution a fixed zero has even order and conjugate zeros have equal orders. For $u$ fixed zeros and $v$ pairs, the branch points and the images of the pairs give a locus of dimension $2g-1+v$, hence of codimension $u+v-1$. Thus we obtain a divisor whenever $u+v=2$. For each prescribed action on the labels the locus is closed by extension of the involution. It is irreducible since moving the image of a pair around a branch point interchanges its two lifts independently of the others.

\proofstep{Restriction to the boundary.}
We use two-level differentials with a varying top in a projectivized stratum $T$ and a fixed bottom. In the multi-scale compactification \cite{BCGGM} retain only the open component and one open boundary divisor $B^\circ$ of this type. After labeling the edges, the prong matchings modulo level rotation form a finite local system on the product of the two open level strata. Fixing the bottom thus gives a finite \'etale cover $\pi\colon S\to T$ and a clutching map $j\colon S\to B^\circ$ \cite[Proposition~4.4 and its proof]{CMZ22}. We take the connected component containing a matching realized by the smoothing in question. Then
\[
 j^*\eta=\pi^*\eta_T,\qquad j^*[B^\circ]\in\Q\pi^*\eta_T .
\]
The first equality follows by restriction to the top level. For the second, pull back the corresponding separating boundary divisor of stable pointed curves in the one-node case and $\delta_{\rm irr}$ in the case of two parallel nodes. The pullback is a positive multiple of $B^\circ$. Its restriction along $j$ is minus the sum of the cotangent classes at the attaching points on top, since the bottom is fixed. Each is a multiple of $\pi^*\eta_T$ \cite[Remark~4.8 and Propositions~4.9 and~7.2]{CMZ22}.

By the cohomology sequence with supports a relation modulo $\eta$ extends to the closures up to a multiple of $[B^\circ]$. Applying $\pi_*j^*$ gives a relation modulo $\eta_T$. If the pullback of a closure is an effective divisor mapping onto a prime divisor of $T$, its pushforward is a positive multiple of that divisor. To determine the support, recall that a limiting involution acts on the stable curve with the prescribed permutation of the labels and has quotient of arithmetic genus zero \cite[Theorem~3.160 and Exercise~3.161]{HarrisMorrison98}.

\proofstep{A hyperelliptic tail and a bridge.}
For $a>3$ take $T_3$ as the top stratum and attach at the order-six zero a fixed double cover of $\mathbb P^1$ of genus $a-3$ with differential of divisor $2a p-8q$ at distinct ramification points. Such a differential exists since $2p\sim2q$ and has zero residue at its only pole $q$. The involution fixes the node and exchanges the simple zeros on top. Conversely, over the hyperelliptic divisor on $T_3$ both involutions act by negation in local coordinates with differentials $z^6dz$ and $w^{-8}dw$. Plumbing by $zw=s$ and scaling the bottom differential by $-s^7$ gives the required smoothing. Thus the hyperelliptic divisor on $T_a$ is non-tautological.

For $a\ge3$ and $b\ge2$ consider the divisor of hyperelliptic curves with both zeros fixed in $\mathbb P\Hm_{a+b+1}(2a,2b)$. When $a=b$ this lies outside the hyperelliptic component, where the zeros are conjugate. Attach the simple zeros of $T_a$ to the two points at infinity of
\[
 v^2=u^{2b-2}-1,\qquad (u-1)^b\,du/v .
\]
This bottom curve has genus $b-2$ and is stable also for $b=2$. The triple poles have opposite residues. The two fixed labels force the involution to preserve each component and it must exchange the nodes, since otherwise the quotient graph contains a cycle. Thus the top lies on the hyperelliptic divisor of $T_a$.

Conversely write such a top as $y^2=F(x)$ with differential $x\,dx/y$, where $F$ is square-free of degree $2a+5$ and $F(0)\ne0$. A smoothing is
\[
 w^2=F(x)(x^{2b-2}-t^{2b-2}),\qquad (x-t)^b\,dx/w .
\]
On top take $y=w/x^{b-1}$. On the bottom put $x=tu$, $w=t^{b-1}\sqrt{F(0)}\,v$ and rescale the differential by $t^{-2}\sqrt{F(0)}$. This proves non-tautologicality for the divisor of two Weierstrass zeros.

\proofstep{Separating the labels.}
We now split Weierstrass zeros of order $2c$ into conjugate pairs of zeros of order $c$. For $(4a,2a)$ with $a\ge2$ split the first zero to obtain $(2a,2a,2a)$. For $(2a,2a)$ with $a\ge3$ split the two zeros successively to obtain $(a,a,a,a)$. In the first family we have three choices of the fixed zero and in the second three pairings of the zeros.

Counting copies of the hyperelliptic pencil in the half-canonical divisor gives parity $1+a+\lfloor a/2\rfloor\bmod 2$ in the first family and odd parity for even $a$ in the second. Thus in each case the three divisors lie over the same component with unordered zeros by \cite{KZ03}. To see that labeling does not split this component, put the zeros on a rational tail attached at the zero $p$ of a minimal stratum, choosing the prescribed parity when defined. For even zero orders the limiting theta characteristics on the top and the tail are $\OO((g-1)p)$ and $\OO(-1)$, respectively, so the parity is unchanged. The tail configurations are connected and a single node gives only one matching up to level rotation. Hence the permutations of equal zeros, which act transitively on the components over the unordered stratum, fix the one obtained by smoothing.

For each splitting attach the rational tail $(z^2-1)^c\,dz$ at its only pole. The involution $z\mapsto-z$ gives equivariant plumbing as above. Since the two components have different genera, the involution must pair the two labels on the tail. Thus only the divisor pairing these labels meets the family. Applying $\pi_*j^*$ to its closure gives a positive multiple of the divisor before splitting. In the second family we obtain the divisor in $(2a,a,a)$ with the order-$2a$ zero fixed, and then, using the other pair, the divisor in $(2a,2a)$ with both zeros fixed. Varying the choice of labels proves independence modulo $\eta$.

For $g\ge6$ the class $\eta$ is nonzero in cohomology by Theorem~\ref{thm:main} and the proof of Corollary~\ref{cor:eta} using cohomology with supports. On $T_3$ this follows from the positive determinant relation in the proof of Corollary~\ref{cor:multibranch}.

\proofstep{A fifth class in genus seven.}
On $\mathbb P\Hm_7(3,3,3,3)$ put $A=p_1+\cdots+p_4$ and take the reduced sum of the divisorial components of $h^0(A)\ge2$ whose general curve is nonhyperelliptic. Use $T=\mathbb P\Hm_7(12)^{\mathrm{even}}$ as top, with attaching point $p$, and put all four zeros on a fixed rational tail with a pole of order fourteen. The closures of the three hyperelliptic divisors miss this family since the top curve is nonhyperelliptic.

Near this boundary write $Y$ for the tail in the universal curve and put $\widetilde A=A+4Y$. Locally at the node the smoothing parameter is a local equation of the boundary, since there is just one edge. Thus $\OO(\widetilde A)$ restricts to $\OO(4p)$ on top and the trivial bundle on the tail. The universal differential $\omega$ vanishes to order thirteen along $Y$, so its divisor contains $3\widetilde A$. On the boundary $h^0(\widetilde A)=h^0(4p)$, which jumps from one to two precisely on $D_4$ by the semigroup table.

We verify that this jump deforms to the interior. Choose $N$ disjoint local sections $R_i$ through smooth points of the top away from $p$, and put $R=\sum R_i$. For $N$ sufficiently large we have $H^1(\OO(\widetilde A+R))=0$ by the normalization sequence, since the bundle is trivial on the tail and a constant section there can take any prescribed value at the node.

Let $f$ be the universal curve. By Riemann--Roch the bundle of lines $\mathbb P(f_*\OO(\widetilde A+R)/\OO)$ has relative dimension $N-4$. Nonconstant functions with poles bounded by $\widetilde A$, up to translation and scale, are cut out by the $N$ simple pole coefficients $b_i$ at the $R_i$. For a local representative $h$, the differentials $h^j\omega$ for $1\le j\le3$ have poles only at the $R_i$. Each residue is divisible by the corresponding $b_i$, so the residue theorem gives
\[
 0=\sum_i\Res_{R_i}(h^j\omega)=\sum_i b_i c_{ij},\qquad 1\le j\le3.
\]
In a local coordinate $z_i$ at $R_i$ we have $c_{ij}=j h(R_i)^{j-1}(\omega/dz_i)(R_i)$ when $b_i=0$. Over a general point of $D_4$ choose three of the $R_i$ at which the limiting function has distinct values. The corresponding Vandermonde minor is invertible, so three equations are redundant. Since $h^0(4p)=2$, the fiber consists of one point. Thus the proper projection is finite near the chosen point of the boundary. The image has codimension at most $(N-3)-(N-4)=1$. It misses the general boundary point where $h^0(4p)=1$. Thus a divisorial branch through the chosen point meets the interior. Its general curve is nonhyperelliptic since the stabilized limit is the nonhyperelliptic top curve.

Conversely, by semicontinuity a limit on this family must lie over $D_4$. Thus applying $\pi_*j^*$ to the closure of the reduced divisor gives a positive multiple of $[D_4]$. Since $[D_4]$ and $[D_5]$ are independent by Proposition~\ref{prop:seven-coh}, the positive coefficients in \eqref{eq:det-even} give $[D_4]\notin\Q\eta_T$. The boundary test therefore separates the fifth class from the preceding four.
\end{proof}

\section*{Appendices}
\appendix
\addtocontents{toc}{\protect\setcounter{tocdepth}{-1}}
\section{Odd zero orders and the lowest weight}\label{app:lowest}
Let $N_\mu$ and $C_\mu$ be the ordinary and Siegel--Veech weighted generating series of connected torus covers, summed over the full stratum. We use the rational normalization of Section~\ref{subsec:hurwitz-ordinary}.

\begin{proposition}\label{thm:lowest}
Suppose that $\mu$ has an odd part and $\Hm(\mu)$ has no hyperelliptic component. Then $N_\mu$ and $C_\mu$ are linearly independent for $g\ge6$ and for the varying strata in lower genus.
\end{proposition}

\subsection{Reduction to simple zeros}
Write $r$ for the number of odd parts, $s$ for the number of even parts, and $k_i=m_i+1$. Thus $r$ is even, and throughout this appendix $r\ge2$. Use the shifted symmetric functions $Q_j$ of \cite[Section~7]{CMZ18}, with $Q_0=1$, $Q_1=0$, $\operatorname{wt}(Q_j)=j$, and the derivation $\partial_2 Q_j=Q_{j-2}$ for $j\ge2$. Let $f_k$ denote the central character of a $k$-cycle. For $k\ge2$ put
\[
 p=\begin{cases}1&k\text{ odd},\\2&k\text{ even},\end{cases}
 \qquad
 a_k=[Q_{p+1}]f_k,\qquad
 \rho_k=\frac{[Q_{p+1}]\partial_2 f_k}{24a_k}.
\]
Here brackets extract a single monomial. We show below that $a_k>0$ and the lowest nonconstant term of $f_k$ is $a_kQ_{p+1}$.

Let $D=q\,d/dq$ and let a subscript in square brackets denote a quasimodular weight. For $w=3r+2s$ and $a=\prod_i a_{k_i}$ we claim
\begin{equation}\label{eq:lowest-reduction}
 (N_\mu)_{[w]}=aD^sN_{1^r},\qquad
 (C_\mu)_{[w]}=aD^s\left(C_{1^r}+\sum_i\rho_{k_i}N_{1^r}\right).
\end{equation}
Indeed, the connected count $N_\mu$ is the joint cumulant of the $f_{k_i}$ for the ordinary $q$-bracket. Recall that for functions $f_1,\ldots,f_n$ this cumulant is
\[
 \sum_{\alpha}(-1)^{|\alpha|-1}(|\alpha|-1)!
        \prod_{B\in\alpha}\Big\langle\prod_{i\in B} f_i\Big\rangle_q,
\]
where $\alpha$ runs over the set partitions of $\{1,\ldots,n\}$. For $C_\mu$ we insert $T_{-1}$ as one further argument, or equivalently replace one block bracket in turn by its covariance with $T_{-1}$ \cite[(50), (55)--(57)]{CMZ18}. Since $r+s\ge2$, constants in any character argument drop out. For a homogeneous block product $f$ of weight $l$, its bracket and its covariance minus $\langle\partial_2 f\rangle_q/24$ both have weight $l$ by \cite[Theorem~16.1]{CMZ18}.

In weight $w$ we take the cumulants of the lowest terms. For $C_\mu$ we also have the correction from weight $w+2$. By the derivation rule it is a sum of ordinary cumulants with one $f_k$ at a time replaced by $\partial_2 f_k/24$. Differentiating a lowest term gives a constant or zero, so only the term two weights higher in the differentiated factor contributes. It gives $a_k\rho_k Q_{p+1}$. Now $Q_3=f_2$ and inserting $Q_2=|\lambda|-1/24$ in a cumulant amounts to applying $D$. This proves \eqref{eq:lowest-reduction}.

In degrees two and three only single rows and single columns contribute to the disconnected count. This gives
\[
 \begin{array}{c|cc}
 & [q^2]&[q^3]\\ \hline
 N_{1^r}&2&2(3^r-1)\\
 C_{1^r}&5/2&2\cdot3^r(49/36)-9/2 .
 \end{array}
\]
Indeed a transposition has central character zero on $(2,1)$, and in degree three we remove one unramified sheet, including its contribution to the weight. Hence $[q^3](C_{1^r}-\frac54N_{1^r})=2(3^{r-2}-1)$. Distinct weights are independent and $D^s$ is injective on $q\Q[[q]]$. This proves Proposition~\ref{thm:lowest} for $r\ge4$. For $r=2$ the genus-two stratum $(1,1)$ is nonvarying with ratio $5/4$. Hence the ratio in weight $w$ is
\begin{equation}\label{eq:forced-lowest}
 R_*=\tfrac54+\sum_i\rho_{k_i}.
\end{equation}

\subsection{The first character coefficients}
Put $h=k/2$, $L_j=(z-h)^{-j}-(z+h)^{-j}$, and
\[
 W(z)=\exp\left(\int_{-h}^h\log(z+u)\,du\right).
\]
All expansions at infinity are formal, with $W(z)=z^k(1+O(z^{-2}))$. The single-cycle Frobenius formula gives
\begin{equation}\label{eq:lowest-frob}
 f_k=-\frac{1}{k^2}[z^{-1}]W(z)
       \exp\left(-\sum_{j\ge1}(j-1)!\,Q_{j+1}L_j\right).
\end{equation}
To see this, take $l\ge\ell(\lambda)+k$, $b_i=\lambda_i+l-i$ and $x=z+l+(k-1)/2$. Murnaghan--Nakayama and the dimension formula give $f_k$ as the sum of
$b_i^{\underline k}\prod_{j\ne i}(b_i-b_j-k)/(b_i-b_j)$ divided by $k$, where $x^{\underline k}=x(x-1)\cdots(x-k+1)$. Thus the Laurent expression before extraction is $x^{\underline k}\prod_i(x-b_i-k)/(x-b_i)$. At the empty partition this is $\prod_{j=0}^{k-1}(z+(k-1)/2-j)$. To expand its logarithm and the change from the empty partition, use
\[
 \sum_{j\ge0} Q_j(\lambda)t^j=
 \frac{t}{2\sinh(t/2)}
 +t\sum_{i=1}^l\left(e^{(\lambda_i-i+1/2)t}-e^{(-i+1/2)t}\right).
\]
Multiplication by $2\sinh(ht)/t$ gives the exponential generating function of the signed power sums of the roots and poles. The $Q_0$ term integrates over $[-h,h]$, giving $\log W$ and hence \eqref{eq:lowest-frob}.

Set $z=h\coth v$ and $y=\sinh v\exp(1-v\coth v)$. Then
\[
 W=(h/y)^k,\qquad S=\sinh^2 v,\quad A=S/v,\quad
 \mathcal D=y\,d/dy=A\,d/dv,\qquad V=A(S')^{p-1},
\]
where $S'=dS/dv$. The solution $v=y+O(y^3)$ of $\mathcal Dv=A$ has strictly positive odd coefficients by induction, since
$A=\sum_{j\ge0}2^{2j+1}v^{2j+1}/(2j+2)!$.
Parity in \eqref{eq:lowest-frob} leaves only weights congruent to $k+1$ modulo two. Using $L_p\,dz=-2h^{1-p}(S')^{p-1}\,dv$, the residue change at infinity gives
\begin{equation}\label{eq:low-coeff}
 a_k=\frac{2h^{k+1-p}}{k^2}[y^k]V>0,\qquad
 \rho_k=\frac{[y^k]V\big((6p-k)S+4p(p+1)S^2\big)}{6k^2[y^k]V}.
\end{equation}
Indeed $\partial_2$ multiplies the exponential in \eqref{eq:lowest-frob} by
$-L_1-\sum_{j\ge1}(j+1)!\,Q_{j+1}L_{j+2}$. The second formula follows by multiplying the first integrand by $((p+1)!L_{p+2}/L_p-L_1)/24$.

\subsection{Monotonicity of the weight correction}
\begin{lemma}\label{lem:low-rho}
The numbers $\rho_k$ are strictly increasing on each parity class. In fact
\begin{equation}\label{eq:shift-identity}
 6\rho_k=\frac{[y^k]v^2\mathcal D V}{[y^k]\mathcal D V}.
\end{equation}
\end{lemma}
\begin{proof}
For $V=A$ or $AS'$ we have
\[
 \mathcal D(v^2\mathcal D V+SV)
 =\mathcal D\big(S(vV)'\big)
 = V\big(6pS+4p(p+1)S^2\big)
\]
by $(S')^2=4S(1+S)$ and $S''=2+4S$. This proves
\eqref{eq:shift-identity} by \eqref{eq:low-coeff}.

On either parity class the upper triangular matrix $B_{jk}=[y^k]v^j$,
$j,k\ge1$, has nonnegative minors of order two. Indeed, put
$c_i=2^{2i+1}/(2i+2)!$ for $i\ge0$ and zero otherwise.
The matrix $M_{jk}=j c_{(k-j)/2}$ of $\mathcal D$ on monomials in
$v$ has this property by log concavity of $c_i$. So do its powers,
by Cauchy--Binet. Since $MB=B\operatorname{diag}(k)$ and
$B_{kk}=1$, we have $B_{jk}=\lim_{a\to\infty}(M^a)_{jk}/k^a$
by upper triangularity, working in any finite truncation.

The coefficients of $\mathcal D V=AV'$ in $v$, read in steps of
two, are strictly log concave on their support. This holds for
$A$ and $S'=\sinh(2v)$ by their factorials and persists under
differentiation and products. For products, multiply the upper
triangular Toeplitz matrices of the two sequences and apply
Cauchy--Binet again. Thus the two coefficient rows of
$\mathcal D V,v^2\mathcal D V$, in this order, have positive
two-column minors starting in degree $p$. Multiplication on the right
by $B$ preserves strict positivity since its diagonal is one.
\end{proof}

The initial values are
\[
\begin{array}{c|rrrrrrrr}
 k&2&4&6&8&10&12&14&16\\ \hline
 \rho_k&0&1/16&5/36&273/1312&1507/5590&187/576&>1/3&>2/5
\end{array}
\]
and $\rho_3=1/9,\ \rho_5=22/95,\ \rho_7=2109/6391,\ \rho_9>33/80$.
These and the initial spin coefficients below follow one column
at a time by the triangular recursion
\begin{equation}\label{eq:initial-column}
 B_{kk}=1,\qquad
 B_{jk}=\frac{j}{k-j}\sum_{1\le i\le(k-j)/2} c_i B_{j+2i,k}
 \qquad (j<k).
\end{equation}

\subsection{The sign of the hook correction}
We return to the notation of \eqref{eq:tw} and \eqref{eq:A}. Put $b=d-1$, $H=H_d^{(2)}$ and $R=\sum t_jw_j/\sum t_j$.

\begin{lemma}\label{lem:hook-sign}
For $b\ge3$ we have
\[
 \sum_j t_j\ge 2-2/b,\qquad
 R\le H+\frac{3}{2b^2}<\zeta(2).
\]
If the maximum is unique, $R\le H$, and for $b\ge7$,
$R\le H-A/(2b)$.
\end{lemma}
\begin{proof}
By \eqref{eq:hook-character} the normalized character for $k<d$ and $0\le j\le b/2$ is
\[
 \frac{\binom{b-j}k-(-1)^k\binom jk}{\binom bk},
\]
nonnegative and nonincreasing by Pascal's identity. The terms $t_j$
on the other half are obtained by reflection. If the multiplicity of $d$
is odd, they alternate with decreasing absolute values up to
the middle. The same holds for $t_j(w_j-H)$ starting at $j=1$.
Indeed the relative increase of $w_j-H$ is at most
$1/((j+1)^2(1-b^{-2}))$, less than the relative increase of
$\binom bj$. Count a central term with half weight on each side.
Since $|t_1|\le1/b$, this gives the count bound and $R\le H$. For a unique maximum and
$b\ge7$ the first two inner terms give
\[
 H-R\ge \frac Ab\left(1-b^{-2}-\frac{5}{2(b-1)}\right)
 \ge\frac A{2b},
\]
since $\sum t_j\le2$ and $w_2-H<5/4$.

For even multiplicity all terms are nonnegative and
$t_j\le\binom bj^{-2}$. The two end terms alone give a denominator
of two. Hence
\[
 b^2(R-H)\le 1+\frac{2(b-3)}{(b-1)^2}\zeta(2)<\tfrac32.
\]
Finally $\zeta(2)-H>1/(b+2)>3/(2b^2)$.
\end{proof}

\begin{proof}[Proof of Proposition~\ref{thm:lowest} for $r=2$]
We compare $R_*=5/4+\sum_i\rho_{k_i}$ with $R$,
including here the varying signatures of genus at most five.
For odd $d\ge9$ or even $d\ge16$ we have $\rho_d>2/5$ by Lemma~\ref{lem:low-rho}. Thus $R_*>\zeta(2)>R$ by Lemma~\ref{lem:hook-sign}. The same follows for
a repeated maximum $d\ge8$ from $2\rho_8>2/5$.

For a unique even maximum $d=8,10,12,14$, the lower bound
$5/4+\rho_d$ already exceeds $H$ for $d=12,14$. For $d=8,10$
any additional contribution of at least $1/9$ suffices, and $5/4+\rho_{10}+\rho_4>H_{10}^{(2)}$.
The remaining possibilities have cycle lengths $(8,2),(8,4)$ or
$(10,2)$. For $(8,2)$ use $R=H_4^{(2)}+1/64$ by
Proposition~\ref{prop:adjacent}, and for the latter two use
$R\le H-A/(2b)$ with $A=3/7,7/9$ respectively. In each case $R_* > R$.

For $d=5,7$ one has $5/4+\rho_d>H$, and $5/4+2\rho_d>\zeta(2)$.
For $d=6$ a unique maximum with any entry in addition to
the second even length gives $R_*\ge 5/4+5/36+1/9>H$.
With a repeated six and any other entry,
$R_*\ge5/4+10/36+1/9>H+3/50$.
The pair $(6,6)$ has a separate hyperelliptic component.
The pairs $(6,2),(6,4)$ are nonvarying by \cite{CM12}.

For $d\le4$ we may assume $s\ge1$, since among the pairs with $s=0$ only $(4,2)$ has no hyperelliptic component and it is nonvarying. The cycle lengths are $(a,c,3^s)$ with $a,c\in\{2,4\}$.

Here $t_1=0$, so $R=H$ and $R_*=5/4+(a+c-4)/32+s/9$.
Equality occurs only for $(2,2,3)$ and $(4,2,3)$, both nonvarying.
\end{proof}

\section{Spin coefficient formulas and comparisons}\label{app:spin-coeff}

\subsection{Character formulas and connected extraction}\label{subsec:spin-formulas}
In the notation of Section~\ref{subsec:spin-hurwitz}, for $\lambda\vdash e$ put $T_{-1}=\sum_{\square\in\lambda}h(\square)^{-2}$
and $f_k=e!\chi_\lambda(k,1^{e-k})/(k(e-k)!\dim\lambda)$.
For a strict partition use $p_{-1}=\sum_{a\in\lambda}1/a$ and
the Sergeev character of \cite[Section~2.3, p.~577]{vIS25}.
Writing $T=z^2-k^2/4$, its Laurent formula for odd $k\ge3$ becomes
\begin{equation}\label{eq:spin-Q-character}
 f_k^{\rm spin}(\lambda)=-\frac1{2k^2}[T^{-1}]
 \prod_{i=1}^{(k-1)/2}(T+i(k-i))
 \prod_{a\in\lambda}\frac{T-a(k+a)}{T+a(k-a)} .
\end{equation}
Indeed $(z+k/2)^{\underline k}$ is $z+k/2$ times the first product,
and $[z^{-1}](z+k/2)R(T)=[T^{-1}]R(T)$.
The possibly disconnected counts are
\cite[Section~6]{CMZ18}, \cite[Proposition~2.20]{vIS25}
\begin{equation}\label{eq:spin-disconnected}
\begin{aligned}
 (U_e,V_e)&=\sum_{\lambda\vdash e}(1,T_{-1}(\lambda))\prod_i f_{k_i}(\lambda),\\
 (U_e^\Delta,V_e^\Delta)&=2^{1-g}\sum_{\lambda\in\mathrm{SP}(e)}
 (-1)^{\ell(\lambda)}(1,p_{-1}(\lambda))\prod_i f_{k_i}^{\rm spin}(\lambda).
\end{aligned}
\end{equation}
In either model $(N_d,C_d)=(U_d,V_d)$. In degree $D=d+1$ the extra unramified sheet of a disconnected cover contributes $(\xi,\xi)$ to the ordinary and weighted counts, where $\xi=1$ in the ordinary model and $\xi=-1$
in the signed model. Suppressing the superscripts, this gives
\begin{equation}\label{eq:spin-extraction}
 (N_D,C_D)=(U_D,V_D)-\xi(U_d,V_d+U_d).
\end{equation}

\subsection{Uniform minimal-degree spin bounds}\label{subsec:spin-bound}
For odd $d\ge5$ set $K_k=d!/(k(d-k)!)$.
\begin{lemma}\label{lem:spin-two-row}
In degree $d$ the full cycle is supported on $(d)$ and
$(a,b)=(d-b,b)$ with $1\le b<d/2$. There
$|f_k^{\rm spin}|\le K_k$ for every odd $3\le k\le d$.
\end{lemma}
\begin{proof}
In \eqref{eq:spin-Q-character} each denominator for $a<k$ cancels
unless $k-a$ is also a part. A single row $a\ge k$ thus gives
$f_k^{\rm spin}=a^{\underline k}/k$ by the residue at $a(a-k)$.
For $a+b=d$ put $D_b=\binom{d-1}b-\binom{d-1}{b-1}$. At $k=d$
the only remaining pole is at $-ab$, giving
$2(-1)^b a!b!/(a-b)=2(-1)^b K_d/D_b$.
For $k<d$ the two single-row terms are multiplied respectively
by $d(a-b\mp k)/((a-b)(d-k))$. Adding them and dividing by $K_k$
gives
\[
 \frac{[x^b](1-x)(1+x)^{d-k-1}(1+x^k)}{D_b}.
\]
This is the normalized character of $(d-1-b,b)$ on a $k$-cycle,
by subtracting the permutation characters on subsets of sizes
$b$ and $b-1$. Its dimension $D_b$ is at least two.
\end{proof}

We compare the means $R=C_d/N_d$ and $R^\epsilon=C_d^\epsilon/N_d^\epsilon$ before subtracting any hyperelliptic component. For $d\ge5$ we claim that
\begin{equation}\label{eq:parity-control}
 R^{\rm odd}<R<R^{\rm even},\qquad
 |R^\epsilon-R|<\tfrac74\,2^{1-g}\quad(n\ge2,\ g\ge6).
\end{equation}

Put $t=2^{1-g}$, $K=\prod_i K_{k_i}$, $P=N_d/K=\sum_j t_j$ and
\[
 Q=\frac{N_d^\Delta}{tK},\qquad F=\frac{C_d^\Delta-RN_d^\Delta}{tK}.
\]
By \eqref{eq:spin-split} we have
\[
 \big(P+(-1)^\epsilon tQ\big)(R^\epsilon-R)=(-1)^\epsilon tF.
\]
We first show that $0<F<11/4$.

Write $b=d-1$, $H=H_d^{(2)}$ and $p_j=1/j+1/(d-j)$. By Lemma~\ref{lem:hook-sign} and the first term of the alternating sum in its proof,
\[
 \frac98<H-\frac{1-b^{-2}}{b-1}\le R<\frac{33}{20}.
\]
For even multiplicity of the maximum we already have $R\ge H$. Thus $4/d\le p_j\le5/4\le2R-4/d$. Separating the single row in Lemma~\ref{lem:spin-two-row} gives
\[
 |Q+1|\le L\coloneqq\sum_{j=1}^{b/2}\frac2{D_j},\qquad
 |F-(R-1/d)|\le L(R-4/d),
\]
where $D_j$ is as in the proof of the lemma.

For $b=4,6,8$ we have $L=5/3,46/45,3/5$, respectively. For $b\ge10$ and $j\ge2$ we have $D_j\ge2(b-1)$, since $D_2=b(b-3)/2$ and $D_j\ge\binom b3/(b/2+1)$ for $j\ge3$. Hence $L\le2/3$ for $b\ge8$, giving $0<F<5R/3<11/4$. For $b=4,6$ substitution gives $0<F<11/4$, using $R\le H+3/32<8/5$ for $b=4$.

Since $P\ge2-2/b>t|Q|$, both counts are positive. This gives the strict ordering and $R^\epsilon-R=O(2^{-g})$ for every $n$. If $n\ge2$, then $P\ge5/3$ also for $b=4$, where $t_1\ge-1/16$ gives $P\ge15/8$. For $g\ge6$ we thus have $P-t|Q|\ge5/3-(1+5/3)/32=19/12$, proving \eqref{eq:parity-control}.

\subsection{The lowest weight in the two spin components}\label{app:spin-lowest}
\begin{proposition}\label{prop:spin-lowest}
Suppose that $\mu=(2u_1,\ldots,2u_n)$ admits no hyperelliptic component. The ordinary and weighted series on each spin component are linearly independent for $g\ge6$ and on the varying components in lower genus.
\end{proposition}
\begin{proof}
As in Appendix~\ref{app:lowest}, we compare the ratio determined by the lowest weight with that in minimal degree. For $(2^n)^{\mathrm{even}}$ the first two weights vanish, and we treat this case separately.

Write $k_i=2u_i+1$. For odd $k=2b+1\ge3$ put
$F_k=2^{-b}f_k^{\mathrm{spin}}$, absorbing the factor $2^{1-g}$
in \eqref{eq:spin-disconnected}. By \cite[Corollary~2.21 and proof of Theorem~2.23]{vIS25} the signed connected series are strict-partition cumulants of the $F_{k_i}$, with $p_{-1}$ inserted for the weighted series. On strict partitions use the generators
$P_j=\sum_i\lambda_i^j+B_{j+1}/(2(j+1))$ for odd $j>0$,
of weight $j+1$, with $B_j$ the Bernoulli numbers.
With $h=k/2$ and the notation of \eqref{eq:lowest-frob}, we have
\[
 f_k^{\mathrm{spin}}
 =-\frac{1}{2k^2}[z^{-1}] W(z)\cosh v\,
 \exp\left(-2\sum_{j\ge1,\ j\ \mathrm{odd}}P_j L_j/j\right).
\]
Indeed, expand the logarithm of the rational factors in \eqref{eq:spin-Q-character} to get the exponential with unshifted power sums.
The logarithm of the prefactor $(z+h)^{\underline k}$ is
\[
 \log W(z)+v-\sum_{j\ge1,\ j\ \mathrm{odd}}
 \frac{B_{j+1}}{j(j+1)}L_j,
 \qquad v=\tfrac12\log\frac{z+h}{z-h},
\]
by Euler--Maclaurin applied formally to $\log(z+u)$ on $[-h,h]$.
The Bernoulli terms cancel after shifting to $P_j$. Only the even
part $\cosh v$ of $e^v$ contributes, by parity in $z$.

Set $K=A\cosh v=\mathcal D\sinh v$. The same substitution as in
\eqref{eq:low-coeff} gives
\begin{equation}\label{eq:spin-first-coeff}
 \tau_k=\frac{[P_1]F_k}{a_k}
     =\frac{[y^k]K}{2^b[y^k]A},\qquad
 \sigma_k=-\frac{[P_1]\partial_{P_1}F_k}{24[P_1]F_k}
     =\frac{[y^k]KS}{3k[y^k]K}.
\end{equation}
The minus sign in $\sigma_k$ comes from \cite[Corollary~2.3]{vIS25}, where the covariance plus $\langle\partial_{P_1}f\rangle/24$ has pure weight.

For $n\ge2$ put $x=(-1)^{\epsilon+1}\prod_i\tau_{k_i}$ and $D=q\,d/dq$. We claim that in weight $2n$ the ordinary and weighted series of parity $\epsilon$ are respectively
\begin{equation}\label{eq:spin-leading}
 \frac{\prod_i a_{k_i}}2 D^{n-1}G_2
 \left(1+x,\ 1+\sum_i\rho_{k_i}+x\left(1+\sum_i\sigma_{k_i}\right)\right).
\end{equation}
Indeed, inserting $n-1$ copies of $Q_2$ or $P_1$ amounts to applying $D^{n-1}$ as in \eqref{eq:lowest-reduction}. The remaining bracket, with or without the weight observable, has weight two up to a constant killed by $D$. Since the quasimodular forms of weight two for the full modular group are spanned by $G_2=-1/24+q+\cdots$, it suffices to compare the coefficients of $q$.

Subtracting the empty-partition values in the cumulant leaves only the single block in degree one, with sign $+1$ for ordinary partitions and $-1$ for strict partitions. At $(1)$ both size functions increase by one and both weight observables equal one. The two sums in \eqref{eq:spin-leading} are the corrections from the next weight by the derivation rule. Thus for $x\ne-1$ the ratio is
\begin{equation}\label{eq:spin-forced}
 R_* = 1+\sum_i\frac{\rho_{k_i}+x\sigma_{k_i}}{1+x}.
\end{equation}

\proofstep{Comparison of the two corrections.}
For $k\ge5$ odd we have $\rho_k>\sigma_k$. To see this, use
brackets for $[y^k]$ and put $Z=SA$, $J=v^2\mathcal DA$.
Then
\[
 6k\rho_k=\frac{[J]}{[A]},\qquad
 6k\sigma_k=2\frac{[SK]}{[K]}\le2\frac{[Z]}{[A]}.
\]
Indeed, the coefficient ratios of $Z=SA$ and $A$ in $v$ increase by log concavity of the coefficients of $A$. This remains true in $y$ by the nonnegative minors in Lemma~\ref{lem:low-rho}. Multiplying both series by $\cosh v$ thus gives $[SK]/[K]\le[Z]/[A]$.

It remains to compare $[J]$ and $2[Z]$. Since $J=(vZ'-Z)/2$, we have
\[
 [v^m](J-2Z)=\tfrac12(m-5)[v^m]Z.
\]
Only the coefficient of $v^3$ is negative. By \eqref{eq:initial-column}, $([J]-2[Z])/(6k[A])=700/15237$ for $k=9$. For odd $m>3$ the same minors show that $B_{mk}/B_{3k}$ is nondecreasing in odd $k\ge3$. Hence $[J]>2[Z]$ for $k\ge9$. For $k=5,7$ the inequality $\rho_k>\sigma_k$ follows directly from \eqref{eq:spin-first-coeff}.
Also $\rho_3=\sigma_3=1/9$, $\tau_3=1$, and $\tau_k<1$
for $k\ge5$. Indeed $A'+1\ge2\cosh v$ coefficientwise gives
$2K\le(\mathcal D+1)A$, so
$\tau_k\le(k+1)2^{-(k+1)/2}$.

\proofstep{Comparison with minimal degree.}
Suppose $d\ge5$, so $|x|<1$. By \eqref{eq:parity-control} it suffices for $g\ge6$ to show
\[
 R_*^{\rm odd}>R,\qquad R_*^{\rm even}>R+\tfrac74\,2^{1-g}.
\]
Each summand $u_k(x)=(\rho_k+x\sigma_k)/(1+x)$ in \eqref{eq:spin-forced} decreases with $x$ for $k\ge5$ and is constant for $k=3$. Since $|x|\le\tau_k$, we have $u_k(x)\ge u_k(\tau_k)$ in odd spin and $u_k(x)\ge\rho_k$ in even spin. We use the bounds
\[
\begin{array}{c|ccccccc}
 k&3&5&7&9&11&13&\ge15\\ \hline
 u_k(\tau_k)\ \ge &1/9&1/5&2/7&37/100&9/20&1/2&14/25
\end{array}
\]
Indeed, for $k=2b+1$ we have
\[
 6k\,u_k(\tau_k)=\frac{[2^bJ+2SK]}{[2^bA+K]}.
\]
Thus \eqref{eq:initial-column} gives the bounds up to $k=13$ as well as
$u_9(\tau_9)<3/8$, $\rho_{11}>12/25$ and $\rho_{15}>3/5$.
For $k\ge15$ we have $\rho_k\ge\rho_{15}$ and $\tau_k\le1/16$, giving the last bound.

Suppose $g\ge7$, so the error in even spin is at most $7/256$. For $d\le9$, Lemma~\ref{lem:hook-sign} gives
\[
 R<1.57,\qquad R+7/256<1.60.
\]
Since $\sum_i(k_i-1)\ge12$, in even spin the sum in \eqref{eq:spin-forced} exceeds $12/20$ by $\rho_k>(k-1)/20$ for $k\le9$. In odd spin it is at least $12/21$ for $d\le7$ by $u_k(\tau_k)\ge(k-1)/21$. For $d=9$ the other lengths contribute at least $1/5$ since $\sum_{i\ge2}(k_i-1)\ge4$, giving $37/100+1/5=0.57$.

For $d\ge11$ there is at least one other zero, contributing at least $1/9$. For a unique maximum $d=11,13$ we have $R\le H_d^{(2)}$ and
\[
 H_d^{(2)}-1 < u_d(\tau_d)+1/9,\qquad
 H_d^{(2)}-1+7/256 < \rho_d+1/9.
\]
For a repeated maximum both sums are at least $9/10$. For $d\ge15$ the bounds $14/25+1/9$ and $3/5+1/9$ suffice even with $R$ replaced by $\zeta(2)$.

In genus six the error in even spin is at most $7/128$. Here $R<1.48$ for $d=5,9$ and $R<1.485$ for $d=7$. Indeed, for $d=5$ there is a $3$-cycle, so $t_2=0$, and $t_1\le1/64$. For the other three signatures, listed by cycle lengths, the alternating estimate in Lemma~\ref{lem:hook-sign} gives
\[
 R\le H_d^{(2)}-|t_1|(1-b^{-2})+\tfrac54|t_2|,\qquad b=d-1,
\]
where $(|t_1|,|t_2|)$ is $(5/64,5/392)$ for $(9,3)$, $(1/36,0)$ for $(7,5)$ and $(1/24,1/375)$ for $(7,3,3)$.

In odd spin the sum is at least $1/2$ for $d=5$, $2/7+1/5$ for $d=7$ and $37/100+1/9$ for $d=9$. In even spin it exceeds $0.545$ for $d\le7$ since $\rho_k>0.109(k-1)/2$ there. For $(9,3)$ we have $x=-\tau_9$ and $u_9(-\tau_9)\ge2\rho_9-u_9(\tau_9)>9/20$.

In genus five the remaining varying cases give the following
comparisons $R^\epsilon<R_*^\epsilon$ directly by
\eqref{eq:tw}, Lemma~\ref{lem:spin-two-row} and \eqref{eq:spin-forced}:
\[
 (7,3)^{\rm even}:\ \frac{467}{315}<\frac{25867}{16695},\qquad
 (5,3,3)^{\rm even}:\ \frac{13693}{9225}<\frac{73}{45},\qquad
 (5,3,3)^{\rm odd}:\ \frac{13688}{9675}<\frac{64}{45}.
\]

\proofstep{The cancellation for double zeros.}
It remains to consider $\mu=(2^n)$. Here $x=(-1)^{\epsilon+1}$. In odd spin \eqref{eq:spin-leading} gives $R_*=1+n/9$, whereas in even spin both entries vanish. To find the first nonzero weight in even spin, write modulo constants
\[
 f_3=2Q_4-\tfrac12 Q_2^2+\tfrac38Q_2,\qquad
 F_3=\tfrac16 P_3-\tfrac12 P_1^2+\tfrac38P_1 .
\]
In the ordinary and strict brackets take $(f,X,\partial)$ to be $(f_3,Q_2,\partial_2)$ and $(F_3,P_1,-\partial_{P_1})$, respectively. Write $f[z]$ for $f$ with each term of weight $2i$ multiplied by $z^i$. For $t=z/(1-z)$ we obtain modulo constants
\[
 \frac{f[z]}{z(1-z)}=\frac38 X+t f,\qquad
 \frac{(\partial f)[z]}{24z}=\frac{X}{24}.
\]

The correction from weight $2i$ acquires the factor $z^{i-1}$ instead of $z^i$. Hence to the weighted cumulant of the $f[z]$ we add the ordinary cumulants with one entry at a time replaced by $(1-z)(\partial f)[z]/24$. After division by $(z(1-z))^n$, each copy of $X$ gives a derivative and contributes $(1/24)/(3/8)=1/9$ to the correction. Thus the coefficient of $t^j$ for $1\le j\le n$ is
\[
 \binom nj(3/8)^{n-j}D^{n-j}
 \left(N_{2^j}^\epsilon,\,
 C_{2^j}^\epsilon+\tfrac{n-j}{9}N_{2^j}^\epsilon\right).
\]
In even spin the constant term vanishes by \eqref{eq:spin-leading} and the linear term vanishes since $\Hm_2(2)$ has odd spin. The quadratic term comes from $\Hm_3(2,2)^{\hyp}$, with ratio $14/9$. Thus the first nonzero weight is $2n+4$ and $R_*=14/9+(n-2)/9=4/3+n/9$.

In degree three the ordinary character values on $(3),(2,1),(1^3)$
are $2,-1,2$ and the scaled strict values on $(3),(2,1)$ are $1,-2$.
Putting $u=(-1/2)^n$, they give
\[
 (2N_3^\epsilon/2^n,R_3^\epsilon)=
 \begin{cases}
 (3,(38+16u)/27)& n+\epsilon\ \text{even},\\
 (1+2u,11/9)& n+\epsilon\ \text{odd}.
 \end{cases}
\]
For $n\ge3$ the ratio is at most $13/9$. Comparison gives
$R_*>R_3^\epsilon$ except in odd spin at $n=3$, where equality
holds. This last case is nonvarying.
\end{proof}

\section{The first two degrees for the signatures with a hyperelliptic component}\label{app:exception-finite}
\subsection{Two ordinary character identities}\label{subsec:adjacent-identity}
Write $R_e=C_e/N_e$ for the connected mean in the full stratum.
The ordinary formulas in \eqref{eq:spin-extraction} apply to arbitrary
signatures, since in degree $d+1$ a component containing the $d$-cycle
leaves room only for one unramified sheet.

\begin{proposition}\label{prop:adjacent}
For $\mu=(d-1)$, $d=2m+1\ge5$, we have
\[
 R_d=H_m^{(2)}+1/d^2,\qquad
 R_d-R_{d+1}=\frac{4(d-3)}{(d-2)(d-1)^2(d+1)}.
\]
For $\mu=(d-1,1)$, $d=2m\ge4$, the first formula holds and $R_d=R_{d+1}$.
\end{proposition}
\begin{proof}
For both signatures we recover the weighted count by differentiating a polynomial with prescribed roots. Write $c=0,1$, respectively, $d=2m+1-c$, $N=d+1$, and put
\[
 F_e(z)=\sum_{\lambda\vdash e} f_d(\lambda) f_2(\lambda)^c
 \prod_{\square\in\lambda}(1-z/h(\square)^2),\qquad
 P_a(z)=(1-z/d^2)\prod_{j=1}^a(1-z/j^2).
\]
Thus $F_e(0)=U_e$ and $-F'_e(0)=V_e$. In degree $d$ write $b=d-1$ and $p_j(z)=\prod_{i=1}^j(i^2-z)/j!$. The hook and content formulas give
\[
 F_d(z)=(d/2)^c(1-z/d^2)
 \sum_{j=0}^b(-1)^j(b-2j)^c p_j(z)p_{b-j}(z).
\]
Each summand contains the roots $1^2,\ldots,m^2$. Its coefficient of $z^{b-k}$, summed over $j$, is up to a common scalar an alternating binomial sum of a polynomial in $j$ of degree at most $2k+c$. Indeed the power sums of the squared lengths on the two arms are $S_i(j)+S_i(b-j)$, where $S_i(x)=\sum_{l=1}^x l^{2i}$ is a polynomial of degree $2i+1$. The top powers cancel, and Newton's identities give the bound. For $b-k>m$ the degree is less than $b$. Hence $F_d=U_dP_m$.

In degree $N$, Pieri's rule applied to the full cycle gives the two extremal partitions and $(N-j,2,1^{j-2})$, $2\le j\le N-2$, the latter with character $(-1)^{j-1}$. Their hook lengths are
\[
 \{d,N-j,j,1\}\sqcup\{1,\ldots,N-j-2\}\sqcup\{1,\ldots,j-2\}.
\]
In particular $P_{m-1+c}$ divides $F_N$. Let $E_k(j)$ be the elementary symmetric function given by the squared-hook power sums
\[
 S_i(N-j-2)+S_i(j-2)+d^{2i}+(N-j)^{2i}+j^{2i}+1 .
\]
This includes the extremal partitions at $j=0,N$ since $S_i(-2)=-1$. The power sum has degree at most $2i$ with leading coefficient $d$. Thus $E_k$ has degree at most $2k$ with $[j^{2k}]E_k=\binom dk$. By the dimension and content formulas
\begin{multline*}
 [z^{N-k}]F_N(z)=\frac{(-1)^{N-k}(d/2)^c}{d^2 N!}
 \sum_{j=0}^N(-1)^{j-1}\binom Nj\\
 \cdot (j-1)(N-j-1)(N-2j)^c E_k(j).
\end{multline*}
The polynomial in the alternating sum has degree at most $2k+2+c$. Comparing with $N$ gives $\deg F_N\le m+2$ and
$[z^{m+2}]F_N=(-1)^{m+2}d^{c-2}\binom d{m-c}$.

To evaluate $U_d$ we use the hook sum at zero and the beta integral
\[
 B_j=\sum_{i=0}^j(-1)^i i!(j-i)!=2(j+1)!/(j+2)\quad(j\ \text{even}).
\]
For $c=1$, writing $(b-2i)i!(b-i)!=i!(b-i+1)!-(i+1)!(b-i)!$ gives $U_d=d(m!)^2\binom{2m}{m-1}$. Thus the leading coefficient above gives $F_N=P_m(U_N-U_d z)$. Differentiating at zero and removing the unramified sheet gives $R_N=R_d$. Indeed, the connected count in degree $N$ is positive since a transposition can join the fixed letter to the $d$-cycle, producing an odd full cycle, which is a commutator.

For $c=0$ we have $U_d=B_{d-1}$ and
\[
 U_N=2d(d-1)!+B_{d-1}-d B_{d-3}.
\]
Indeed the nonextremal sum at zero is
$-\sum_{i=0}^{d-3}(-1)^i(i+2)(d-1-i)i!(d-3-i)!$, and
$(i+2)(d-1-i)=(i+1)(d-2-i)+d$.
The leading coefficient gives $Q=F_N/P_{m-1}=U_N+Lz+U_d z^2/m^2$.
At $z=m^2$ only $j=m+1$ survives. Its hook lengths, using
$\prod_{i=1}^{m-1}(1-m^2/i^2)=(-1)^{m-1}\binom{2m-1}m$,
give $Q(m^2)=U_d d(m-1)/(2m^2)$. Differentiating at zero and
removing the unramified sheet gives
\[
 (U_N-U_d)(R_d-R_N)=U_N/m^2+L+U_d
 =Q(m^2)/m^2.
\]
Substitution of $U_d$ and $U_N$ proves the formula for the difference.
\end{proof}

\subsection{Hyperelliptic counts}
For the two signatures with a separate hyperelliptic component put
\[
 (d,s)=
 \begin{cases}
 (2g-1,3)&\text{for }\mu=(2g-2),\\
 (g,4)&\text{for }\mu=(g-1,g-1).
 \end{cases}
\]
Here $d$ is the minimal degree and $s$ counts the pillowcase corners
with involution monodromy. Write $H_e$ for the hyperelliptic count
in degree $e$.

\begin{lemma}\label{lem:hyp-tree}
For $d\ge2$ we have
\[
 H_d=\frac{s}{d(d-1)}\binom{(s-1)d}{d-2},\qquad
 H_{d+1}=\frac{s(s-1)}{d+1}\binom{(s-1)d-2}{d-1}.
\]
\end{lemma}
\begin{proof}
The hyperelliptic involution descends to $z\mapsto c-z$ on the
torus, fixing the unique branch value or exchanging the two labeled
ones. In degrees $e=d,d+1$ the resulting sphere cover of the pillowcase
has profile $(d,1^{e-d})$ over a corner for one zero and over a fifth point for two zeros.
At the remaining $s$ corners the monodromies are involutions, allowing
the identity, with $2e-d-1$ transpositions in all by Riemann--Hurwitz.
Conversely the normalized fiber product with the torus recovers the
hyperelliptic cover, branched over the $2g+2$ odd-index preimages
of the corners. Automorphisms downstairs lift uniquely over the
fixed torus, and those upstairs descend since they commute with
the hyperelliptic involution. Thus the weights agree.

Represent the transpositions by edges on the $e$ labeled sheets,
colored by their corners. Count connected graphs with distinct
colors at each vertex whose product in color order has the
distinguished profile, and divide by $e!$.

For $e=d$ the graph is a tree. Its product is a full cycle since
every edge joins two previously disjoint components.
Let $F=F(x)$ be the exponential generating series of rooted colored
trees with a specified color forbidden at the root. Each of the
other colors may carry one subtree, so $F=x(1+F)^{s-1}$.
Rooting without a forbidden color gives
$dH_d=[x^d]x(1+F)^s=[x^d]F(1+F)$.

For $e=d+1$ the graph has one cycle, possibly two parallel edges.
Only the edge closing this cycle splits a permutation cycle, and
all others merge two. The product therefore has two cycles and has
type $(d,1)$ exactly when it fixes a vertex. Following this vertex
gives a nonempty closed trail, necessarily around the unique cycle in
increasing colors $c_1<\cdots<c_\ell$. For the vertex to return,
extra edges at the start must have colors strictly between $c_1$
and $c_\ell$, and at the vertex between $c_i,c_{i+1}$ strictly
outside that interval $[c_i,c_{i+1}]$. These conditions suffice,
leaving $(c_\ell-c_1-1)+\sum_{i<\ell}(s-1-c_{i+1}+c_i)
=\ell(s-1)-s$ places for subtrees. The unique fixed vertex and
the order of traversal determine the cycle without further symmetry
factors. Hence
\[
 H_{d+1}=[x^{d+1}]
 \sum_{\ell=2}^s\binom s\ell x^\ell(1+F)^{\ell(s-1)-s}
 =[x^{d+1}]\left(1-\frac{1+sF}{(1+F)^s}\right).
\]
Lagrange inversion in the two coefficient formulas gives the claim.
\end{proof}

In the minimal case the hyperelliptic theta characteristic has
$1+\lfloor(g-1)/2\rfloor$ sections. In the equal-zero case with odd
$g$ it has $(g+1)/2$ sections. Indeed the first is $(g-1)$ times
a Weierstrass point and the second is $(g-1)/2$ times a fiber
of the hyperelliptic pencil. The hyperelliptic components are nonvarying, with ratio
\cite[Section~2.3]{EKZ14}
\begin{equation}\label{app:exception-finite:eq:hyperR}
 R_{\hyp}=\frac{\pi^2}{3}\carea(\Hm(\mu)^\hyp)=
 \begin{cases}
 g(2g+1)/(3(2g-1)),&\mu=(2g-2),\\
 (g+1)(2g+1)/(6g),&\mu=(g-1,g-1).
 \end{cases}
\end{equation}

\subsection{The nonhyperelliptic components}

\begin{theorem}\label{app:exception-finite:thm:final}
Let $\mathcal C$ be a nonhyperelliptic component of $\Hm(2g-2)$
or $\Hm(g-1,g-1)$ for $g\ge6$, or of $\Hm(4,4)$ in genus five.
In degrees $d$ and $D=d+1$ its connected counts are positive and
\[
 \frac{C_d(\mathcal C)}{N_d(\mathcal C)}
 \ne \frac{C_D(\mathcal C)}{N_D(\mathcal C)} .
\]
\end{theorem}
\begin{proof}
We show that the mean in degree $d$ is larger. For a count $x$ and its weighted count $y$ put $L_t(x,y)=y-tx$. Its sign compares the mean with $t$, and $L_t\ne0$ implies $x>0$. For one zero we take $t$ to be the mean in degree $d$. For two equal zeros and $d\ge8$ we choose $t$ strictly between the two means.

For $n=1,2$ zeros put $k_e=e!/(d(e-d)!)$, $K_e=k_e^n$ and $v(t)=(1,t)$. In \eqref{eq:spin-disconnected} and \eqref{eq:spin-extraction} we separate the two parities by \eqref{eq:spin-split} for odd $d$ and take only ordinary counts for even $d$. We then subtract $H_e v(R_{\hyp})$ from the family containing the hyperelliptic component by Proposition~\ref{prop:criterion}.

The ordinary diagrams are given in the proof of Proposition~\ref{prop:adjacent}. For odd $d$ the signed terms in degree $d$ are given by Lemma~\ref{lem:spin-two-row}. In degree $D$ the row again has $f_d^{\rm spin}/k_D=1$. By the same pole cancellation the only other possibility is to
append a part one to $(d)$ or $(a,b)$ with $a+b=d$, $a>b\ge2$.
Evaluating the extra factor in \eqref{eq:spin-Q-character} at $0$
or $-ab$ multiplies the normalized characters respectively by
\[
 -\frac1{d-1},\qquad \frac{(a+1)(b+1)}{D(a-1)(b-1)} .
\]

\proofstep{One zero.}
Here $d=2g-1\ge11$. Put $m=(d-1)/2$, $\theta=2^{1-g}$ and
\[
 S_e=\frac{(N_e^\Delta,C_e^\Delta)}{\theta K_e},\qquad
 h_e=\frac{H_e}{K_e},\qquad M_e=\frac2{K_e}(N_e(\mathcal C),C_e(\mathcal C)).
\]
By Proposition~\ref{prop:adjacent} and its proof, the ordinary counts divided by $K_e$ are $A=2d/D$ and $WA$, where $W=1-(d-1)^{-2}$. Thus
\[
 M_d=A v(R_d)+\sigma\theta S_d-2\iota h_d v(R_{\hyp}),
\]
and similarly for $M_D$ with $A$ replaced by $WA$. Here $\sigma=(-1)^\epsilon$ and $\iota$ indicates agreement with the hyperelliptic parity.

By Section~\ref{subsec:spin-bound} the two-row terms give $\|S_d\|_\infty\le1+(5/4)(2/3)<2$. By Lemma~\ref{lem:hyp-tree},
\[
 h_dR_{\hyp}=\frac1{2d!}\binom{2d}d<\frac1{100},\qquad
 \frac{h_D}{h_d}=\frac{d(d+2)}{D(2d-1)}\in(1/2,W).
\]
Since $7/5<R_d<5/3$, $\theta\le1/32$ and $R_{\hyp}>2$, the count in degree $d$ is positive and its mean $\rho$ satisfies $6/5<\rho<2$.

Since $L_\rho(M_d)=0$, we compare $WM_d$ with $M_D$ to cancel the ordinary unweighted counts. Putting $\delta=R_d-R_D$ and $Z=WS_d-S_D$, we obtain
\[
 -L_\rho(M_D)=WA\delta+\sigma\theta L_\rho(Z)
      -2\iota(Wh_d-h_D)(R_{\hyp}-\rho).
\]
By Proposition~\ref{prop:adjacent}, $d^3WA\delta>8d(d-3)/(d-1)^2>7$. Since $0<2(Wh_d-h_D)<h_d$, to prove $L_\rho(M_D)<0$ it suffices to show
\[
 d^3\big(\theta|L_\rho(Z)|+h_d(R_{\hyp}-\rho)\big)<7.
\]

For $2\le b\le m$ put
\[
 x_b=\frac{2b!(d-b)!}{(d-2b)(d-1)!},\qquad
 y_b=\frac d{b(d-b)},\qquad z_b=\frac{2d}{(b-1)(d-b-1)}.
\]
Appending a part one multiplies the normalized character $(-1)^b x_b$ by $(1+z_b)/D$. The term $1/D$ cancels in \eqref{eq:spin-extraction}. Separating the row and $b=1$ gives
\[
 Z=-\frac{d\delta}{4}v\left(\frac D{d-1}\right)
 +\sum_{b=2}^m(-1)^b x_b
       \left(Wv(y_b)+\frac{z_b}{D}v(1+y_b)\right).
\]

Each coordinate of the unsigned summand is log convex in $b$, being a sum of products of positive log convex sequences. Splitting each coordinate at its minimum, we can write the alternating sum as $u+(-1)^m u'$, with $u,u'$ bounded between zero and the respective endpoint terms. For $d\ge13$ we have
\[
 d^2(x_2+x_m)=\frac{4d^2}{(d-1)(d-4)}
 +\frac{2d^2(m+1)}{\binom{2m}m}<9,
\]
since both terms decrease from $m=6$ on. For $x,y\ge0$ we have $|L_\rho(x,y)|\le\max\{\rho x,y\}$. As $y_b<1$, $z_b<3$, $1<D/(d-1)<\rho$ and $d^3\delta<4$, we obtain
\[
 d^2|L_\rho(Z)|<1+2(1+3/14)\cdot9<23.
\]
Consequently the two terms after multiplication by $d^3$ are bounded by $23d\theta$ and $d^3h_dR_{\hyp}$. These are less than five and two, respectively, at $d=13$ and decrease thereafter.

For $d=11$ the four terms of the sum give $0<Z_1<1/200$ and $0<Z_2<1/50$. Hence $d^3\theta|L_\rho(Z)|<1$ and $d^3h_d(R_{\hyp}-\rho)<d^3h_d(R_{\hyp}-6/5)<6$, as desired.

\proofstep{Two equal zeros.}
Here $d=g$. For $d=5,6,7$ each character sum has at most seven terms. The pairs $(N_e(\mathcal C),C_e(\mathcal C))$ below give the assertion.
\[
\begin{array}{c|rr}
 &d&D\\\hline
 5\ {\rm even}&(628,4856/5)&(19165,28936)\\
 5\ {\rm odd}&(521,3641/5)&(20230,28226)\\
 6&(29832,136514/3)&(1381824,2061008)\\
 7\ {\rm even}&(531260,822628)&(32428438,49414218)\\
 7\ {\rm odd}&(538306,5787420/7)&(33000744,49619128)
\end{array}
\]

Suppose $d\ge8$. The inner hooks in degree $d$ contribute a term of order $d^{-2}$, whereas the corresponding terms in degree $D$ are of order $d^{-4}$. We take $t=h+2/(3d^2)$, where $h=H_d^{(2)}$.

Put $r=D^{-2}$ and divide the ordinary disconnected counts by $2K_e$, writing the pairs as
\[
 (1+a,h(1+a)+w),\qquad (1+b,(h+r)(1+b)+y).
\]
By the hook formula, keeping the first inner pair for $w$ gives
\begin{align*}
 a&=\tfrac12\sum_{i=1}^{d-2}\binom{d-1}i^{-2}
 \le\frac{1+2(d-4)/(d-2)^2}{(d-1)^2}<\frac8{5d^2},\\
 w&\ge\frac{1-(d-1)^{-2}}{(d-1)^2}>\frac{1+2/d}{d^2}.
\end{align*}
In degree $D$ the dimension of the diagram indexed by $j$ divided by $\binom{d-1}{j-1}$ is $D(j-1)(D-j-1)/(j(D-j))\ge3D/7$. Its moment exceeds $h+r$ by at most $1+d^{-2}+H_D^{(2)}<3$. Hence $b\le(7/3)^2ra<9r/d^2$ and $y\le3b$.

Removing the unramified sheet cancels the term $r$ from the two outer diagrams. Thus by \eqref{eq:spin-extraction} the values of $L_t$ on the ordinary connected pairs are
\[
 w-\frac{2(1+a)}{3d^2},\qquad
 y+r(b-a-w)-\frac2{3d^2}\big(1+b-r(1+a)\big).
\]
It suffices to show that after separating the components the first is positive and the second negative.

For odd $d$ we add the signed counts with sign $(-1)^\epsilon$, omitting the common division by two. In degree $d$ the sum of squared normalized spin characters off the single row is at most $2(d-1)/(d-2)^2<1/3$, since $D_j=(d-2j)\binom dj/d\ge d-2$. Indeed, for $j\ge3$ we have $\binom dj\ge\binom d3$.

In degree $D$ the factor for appending a part one to $(a,b)$ with $b\ge2$ is at most $9/(2D)<1/2$ since $a\ge5$. Including $(D)$, $(d,1)$ and the connected correction gives an absolute sum at most $1+(d-1)^{-2}+1/12+4r/3<4/3$. Each weight differs from $t$ by less than $5/3$, including the extra unit in \eqref{eq:spin-extraction}. The contribution to $L_t$ in either degree is therefore bounded by
\[
 \frac53\cdot\frac43\,2^{-d}<\frac{10}{3d^3}.
\]

Since $R_{\hyp}>t$, we need to bound the hyperelliptic contribution only in degree $d$. By Lemma~\ref{lem:hyp-tree}, $d^4R_{\hyp}H_d/K_d<5$ at $d=8$ and its successive ratio is $3(d+1)^2(3d+1)(3d+2)/(2d^5(2d+1))<1$.

Let $E=0$ for even $d$ and $E=10/(3d)$ for odd $d$. Since $b<a$ and $y\le3b$, multiplication by $d^2$ gives the respective lower and upper bounds
\begin{align*}
 1+\frac2d-\frac23\left(1+\frac8{5d^2}\right)-E-\frac5{d^2}&>0,\\
 27r+E-\frac23\left(1-r\left(1+\frac8{5d^2}\right)\right)&<0.
\end{align*}
Indeed $E-2/d\le4/(3d)$, and $27r+E\le27/100+10/27$ for $d\ge9$, while $E=0$ for $d=8$.
\end{proof}

\begin{proof}[Completion of the proof of Proposition~\ref{prop:minimal-asymptotics}]
Put $K=\prod_i d!/(k_i(d-k_i)!)$. By the hook estimate $N_d/K=2+O(d^{-1})$. For all-even signatures, Section~\ref{subsec:spin-bound} gives $N_d^\epsilon/K=1+O(d^{-1})$ and $R^\epsilon-R=O(2^{-g})$.

For the two signatures admitting a hyperelliptic component Lemma~\ref{lem:hyp-tree} gives
$R_{\hyp}H_d/K=O(d\,8^d/(d-1)!)$. Both errors are $O(d^{-2})$
uniformly, since $d\le2g-1$. This gives the asserted expansion
on every nonhyperelliptic component.
\end{proof}

\section{Quasimodular rigidity}\label{app:modular}
We prove the quasimodular description in Corollary~\ref{cor:equivalence}. The degree variable is $q$, and we use the rational normalization of the Hurwitz area Siegel--Veech constants in Section~\ref{sec:hurwitz}.

\subsection{Quasimodular counting spaces}
Let $N\coloneqq\sum_d N_dq^d$ and $C\coloneqq\sum_d C_dq^d$ be the ordinary and Siegel--Veech weighted connected counts. We first take the counts for the full stratum, so that $C_d/N_d=(\pi^2/3)\carea(d,\mu)$ when $N_d\ne0$. Write $D\coloneqq q\partial_q$ and use the Eisenstein series $G_i$ and contraction operators $\rho_{i,j}$ of \cite[Sections~14 and~16]{CMZ18}. By Theorem~16.1 there, the weighted two-factor bracket is the sum of
\[
 D^jG_i\,\big\langle(\rho_{i,j} + \delta_{i,2}\rho_{0,j + 1})f\big\rangle_q,
 \qquad i\ge2,\quad j\ge0,
\]
and the correction $\langle\partial_2 f\rangle_q/24$. For $f = \prod_i f_{m_i + 1}$ we apply the connected extraction of \cite[(50), (55)--(56)]{CMZ18}, replacing one ordinary bracket in turn by a weighted bracket in the set-partition formula. Denote the contribution from $G_2$ (including the correction) by $A$ and that from $G_i$ with $i\ge4$ by $B$. Thus $C = A + B$.

For all-even signatures we apply the same decomposition to the signed bracket of \cite[Corollaries~2.2--2.3]{vIS25}, with negative contraction and correction terms, and combine the two counts by \eqref{eq:spin-split}. On a hyperelliptic component we put $A_H=C_H=R_{\hyp} N_H$ and $B_H=0$ by the ramification formula in Section~\ref{subsec:modular-hyp}. To isolate a nonhyperelliptic component we subtract $N_H$ from $N$ and $A_H$ from $A$ whenever the same count includes the hyperelliptic component.

Thus for each component we have quasimodular forms $N,A,B$ on a congruence subgroup, with $C=A+B$. We define its \emph{quasimodular counting space} by
\begin{equation}\label{eq:modular-scalar}
 W\coloneqq\operatorname{span}_{\Q}(N,A,B)\cap q^{m_1+1}\Q[[q]].
\end{equation}
Since a cover with the given ramification has degree at least $m_1+1$, both $N$ and $C$ belong to $W$.

\subsection{Low-genus rigidity}
For the sixteen nonhyperelliptic nonvarying components \cite{CM12,YZ13}, Proposition~\ref{prop:criterion} gives $C=aN$. Since $B=C-A$, it follows that $N,A,B$ span the same space as $N,A$. Since $N\ne0$ and $[q]N=0$, to prove $W=\Q N$ it suffices to show that $[q]A\ne0$.

Put $P_k(z)=(z+(k-1)/2)^{\underline k}$ and take $L_j$ as in
\eqref{eq:lowest-frob}. Modulo $u^2$ form $F+uG=\prod_i H_{m_i+1}(X,c)$,
where
\[
 H_k(X,c)=-\frac1{ck^2}[z^{-1}]P_k(z+X)e^{-cL_1(z)}
                    \left(1-\frac{uc^3}{12}L_3(z)\right).
\]
Define the linear functional $\mathcal B$ by
$\mathcal B(e^{Xt})=t/(2\sinh(t/2))$. The ordinary contribution
and, for even orders, the signed contribution are
\begin{equation}\label{eq:linear-empty}
 A_1=\mathcal B\big((F+G+F''/24)(X,1)\big),\qquad
 A_1^\Delta=-2^{1-g}(F+G)(1/2,2),
\end{equation}
where primes denote $X$-derivatives.

Indeed, $\rho_{2,0}=0$ and $\rho_{0,1}=\partial_2$, so the correction replaces $G_2$ by $G_2+1/24$. This series and all $D^jG_2$ for $j>0$ start with $q$. As every character vanishes on the empty partition, only the single block contributes. Thus
\[
 A_1=\sum_{j\ge1}((\rho_{0,j}+\rho_{2,j})f)(\varnothing).
\]
To evaluate this sum on a monomial in the $Q_i$, take a nonempty subset of its factors, with variables $t_j$ and sum $s=\sum_j t_j$. In the generating series $\sum_iQ_i t^{i-1}$ the selected factors contribute
\[
 \frac{s}{2\sinh(s/2)}\prod_j t_j
 \left(1+\frac u{24}\left(s^2+\sum_j t_j^2\right)\right)
\]
by \cite[Theorem~14.2]{CMZ18}, where $1,u$ record the two contractions. The other factors are evaluated at $\varnothing$. Thus we may replace each $Q_i$ by
\[
 Q_i(\varnothing)+[t^{i-2}]e^{Xt}(1+ut^2/24)
\]
and apply $\mathcal B(1+u\partial_X^2/24)$ before adding the constant and linear coefficients in $u$. The empty subset contributes zero since $f(\varnothing)=0$. In \eqref{eq:lowest-frob} this substitution multiplies the empty-partition polynomial $P_k(z)$ by
$e^{-L_1(z-X)}(1-uL_3(z-X)/12)$. Translating $z$ by $X$ gives $H_k(X,1)$.
For the signed count the contractions simply add $1,u$ to the first and third unshifted power sums at $\varnothing$ by \cite[Corollaries~2.2--2.3]{vIS25}. The Laurent formula in Appendix~\ref{app:spin-coeff} gives $H_k(1/2,2)$.

For the computation put $T=z^2-k^2/4$ and write the odd part in $z$ of $P_k(z+X)$ as $zB(T)$. We have $L_1=k/T$, $L_3=k(3T+k^2)/T^3$ and $[z^{-1}]zT^j=\delta_{j,-1}$. Since $k\le9$ and $\deg B\le4$, it suffices to expand $e^{-ck/T}$ through $T^{-5}$.

For example $H_3(X,1)=X^2+(u-1)/12$ and $H_3(1/2,2)=(u-1)/3$,
so for $(2,2)$ we obtain $(A_1,A_1^\Delta)=(-1/30,1/36)$ using $\mathcal B(X^2)=-1/12$ and $\mathcal B(X^4)=7/240$.
Using \eqref{eq:spin-split} and $[q]N_H=0$ gives
\[
\begin{array}{c r@{\qquad}c r}
 \mathcal C &[q]A&\mathcal C &[q]A\\ \hline
 (4)^{\rm odd}&-7/120 &(5,1)&-29/56\\
 (2,2)^{\rm odd}&-11/360 &(3,3)^{\rm nonhyp}&-37/1680\\
 (3,1)&-1/30 &(3,2,1)&19/1680\\
 (2,1,1)&-7/360 &(2,2,2)^{\rm odd}&19/1008\\
 (6)^{\rm even}&-269/336 &(8)^{\rm even}&-2587/45\\
 (6)^{\rm odd}&-611/336 &(8)^{\rm odd}&-2647/30\\
 (4,2)^{\rm even}&-37/1008 &(6,2)^{\rm odd}&-1583/1440\\
 (4,2)^{\rm odd}&-107/1008 &(5,3)&-307/2520
\end{array}
\]
Thus $W=\Q N$ in all sixteen cases.

\subsection{Hyperelliptic components}\label{subsec:modular-hyp}
For a hyperelliptic component, \cite[Section~2.3]{EKZ14} and Proposition~\ref{prop:criterion} give $C_H=R_{\hyp}N_H$ with $R_{\hyp}$ as in \eqref{app:exception-finite:eq:hyperR}. Hence $W=\Q N_H$ by \eqref{eq:modular-scalar}.

It remains to show that $N_H$ is quasimodular for distinct labeled branch values. The quotient construction in Lemma~\ref{lem:hyp-tree} applies in every degree. With the four corners fixed, the profiles in the notation of \cite[Definition~2.8]{Engel21} for $N=2$ are
\[
\begin{array}{c|c|c|c}
 \mu& \text{ordinary profile}&\text{reduced corner profiles}&\sum_i r_i\\ \hline
 (2g-2)&\varnothing&(2g-1,1^{r_1}),\,1^{r_2},\,1^{r_3},\,1^{r_4}&2g+1\\
 (g-1,g-1)&(g)&1^{r_1},\,1^{r_2},\,1^{r_3},\,1^{r_4}&2g+2
\end{array}
\]
Here $r_i\ge0$. Complete each corner profile by twos and the
ordinary profile, when present, by ones. Riemann--Hurwitz forces
the connected source to be rational. We use the geometric
normalization of \cite[Definition~2.5 and Proposition~2.6]{Engel21},
with weight $1/|\operatorname{Aut}|$ and no labeling of equal
parts in the fibers. In the second row the two lifts of the ordinary
point are the two fixed labeled branch values upstairs. The labels
therefore introduce no factor of two. The automorphism argument of
Lemma~\ref{lem:hyp-tree} works unchanged.
Thus $N_H$ is a finite sum of connected pillowcase series.
By \cite[Corollary~4.21]{Engel21} each is quasimodular for $\Gamma(2)$
in the convention $q^{e/2}$. Replacing $\tau$ by $2\tau$ gives
quasimodularity for $\Gamma_0(4)$ in our degree variable $q^e$.

\section{Weierstrass divisors and their multiplicities}\label{app:picard-seven}
\subsection{The semigroup loci}\label{subsec:pole-lifts}
The low-genus classification and dimensions are due to earlier work summarized and refined in \cite[Proposition~4.1, Section~4.1, Tables~1--2]{Stevens23}. We recall how to obtain the table in Section~\ref{sec:picard-seven}. A symmetric semigroup is determined by its set $E$ of positive nongaps less than $g$. Indeed, $2g-1$ is a gap and exactly one element of each pair $\{i,2g-1-i\}$, $1\le i\le g-1$, is a nongap. Excluding the hyperelliptic case, we have $E\subset\{3,\ldots,g-1\}$. It is closed under sums less than $g$, and no three of its elements, allowing repetitions, sum to $2g-1$. These conditions give
\[
\begin{array}{c|l}
g&E\\\hline
6 & \varnothing,\ \{5\},\ \{4,5\},\ \{3\},\ \{4\}\\
7 & \varnothing,\ \{6\},\ \{3,6\},\ \{4,6\},\ \{5,6\},\ \{4\},\ \{5\}.
\end{array}
\]
The spin parity is $1+|E|\bmod 2$.

Seven of the eight special semigroup rings are complete intersections. With generators ordered by weight their relations and dimensions of negative tangent spaces are as follows:
\[
\begin{array}{c l c c}
 S&\text{relations}&\text{relation weights}&\dim T^{1,-}\\\hline
\langle4,5\rangle&y^4 - x^5&20&11\\
\langle3,7\rangle&y^3 - x^7&21&11\\
\langle4,6,9\rangle&y^2 - x^3,\ z^2 - y^3&12,18&11\\
\langle3,8\rangle&y^3 - x^8&24&13\\
\langle4,6,11\rangle&y^2 - x^3,\ z^2 - x^4y&12,22&13\\
\langle5,6,9\rangle&x^3 - yz,\ z^2 - y^3&15,18&13\\
\langle4,7,10\rangle&y^2 - xz,\ z^2 - x^5&14,20&13
\end{array}
\]
A relation of weight $d$ admits $\#(S\cap[0,d-1])$ negative-weight perturbations and a generator of weight $w$ admits $\#(S\cap[0,w-1])$ coordinate changes. A nonzero derivation of degree $k<0$ is a multiple of $t^{k+1}\partial_t$. It must lower the smallest generator to a constant, but the difference of the two smallest generator weights is a gap. Thus there are no negative derivations and subtraction gives the displayed dimensions. The remaining ring $\mathbb C[t^5,t^7,t^9,t^{11}]$ is Gorenstein of codimension three. Its smooth negative base has dimension thirteen by \cite[Table~2, $N(7)_{18}$]{Stevens23}. All eight bases are smooth, with nonempty smoothing loci by the same reference. Quotienting by the grading yields irreducible loci of dimension $2g - 2$.

To compute the multiplicities, take a smooth curve transverse to a special divisor at a general point $(C,p)$ in a local \'etale chart of $X$. Let $t$ be its parameter and choose a local coordinate $z$ along the section such that $\omega=z^{2g-2}dz$, after trivializing the differential line. A differential with poles only along the section has zero residue also modulo powers of $t$.

For each $s\in E$ choose a function with pole divisor $sp$. We claim that these functions cannot all lift modulo $t^2$ with their pole orders unchanged. Suppose otherwise. Write $A=\mathbb C[t]/(t^2)$ and let $(\mathcal C_A,p_A)$ be the induced first-order deformation. Put $F_a=H^0(\mathcal C_A,\OO(ap_A))$. Multiplication by $\omega$ identifies $F_{2g-2}$ with the Hodge bundle over $A$, so formation of $F_{2g-2}$ commutes with base change.

Let $f\in F_{2g-2}$ lift a function of pole order $b$ with $g\le b\le2g-2$. For $j=2g-2,\ldots,b+1$ we successively eliminate the coefficient of $z^{-j}$, which is a multiple of $t$. For a nongap $j$ subtract a multiple of $t$ times any lift to $F_{2g-2}$ of a function of pole order $j$. Higher coefficients are unchanged since $t^2=0$. If $j$ is a gap, then $s=2g-1-j$ belongs to $E$. Choose a lift $h\in F_s$ of pole order $s$ with leading coefficient one. Since $j+s=2g-1$ and all higher terms have been eliminated, the coefficient in question is $\Res_p(fh\omega)=0$.

All eight special semigroups $S$ are generated in degrees at most $2g-2$. Normalize the lifted generators to have leading coefficient one and choose a monomial $\widetilde f_s$ of each pole order $s\in S$. Those with $s\le a$ reduce to a basis of $H^0(C,\OO_C(ap))$. The exact sequence of the deformation identifies the kernel of reduction with the same space via multiplication by $t$. Hence these monomials form an $A$-basis of $F_a$.

The Rees algebra $\bigoplus_{a\ge0} F_a u^a$ is therefore free over $A[u]$ with basis $\widetilde f_s u^s$ for $s\in S$. It is generated by $u$ and the homogenized lifts of the generators of $S$. The leading coefficients identify its quotient by $u$ with $A[S]$. Since $p_A$ is relatively ample, the relative Proj recovers $\mathcal C_A$ with $p_A$ cut out by $u$. Thus the family with this graded marking gives an $A$-point of the negative deformation base by \cite[Appendix (A.6)]{Looijenga84} (see also \cite[Proposition~2.2]{Stevens25} and \cite[Theorem~2.7]{CY26}). The forgetful map on the open set of smooth fibers factors through the reduced semigroup locus for $S$, since it does so on points and the base is smooth. Our deformation would therefore be tangent to the special divisor, a contradiction.

\subsection{The determinant multiplicities for odd spin}
\begin{proposition}\label{prop:mult-seven}
In \eqref{eq:det}, the genus-six odd multiplicity is $a_4 = 2$. In genus seven the orders of vanishing are $a_3 = 4$ and $a_4 = a_5 = 2$.
\end{proposition}
\begin{proof}
We use the classical orthogonal description of theta-characteristic degeneracy loci \cite{Mumford71, Harris82, Cornalba89} (see also \cite{MLPP26} for parity over thickenings). Trivialize the differential line locally and consider the bundle of principal parts $\OO((2g - 2)p)/\OO$ with pairing $\Res(fg\omega)$. It is nondegenerate, and the images $V$ of $\OO((g - 1)p)/\OO$ and $W$ of $H^0((2g - 2)p)/\mathbb C$ are maximal isotropic bundles. Multiplication by the differential identifies $W\to(\OO((2g - 2)p)/\OO)/V$ with the evaluation map of \eqref{eq:det}, up to the local line trivialization.

At a point with two-dimensional intersection, put $n = g - 1$ and take a local Witt basis $e_1,\ldots,e_n,f_1,\ldots,f_n$ with $V = \langle e_1,\ldots,e_n\rangle$ and central $W = \langle e_1,e_2,f_3,\ldots,f_n\rangle$. Along the transverse curve, $W$ is the graph of a skew form with respect to this last span and its isotropic complement $\langle f_1,f_2,e_3,\ldots,e_n\rangle$. Projection modulo $V$ has an identity block on the last $n - 2$ coordinates and a skew block $\left(\begin{smallmatrix}0&u\\-u&0\end{smallmatrix}\right)$ on the first two. Thus the determinant is a unit times $u^2$. By the same block calculation over $\mathbb C[t]/(t^k)$, we have $u\equiv0\pmod{t^k}$ precisely when a basis of $H^0(C,\OO_C((g-1)p))/\mathbb C$ lifts modulo $t^k$ with poles bounded by $(g-1)p$.

First consider $D_4$ in genus six and $D_4,D_5$ in genus seven. In each case $g-1\in E$. If $u\equiv0\pmod{t^2}$, use the lift of pole order $g-1$ to eliminate the coefficient of $z^{1-g}$ in the other lift $f$. For $E=\{4,6\}$ the residue of $f^3\omega$ also eliminates the coefficient of $z^{-5}$ since $4+4+5=13$. Thus both pole orders are preserved, contrary to the claim above. Hence $u$ vanishes simply in these three cases.

It remains to consider $D_3$ in genus seven, where $E=\{3,6\}$. Let $x$ have pole order three. Modulo $t^2$ lift $x,x^2$ to $f,h\in F_{12}$ and eliminate the higher nongap terms of orders $12,11,9,8$. The only remaining orders above six are ten and seven. To first order only one factor can contribute a higher pole. The residues of $f^2\omega$ and $f^3\omega$ eliminate them successively in $f$, since $3+10=3+3+7=13$. The residues of $fh\omega$ and $h^2\omega$ then do the same for $h$. Thus $u\equiv0\pmod{t^2}$.

Suppose $u\equiv0\pmod{t^3}$. Lift $x,x^2$ with poles bounded by $6p$ modulo $t^3$ and use the second lift to eliminate the term of order six in the first. Write the resulting Laurent expansion as $f=x+t\phi+t^2\psi$, where $\phi,\psi$ have pole order at most five. Denote the coefficient of $z^{-i}$ by a subscript $i$. Since $3+5+5=13$ and $3+3+5<13$, we have
\[
 0=[t^2]\Res_p(f^3\omega)=3x_3\phi_5^2.
\]
Thus $\phi_5=0$. Since $3+3+3+4=13$, we now have $0=[t]\Res_p(f^4\omega)=4x_3^3\phi_4$. Hence $f$ and $f^2$ lift $x$ and $x^2$ modulo $t^2$ with their original pole orders, again a contradiction. It follows that $u$ vanishes to order two along $D_3$, giving multiplicity four for the determinant.
\end{proof}

\subsection{The pole-coefficient multiplicities for even spin}
\begin{proposition}\label{prop:mult-even}
In \eqref{eq:det-even}, the genus-six orders are $b_3 = 2$ and $b_4 = 1$, and the genus-seven orders are $b_4 = b_5 = 1$.
\end{proposition}
\begin{proof}
Here $E=\{m\}$ on $D_m$. Write the principal part of a local generator $f$ of $V/\OO_X$ as $\sum_{j=1}^{g-1}a_jz^{-j}$, with $a_m$ a unit. The multiplicity $b_m$ is the order of vanishing of $a_{g-1}$. If all $a_j$ with $j>m$ vanished modulo $t^2$, then $f$ would preserve its pole order $m$, contrary to the claim in Section~\ref{subsec:pole-lifts}. Hence at least one of them vanishes simply. This gives $b_{g-2}=1$ in both genera.

For $g=6$ along $D_3$, the residue of $f^3\omega$ gives
\[
 a_5(a_3^2+2a_4a_2+a_5a_1)+a_4^2a_3=0.
\]
Thus $a_5$ is a unit times $a_4^2$, so $a_4$ vanishes simply and $b_3=2$. For $g=7$ along $D_4$, the same residue gives
\[
 a_5(a_5a_3+a_4^2)\equiv0\pmod {a_6}.
\]
Since the second factor is a unit, $a_6$ divides $a_5$. Hence $a_6$ vanishes simply and $b_4=1$.
\end{proof}

\section{Crimping spaces and singular-fiber dimension bounds}\label{app:crimping}
\subsection{The residue-pairing bound for Gorenstein singularities}
Let $(Y,q)$ be a reduced complex Gorenstein curve singularity. Write
\[
 R = \widehat\OO_{Y,q}\subset\widetilde R = \bigoplus_{i = 1}^r\mathbb C[[t_i]],\quad
 d = \length(\widetilde R/R),\quad
 \mathfrak c = \bigoplus_{i = 1}^r t_i^{c_i}\mathbb C[[t_i]].
\]
Here $r$ is the number of analytic branches and $\mathfrak c$ is the conductor. For a Gorenstein ring the conductor formula gives
\begin{equation}\label{eq:conductor}
\sum_i c_i = 2d,\qquad
 V = \widetilde R/\mathfrak c,\qquad W = R/\mathfrak c,\qquad
\dim V = 2d,\quad\dim W = d.
\end{equation}
If $\omega$ is a local generator of the dualizing sheaf, its pullback has a pole of precise order $c_i$ on branch $i$, and
\begin{equation}\label{eq:pair}
 (f,g)_\omega = \sum_{i = 1}^r\Res_{t_i = 0}(f_i g_i\omega_i)
\end{equation}
is a nondegenerate symmetric bilinear form on $V$. By Rosenlicht duality \cite{Rosenlicht52}, $W = W^\perp$; this residue-pairing description of crimping data is used in \cite{AFS16} and explicitly in \cite[Remark~2.5]{Battistella24}. By the \emph{crimping space} we mean the space of such subalgebras with fixed normalization, conductor and differential, allowing the analytic type to vary.
\begin{lemma}[Crimping dimension bound]\label{lem:glue}
An ordinary node has $(d,r)=(1,2)$ and a unique ring. Otherwise $d\ge r$ and the crimping dimension is at most $\binom{d-r}{2}$. If $d>1$, let $m_i$ be the branch multiplicities and $m=\sum_i m_i$. Then $m\le d$ and for fixed multiplicities the bound improves to $\binom{d-m}{2}$. For $r\ge2$ and $d>1$ one has $c_i\ge2m_i$.
\end{lemma}
\begin{proof}
Take $b_i=1$ for the first bound and, when $d>1$, $b_i=m_i$ for the second. Put $b=\sum_i b_i$. Since the conductor contains the pure monomials $t_i^{c_i}$, we have $m_i\le c_i$. Thus
\[
 W\subset V_0=\mathbb C\cdot1+\bigoplus_i(t_i^{b_i})/(t_i^{c_i}),
 \qquad N=V_0^\perp\subset W,\qquad \dim N=b-1 .
\]
If all $b_i=c_i$, then $W$ has dimension one. Thus $d=1$ and $r=2$, since in the unibranch case $b_1=1<c_1=2$ for $d=1$. Otherwise some top monomial in $V_0$ pairs nontrivially with $1$, so $L=N+\mathbb C\cdot1$ is an isotropic $b$-plane in $W$. This gives $b\le d$. The maximal isotropics in $L^\perp/L$ form an orthogonal Grassmannian of dimension $\binom{d-b}{2}$, and $W/L$ determines $W$.

For $r\ge2$ outside the node case, $c_i=1$ is impossible. Indeed a combination of top monomials on this and a branch with $c_j>1$ can be chosen in $N$ for $b_i=1$ on all branches, contradicting equality of the constant terms. Now take $b_i=m_i$. If $c_i<2m_i$, the pure monomial of order $c_i-m_i$ pairs trivially with all positive elements of $V_0$. Adding a suitable top monomial on another branch makes it orthogonal to $1$. It would then lie in $N$ but not in $V_0$, a contradiction.
\end{proof}

\begin{remark}\label{rem:finite}
For $d\le7$ there are finitely many choices of $(d,r;c_1,\ldots,c_r)$. For each choice the subspaces $W\subset V$ are parametrized by a relative Grassmannian in a finite jet bundle. The conditions $1\in W$, $W\cdot W\subset W$, $W=W^\perp$ and exact conductor are algebraic, and finite crimping recovers the curve from the subalgebra.

To compare two finite-type polarized families one can use the relative Isom scheme, stratifying by the dimension of the automorphism groups. If the first family has finite fibers on isomorphism classes and all its curves occur in the second, its dimension is at most that of the second. Indeed, over each matching pair the Isom fiber is a torsor under the automorphism group.
\end{remark}

\subsection{High multiplicity and the remaining local algebras}\label{app:mult}
Write $\delta=d>1$ and take $b_i=m_i$ in the proof of Lemma~\ref{lem:glue}.

For $\delta = m$, equality forces $W = N + \mathbb C\cdot1$ and $c_i = 2m_i$. The latter also follows for one branch from the conductor formula. On each branch choose a formal coordinate in which the principal part of the differential is $(t_i^{-c_i} + \rho_i t_i^{-1})\,dt_i$. This is done by integrating the terms of order less than $-1$ and taking a formal root, retaining the residue term. Since $\sum_i\rho_i = 0$, it has no effect on the pairing of elements with common constant terms. The local ring is the ring of common constants and positive elements with orders at least $m_i$ subject to
\begin{equation}\label{eq:top}
 \sum_i[t_i^{2m_i - 1}]f_i = 0.
\end{equation}
It contains the conductor. This is the elliptic partition curve of partition $(m_1,\ldots,m_r)$ in \cite{Stevens25}.

For the remainder of this subsection we specialize to the genus-seven generic odd semigroup, in which six is a gap, and to singularities with $\delta = 7,m = 6,r\ge5$. The conductor exponents have total excess two above $2m_i$. If the excess occurs on one branch, the two-dimensional orthogonal space $L^\perp/L$ has coordinates at orders $m_i,m_i + 1$ on that branch, with hyperbolic pairing in the coordinates just chosen. The two isotropic lines correspond to the two coordinate axes, and multiplicity $m_i$ forces the line whose lowest coefficient is nonzero. On the rational normalization, with marked point $p = \infty$ and branch points $b_i$, take $f = \prod_i(t - b_i)^{m_i}$ of degree six. Its image pairs to zero with $N$ since $f\in V_0$. It pairs to zero with $1$ and with itself by the residue theorem, since $f\omega$ and $f^2\omega$ have no pole at infinity. Its lowest coefficient on the exceptional branch is nonzero. Hence its image belongs to the required isotropic line, so $f\in R$ and is regular away from $p$, contradicting gap six.

Therefore the excess is one on two distinct branches $a,b$. In $L^\perp/L$ the two remaining coordinates are the coefficients of orders $m_a,m_b$, with diagonal nondegenerate pairing. The isotropic line couples them by the ratio $\sqrt{-1}$ (or its negative, equivalent by scaling). All the other positive terms of order at least $m_i$ are independent except for the top hyperplane, with exponents $c_i - 1$. This describes the local algebra itself, since the conductor is included. Its grading on branch $i$ has weight $w_i = \ell/(c_i - 1)$, where $\ell=\operatorname{lcm}_i(c_i - 1)$. Counting the partitions of seven and of six with five or six parts gives precisely the six rows in Appendix~\ref{subsec:aux-models}. The zero orders are $c_i - 2$ and the genus of the smooth tail is $\delta - r + 1$.

\subsection{Dimension bounds for subcanonical points}
The following estimate is independent of the Weierstrass semigroup and spin parity.
\begin{proposition}\label{prop:dim}
Let $2\le g\le7$. In the moduli problem of complete integral Gorenstein curves $(Y,p)$ of arithmetic genus $g$ with $p$ smooth and $\omega_Y\simeq\OO_Y((2g - 2)p)$, the one-node locus has dimension at most $2g - 2$. The loci of curves with exactly two nodes or exactly one ordinary cusp have dimension at most $2g - 3$. All other singular curves form a locus of dimension at most $2g - 4$.
\end{proposition}
\begin{proof}
Write $D = \sum_j\delta_j$, $R'=\sum_jr_j$ for the total delta invariant and number of branches of the singularities. The normalization has genus $g - D$ and carries the projective meromorphic differential of type $(2g - 2,-c_{11},\ldots,-c_{jr_j},\ldots)$, with pole orders summing to $2D$. Its dimension is $2g - 2 - 2D + R'$ by period coordinates, except when the normalization is rational with only one marked pole. For every singularity, the sum of residues at its branches is zero. These conditions on the normalization have rank equal to the number of singularities minus one, since in relative period coordinates the small loops about the poles have just the global sum relation. Projectivization does not change the codimension of these homogeneous linear equations. Nodes and ordinary cusps have no crimping parameters and contribute $-2\delta+r=0$ and $-1$, respectively. For a non-node with $\delta\ge2$, Lemma~\ref{lem:glue} gives the correction
\[
 - 2\delta + r + \binom{\delta - m}{2}\le - 2.
\]
Indeed $2\le m\le\delta\le7$ and $r\le m$. The upper bound obtained by replacing $r$ by $m$ is convex in $m$, and checking $m = 2,\delta$ gives the inequality. Subtracting the independent residue equations gives the asserted bounds. For the unstable case the normalization is $\mathbb P^1$ with two marked points and a unique unibranch singularity of delta invariant $g$. Its projective differential is unique up to coordinate change, and the refined crimping bound is at most $\binom{g - 2}{2}\le 2g - 4$ for $2\le g\le7$. The comparison for families follows from Remark~\ref{rem:finite}.
\end{proof}

\subsection{Dimension bounds for the multibranch compactifications}\label{subsec:aux-boundary}
Consider the auxiliary models in Appendix~\ref{subsec:aux-models} and the two generic rings $R_5,R_6$ in Section~\ref{subsec:multibranch-divisors}. Let $P$ be the normalization of a projectivized smoothing component, allowing the indicated finite quotients. If the completed fibers have genus $h$ and $n$ marks, then $h+n-1=7$ and $\dim P=2h+n-2$ by the description of the smooth loci. The fibers are connected reduced curves with $\omega_Y\simeq\OO_Y(\sum_i(c_i-2)p_i)$ by Appendix~\ref{app:weights}. The divisor at infinity is ample, so every component contains a mark. Let $P_{\mathrm{nod}}$ be the locus of smooth and integral one-nodal fibers. We claim that
\begin{equation}\label{eq:aux-codim}
 \operatorname{codim}_P(P\setminus P_{\mathrm{nod}})\ge2.
\end{equation}
Suppose a singular fiber has $s$ normalization components of genera $g_\alpha$ with $n_\alpha$ marks and $R_\alpha$ poles. Each component has at least one pole. Put $R'=\sum_\alpha R_\alpha$ and $D=h-\sum_\alpha g_\alpha+s-1\le7$. A rational component with just one mark and one pole contributes dimension zero since scaling is absorbed by a coordinate change. Unless all components are of this type, the common scaling has finite stabilizer. Keeping the relative scales, we obtain the dimension bound before crimping
\[
 \sum_\alpha(2g_\alpha + n_\alpha + R_\alpha - 2) - 1 = 2h + n - 3 - 2D + R'.
\]
The correction at each non-node is strictly negative by the proof of Proposition~\ref{prop:dim}.

If all components are of this type, then $s = n = R'$, $D = 7$, and connectivity forces a single singularity. The crimping dimension is at most $\binom{7 - n}{2}$ by Lemma~\ref{lem:glue}, which is at most $2h+n-4=12-n$ for $n=2,3,5,6,7$.

For a nodal curve with $k$ nodes, residue matching has rank $k-1$ modulo the residue sum relations on the components. Indeed, a dependence requires equal coefficients at adjacent vertices, and the dual graph is connected. A rational component with one mark and one simple pole is impossible by the residue theorem. Thus the nodal locus with $k$ nodes has dimension at most $2h+n-2-k$. If the only node were separating, each component would have just one simple pole, again impossible. These estimates prove \eqref{eq:aux-codim}. The polarized moduli correspondence has finite fibers, as explained in Appendix~\ref{app:mark}, so these are also bounds on the parameter loci.

\section{Topology of the Pinkham deformation space}\label{app:topology}
\subsection{The smooth and Grassmannian bases}\label{subsec:radial}
We first show that $T^1(k)=0$ for $k\ge0$ for all four generic semigroup rings. For a fixed $k$ at most one generator weight $w$ has $w+k$ a gap. Indeed, in odd spin the only gap above the smallest generator is $2g-1$. In even spin the gaps there are $g$ and $2g-1$, and the generator weights range from $g-1$ to $2g-3$.

On the normalized punctured branch a conormal homomorphism lifts to an ambient derivation by the dual conormal sequence and affineness. Its homogeneous part has polynomial values on the generators since $w+k>0$. Subtracting a multiple of $t^{k+1}\partial_t$ removes the coefficient at the only possible gap without changing the conormal homomorphism. Hence all tangent weights are negative.

By \cite[Tables~1--2 and Section~4.4]{Stevens23}, the genus-six even base is smooth, while the genus-six odd and genus-seven even bases are, up to smooth factors, cones over the Pl\"ucker Grassmannian $\operatorname{Gr}(2,5)$. The punctured cone is the complement of the zero section of $\OO_{\operatorname{Gr}(2,5)}(-1)$. Its rational $H^1$ and $H^2$ vanish by the Gysin sequence, since $H^1$ of the Grassmannian vanishes and $H^2$ is generated by the Pl\"ucker class.

It suffices to know these models as analytic germs at the vertex. Indeed, for positive coordinate weights $w_j$ the radius $\rho(x)=(\sum_j|x_j|^{2/w_j})^{1/2}$ satisfies $\rho(s\cdot x)=s\rho(x)$ for $s>0$. Scaling preserves the regular locus and identifies its cohomology with that of the regular part of any weighted ball about the vertex. The same holds for ordinary balls in the product of the Grassmannian cone with a smooth affine space. Both systems of neighborhoods are cofinal, so the germ isomorphism identifies the cohomologies by passage to the direct limit, independently of the grading. For the smooth base, removing the vertex does not affect $H^1$ or $H^2$ since it has codimension at least two.

In all three cases the spectral sequence for the grading $\mathbb C^*$-action gives $H^1(M,\Q) = 0$ and $H^2(M,\Q) = \Q c_1(H)$ for the quotient orbifold $M$ of the punctured regular locus (finite stabilizers do not affect rational cohomology). The bases are normal at the vertex by these models and hence everywhere by the grading. Local versality at nodes and cusps implies $Z_2\subset M$, and Proposition~\ref{prop:dim} gives codimension at least three for the complement. Purity on the smooth quotient charts yields the same $H^1,H^2$ for $Z_2$.

\subsection{The global topology of the deformation base}
It remains to treat the genus-seven odd component with $\Gamma=\langle7,8,9,10,11,12\rangle$. We first compute $H^1$ and $H^2$ of $Z$ and then show that restriction to $Z_2$ is an isomorphism in these degrees.

Let $B$ denote the whole miniversal base of $C_\Gamma$. By \cite[Proposition~1.2]{Stevens25}, $\dim T^1 = 21$ and $\dim T^2 = 14$. All tangent weights are negative by the preceding argument, so the equivariant base is algebraic, with positive parameter weights, and is defined in $\mathbb A^{21}$ by at most fourteen weighted homogeneous equations. We take the reduced structure when discussing topology.

For a singularity of an integral Pinkham fiber write $e,m,\delta,r$ for the embedding dimension, multiplicity, delta invariant and number of branches. For $e\le4$ the local deformation base is smooth and the singularity is smoothable. This is clear for complete intersections. In embedding dimension four the ideal is generated by the submaximal Pfaffians of a skew-symmetric matrix by the Buchsbaum--Eisenbud theorem. The relative version gives unobstructedness by lifting the entries of the matrix, also for multibranch germs (see \cite[Section~9]{HartshorneDeformation}). Varying the entries above the diagonal by independent constants makes the evaluation map a submersion. Hence a general perturbation is transverse to the smooth rank stratum and avoids the next degeneracy locus, of codimension ten in the space of skew-symmetric matrices. The Pfaffian family is flat and its general fiber is smooth.

For $e\ge5$, an Artinian reduction by a general linear nonzerodivisor has length $m$, embedding dimension $e - 1$ and one-dimensional socle, so $m\ge e + 1\ge6$. Lemma~\ref{lem:glue} gives $m\le\delta\le7$. If $\delta = m = 6$, the base of the elliptic partition curve is a Grassmannian cone times a smooth factor by \cite[Section~5.1]{Stevens25}. For $\delta = m = r = 7$, the base of the elliptic seven-fold point is Gorenstein and smooth in codimension six by \cite[Corollary~4.2]{Stevens25}, hence normal. Smoothings are given by elliptic curves with seven distinct marks as in Appendix~\ref{app:weights}.

The remaining cases have $\delta = 7$, $m\ge6$, $r\le6$. The normalization of the fiber is rational and this is its only singularity. With the normalization, conductor, multiplicities and differential fixed, there are only finitely many choices of crimping data by Lemma~\ref{lem:glue}. The projectivized differential is uniquely determined by its divisor on $\mathbb P^1$. Thus these loci have dimension at most $r - 2$ for $r\ge2$, and zero for $r = 1$ (the two distinct marked normalization points can be fixed). In the affine base, the closure of their inverse images, together with the vertex, has dimension at most five. Denote it by $S$.

The relative singular locus of the projectively completed family is finite over the base, since the fibers are reduced and smooth at the points at infinity. By openness of versality \cite[Theorem~1.21]{Greuel} and the grading action, the family is jointly versal at the singularities of every fiber. Locally analytically, its base is the product of their miniversal bases and a smooth factor \cite[Proposition~1.17 and Remark~1.18]{Greuel}. Hence outside $S$ the reduced base is normal and the fibers are smoothable. Every irreducible component has dimension at least $21 - 14 = 7$, so none lies in $S$. Every component therefore meets the locus of smooth fibers, which is irreducible by the quotient argument above. Thus $B_{\mathrm{red}}$ is irreducible.

Complete the ambient regular local ring of dimension twenty-one at a closed point of $B$. The ideal of $B$ has cohomological dimension at most fourteen. The inverse image of $S$ in the completed local spectrum has dimension at most five. The connectedness theorem \cite[Theorem~1.6]{Varbaro} implies that the complement of this inverse image is connected, because $5<21 - 1 - 14$. Off $S$ the reduced base is normal, and this remains true after completion by excellence. Every component of the completed base has dimension at least seven and meets that open subset. If there were more than one component, normality there would disconnect it. The reduced base is therefore analytically irreducible at every closed point. Its finite normalization is bijective on closed points and hence a homeomorphism in the complex topology. Normalization is graded and the same holds on projectivization. In particular $Z$ is homeomorphic to $Z_0 = \Proj\mathbb C[B_{\mathrm{red}}]$.

The inverse image of $Z_0$ under the coordinate-power finite quotient $\mathbb P^{20}\to\mathbb P(w_1,\ldots,w_{21})$ is cut out set-theoretically by at most fourteen homogeneous equations. Its complement is covered by fourteen affine opens with affine intersections. By affine cohomological dimension and the Mayer--Vietoris spectral sequence, the complement has no cohomology above degree $20 + 13 = 33$. Poincar\'e duality on the complement and the compact-support exact sequence imply that restriction from $\mathbb P^{20}$ is an isomorphism in degrees at most five. Taking invariants under the finite coordinate-power group and using the normalization homeomorphism yields
\begin{equation}\label{eq:globalcoh}
 H^1(Z,\Q) = 0,\qquad H^2(Z,\Q) = \Q c_1(H).
\end{equation}

\subsection{Local models of the deformation base}\label{subsec:aux-models}
Let $S_{\mathrm{small}}\subset Z$ be the closure of the loci with $\delta = 7$, $m\ge6$, $r\le4$. Its dimension is at most two by the argument above. Outside it the remaining miniversal bases, other than the smooth and Grassmannian cases, are those of the ordinary elliptic seven-fold point and the six graded models in Appendix~\ref{app:mult}. Forgetting the graded markings, their projectivized smooth loci give respectively $\mathcal M_{1,7}$ and
\[
\begin{array}{ccl}
 m&r&\text{signature and component}\\\hline
7&6&\mathbb P\Hm_2(2,0^5)\\
7&5&\mathbb P\Hm_3(4,0^4)^{\mathrm{odd}}\\
7&5&\mathbb P\Hm_3(2,2,0^3)^{\mathrm{odd}}\\
6&6&\mathbb P\Hm_2(1,1,0^4)\\
6&5&\mathbb P\Hm_3(3,1,0^3)\\
6&5&\mathbb P\Hm_3(2,1,1,0^2).
\end{array}
\]
With branches labeled, only the third row requires a relative cubic framing as explained in Appendix~\ref{app:mark}. For any type occurring on a fiber, its reduced local miniversal base is analytically irreducible at the vertex, by the local product description and analytic irreducibility of $B_{\mathrm{red}}$. There is at most one singularity of multiplicity at least six on a genus-seven fiber, so the remaining factors of the local product are smooth. Normalization commutes with a smooth factor. Since all tangent weights are negative, the normalizations of the reduced auxiliary bases are irreducible cones.

\subsection{Negative weights and the filtration identification}\label{app:weights}
We apply the argument of Section~\ref{subsec:radial} to the auxiliary models and the generic rings $R_5,R_6$ of Section~\ref{subsec:multibranch-divisors}. For those with $r\ge5$, use single-branch monomials below the top degree, independent generators of the top hyperplane, and, in the two-odd-conductor case, the coupled generator
\[
 x_0 = t_a^{m_a} + \sqrt{-1}\,t_b^{m_b},\qquad \deg x_0 = \ell/2.
\]
In that case omit $x_0^2$ from the chosen basis of the top hyperplane. These elements generate the conductor monomials as well: on even conductor branches multiply single-branch monomials, and use products of top vectors with different auxiliary supports to isolate a top square; for an ordinary branch this produces its order-two monomial, then multiplication by a top vector gives higher orders. On odd conductor branches of multiplicity one, multiplication of $x_0$ by a top vector supported on that branch and an ordinary branch gives order three there, and successive multiplication by $x_0$ gives all higher orders. On an odd conductor branch of multiplicity two, its order-three monomial and $x_0$ give orders five and six, multiplication by a top vector gives order seven, and products of top vectors give order eight; multiplication by $x_0$ gives the rest.

All generators have weights in $(\ell/2,\ell]$, except the possible $x_0$. Every relation has weight greater than $\ell$: the only possible quadratic term of weight at most $\ell$ is $x_0^2$, which is independent of the chosen top generators.

Take generators $u+v,t^4,t^5,t^6,t^7-u^2$ for $R_5$, and $t^5+u,t^6,t^7,t^8,t^9$ for $R_6$. Products give all conductor monomials: for $R_5$ use $t^4,t^5,t^6,t^7-u^2$ to obtain $t^8,\ldots,t^{11}$ and use $(u+v)(t^7-u^2)$ and $(u+v)^3$ to separate the two cubes. For $R_6$ multiplication by $t^5+u$ gives $t^{11},\ldots,t^{14}$ and by $t^6,\ldots,t^9$ gives $t^{15}$. Subtract it from $(t^5+u)^3$ to get $u^3$. Subsequent products give the higher pure powers. Again the only restrictions in weights at least $\ell/2$ are the coupled line and the top hyperplane, with $x_0^2$ omitted from the top generators.

For a conormal homomorphism of degree $k\ge0$, the same exactness on each affine punctured branch gives a lift, which we may take homogeneous. Its values on generators have positive weights and so are polynomial on the branches. The normalization and ring coincide in weights greater than $\ell$. In the other weights the only remaining conditions are the coupled lowest line (when present) and the top hyperplane. For $k>0$, the coupled lowest degree cannot occur, and at most one single-branch generator on each branch has degree $d_j + k = \ell$. Its top obstruction can be canceled by a tangent derivation $b_i t_i^{1 + k/w_i}\partial_{t_i}$ on that branch (the exponent is integral whenever it is needed). If $x_0$ reaches the top degree, there are no other generators of its degree, and the same adjustment works on either of its branches.

At $k=0$, branch scalings give all linear functionals on the top hyperplane; in the coupled case, first adjust the value on $x_0$ to preserve its leading line. The remaining scalings satisfy $m_a b_a = m_b b_b$; their top functionals annihilate $x_0^2$, and fill the dual of the top hyperplane modulo $x_0^2$, since their kernel is exactly the common grading. The lifts therefore take values in the original ring. This proves $T^1(k) = 0$ for all $k\ge0$ for the ordinary elliptic seven-fold point, the six auxiliary models and $R_5,R_6$.

We next recover the canonical divisor of a completed fiber from its graded ring. Put $D\coloneqq\sum_i(c_i - 2)p_i$ and $D'\coloneqq D + \sum_i p_i$. The prescribed filtration has $F_{\ell - 1} = H^0(D)$ and $F_\ell = H^0(D')$. Up to weight $\ell$, the normalization has dimension $2\delta$ and the ring has colength $\delta$. Its top piece has dimension $r - 1$. Hence $h^0(D) = h$ and $h^0(D') = h + r - 1$, where $h = \delta - r + 1$. Riemann--Roch and duality yield $h^0(\omega_Y(-D)) = 1$ and $h^0(\omega_Y(-D')) = 0$. The leading coefficients of the unique differential annihilate the top residue hyperplane, by the global residue theorem. Its defining vector has no zero coordinates, and the differential has at least one nonzero leading coefficient by the latter vanishing. Thus all its leading coefficients are nonzero. By ampleness every component contains a mark, so the differential is generically nonzero on each component. The resulting injection $\OO_Y\to\omega_Y(-D)$ is an isomorphism by equality of degrees, also for reducible fibers.

We describe the associated graded ring for the smooth and integral one-nodal fibers. For pointed curves with canonical divisor $\sum_i(c_i - 2)p_i$, use the pole-order filtration
\begin{equation}\label{eq:filtration}
 F_k = H^0\left(C,\OO_C\left(\sum_i\lfloor k/w_i\rfloor p_i\right)\right).
\end{equation}
The associated graded embeds via leading principal parts into the direct sum of the branch polynomial rings. Its colength is $h+r-1$. Indeed, for $k$ sufficiently large, Riemann--Roch gives $\dim F_k = 1 - h + \sum_i\lfloor k/w_i\rfloor$, whereas the direct sum has dimension $r + \sum_i\lfloor k/w_i\rfloor$ up to weight $k$. This applies to integral Gorenstein curves as well.

In the elliptic partition signatures the degree-at-most-$\ell/2$ divisor is $\sum_i(m_i - 1)p_i$. It has a single section by Clifford and parity (in genera one and two it has degree zero and one, respectively). Thus no nonconstant homogeneous term of weight at most $\ell/2$ occurs. The top residue relation comes from applying the residue theorem to $f\omega$, for functions $f$ regular away from the marked points; on a nodal curve the residues at the two preimages of a node cancel. Together these conditions describe a ring of colength $\delta = h + r - 1$, so the inclusion is equality.

For the two-odd-conductor cases, the divisor at weight $\ell/2$ is respectively $p_a + p_b$, $2p_a + p_b$, or $p_c + p_a + p_b$ (with $p_c$ the double zero). Riemann--Roch gives two sections. All lower-weight divisors have only one section. The new leading line has nonzero terms on both odd-conductor branches, because subtracting either of those marked points leaves a divisor of degree at most two with one section. In genus three this follows from the absence of a $g^1_2$ in the nonhyperelliptic case; on a hyperelliptic curve of signature $(2,1,1)$ the double zero is a Weierstrass point and the simple zeros form a conjugate pair, so the residual degree-two divisor is not a hyperelliptic fiber. The signature $(3,1)$ is necessarily nonhyperelliptic. The residue theorem applied to $f^2\omega$ gives the isotropic condition on the leading line, and the top relation comes from $f\omega$. The resulting ring has the required colength and hence equals the associated graded. The argument works at any fiber satisfying these same section dimensions, in particular at the nodal plane quartics used below. This gives the filtration description in \cite[Theorems~2.6--2.7]{CY26}, with the graded identification specified next.

\subsection{Graded markings in families}\label{app:mark}
The Rees algebra of \eqref{eq:filtration}, with its associated graded ring identified with the fixed model, gives the polarized deformation correspondence via \cite[Theorem~2.1 and Proposition~2.2]{Stevens25} (cf.\ \cite[Appendix, A.4--A.6]{Looijenga84}). We label the branches and hence the points at infinity. Graded automorphisms fixing the branch labels act on normalization parameters by scalars $\alpha_i$. Preserving the top hyperplane requires
\[
 \alpha_i^{c_i - 1} = \alpha_j^{c_j - 1}\quad\text{for all }i,j.
\]
In the coupled case the further condition is $\alpha_a^{m_a} = \alpha_b^{m_b}$. Modulo the common grading the group is trivial except for $(2,2,0^3)$, when the quotient is $\mu_3$. Indeed, ordinary branches have $c_i-1=1$, so a single higher even zero gives a connected torus. The coupled condition identifies the scalars of two simple zeros. Thus in the cases $(3,1)$ and $(2,1,1)$ we obtain $\alpha_b=\alpha_a^2$ and $\alpha_c^3=\alpha_a^2$, respectively, both defining connected tori. For the two double zeros the relation $\alpha_1^3 = \alpha_2^3$ instead has three components. The ordinary elliptic seven-fold case has just the common grading.

For $R_5$ the scalar conditions are $\alpha^7=\beta^2=\gamma^2$ and $\beta=\gamma$, so $(\alpha,\beta,\gamma)=(z^2,z^7,z^7)$. For $R_6$ they reduce to $\beta=\alpha^5$. In both cases only the common grading remains. Branch permutations in the unlabeled convention are finite quotients. For $R_5$ the interchange of the two simple-zero branches lifts to a graded automorphism (exchange $u,v$ and multiply $t$ by a seventh root of $-1$).

\proofstep{The relative cubic framing in families.}

On the projective stratum of type $(2,2,0^3)$ let $L_i$ be the cotangent line at the $i$th double zero and $\mathcal L$ the differential line. Leading coefficients give isomorphisms $\epsilon_i\colon \mathcal L\xrightarrow{\sim} L_i^{\otimes3}$. Put $\varphi\coloneqq\epsilon_2\epsilon_1^{-1}$. The relative framing is the scheme of isomorphisms
\begin{equation}\label{eq:torsor}
 \theta\colon L_1\xrightarrow{\sim}L_2,\qquad \theta^{\otimes3} = \varphi.
\end{equation}
This defines a finite \'etale $\mu_3$-torsor over the moduli stack, also along the one-nodal locus.

On a reduced family with the prescribed associated graded ring, the dimensions of the pole filtration are constant, so its pieces are locally free and commute with base change. Locally in the \'etale topology choose a differential $\omega$ and cotangent vectors $v_i$ whose $(c_i - 1)$st powers are its leading coefficients. The resulting principal-part coordinates give the normalized top hyperplane; in the coupled case choose the roots to give the prescribed leading line. In the two-double-zero case a relative framing amounts to choosing the roots so that $\theta(v_1) = v_2$. Conversely, the ratio of consecutive pure branch monomials of sufficiently high degree recovers the cotangent vector on each branch from a graded identification.

Thus for the models above the graded identification modulo grading amounts to the relative framing in this case and entails no further choices in the other cases.

More generally, for a fixed singularity as in Section~\ref{sec:three-variations}, the same choice of roots normalizes the top residue hyperplane. Any graded isomorphism fixing the branches acts by scalars with all $\alpha_i^{m_i+1}$ equal. Thus the graded ring in these coordinates takes only finitely many values and is locally constant. The graded markings modulo grading form a torsor under a finite group.

The relative Rees algebra is flat over the product of the parameter base with $\mathbb A^1$, specializes to the marked graded ring at zero, and recovers the completed family by relative Proj. The good-action deformation correspondence therefore gives the indicated identification in families on the smooth and one-nodal loci where the filtration has been computed. For arbitrary completed fibers the same scalar calculation gives finite fibers of the forgetful map to pointed curves, also after normalization.

\subsection{The topology of a graded cone}\label{subsec:cone-top}
Let $C$ be a normal irreducible affine cone with positive grading, and $P\coloneqq\Proj\mathbb C[C]$. Suppose that the projectivization of its regular locus contains a smooth orbifold open $P_{\mathrm{nod}}$ with complement of codimension at least two in $P$, and that $H^1(P_{\mathrm{nod}},\Q) = 0$ and $b_2(P_{\mathrm{nod}})\le1$. If the vertex is singular, the regular part of $C$ is a $\mathbb C^*$-bundle over its projectivization (on the quotient stack). Deleting a set of complex codimension at least two in a smooth orbifold does not change $H^1$ or $H^2$.

The ample rational polarization $\OO_P(1)$ has nonzero class there, as is seen by taking a projective complete-intersection curve avoiding the deleted set. Thus the second cohomology of the projectivized regular locus is generated by this class, and the $\mathbb C^*$-bundle Gysin sequence gives $H^1(C_{\rm reg},\Q) = H^2(C_{\rm reg},\Q) = 0$. By the radial argument in Section~\ref{subsec:radial}, the same vanishing holds locally at the vertex and after taking a product with a smooth germ. For a smooth vertex this is immediate.

\subsection{The auxiliary incidence spaces}\label{subsec:aux-topology}
We compute $H^1(P_{\mathrm{nod}},\Q) = 0$ and $b_2(P_{\mathrm{nod}})\le1$ for the auxiliary projectivized deformation spaces listed above. By the graded marking and filtration identification of Appendices~\ref{app:weights} and~\ref{app:mark}, these are the indicated low-genus strata allowing an integral one-nodal fiber, with the relative cubic framing when required. We may label the points since rational cohomology of a finite quotient is obtained by taking invariants. The complement of $P_{\mathrm{nod}}$ has codimension at least two by \eqref{eq:aux-codim}. The nodal and smooth loci are smooth orbifolds by versality, since ordinary nodes have smooth deformation bases.

For $\mathcal M_{1,7}$, the classical calculation of low-degree cohomology gives $H^1 = H^2 = 0$ (see \cite[Theorem~10]{ArbarelloCornalba09}). The integral one-nodal divisor is irreducible by the rational normalization description. Adding it yields $H^1 = 0$ and $b_2\le1$.

\proofstep{Genus two.}

Use monic equations $y^2 = P_d(x)$ with $(d,n) = (5,5)$ or $(6,4)$, where $n$ is the number of ordinary marks. Allow at most one double root. The zeros lie at infinity and the ordinary marks are distinct smooth points in the affine plane. These models describe all smooth and integral one-nodal genus-two curves in the indicated signatures, since their canonical pencil is the double cover of $\mathbb P^1$. Denote the coefficient incidence space by $I$ and its distinct-$x$ open by $I_0$. The $n$ equations $P_d(x_i) = y_i^2$ are independent linear equations in the lower coefficients when the $x_i$ are distinct, so before excluding the bad fibers $I_0$ is an affine bundle over $\operatorname{Conf}_n(\mathbb A^1)\times\mathbb A^n$. The excluded polynomials (a triple root or two double roots) have codimension at least two in coefficient space, and the marked-point fibers have dimension at most $n$. Requiring a mark to be singular imposes one further condition on the discriminant. Thus the deleted sets have codimension at least two in the incidence space and $H^i(I_0,\Q)\cong H^i(\operatorname{Conf}_n(\mathbb A^1),\Q)$ for $i = 1,2$.

The complement of $I_0$ in $I$ consists of the conjugate-pair divisors $D_{ij}'$ with $x_i = x_j$, $y_i=-y_j\ne0$. Multiple coincidences have codimension at least two (each disjoint pair costs one dimension on a fixed curve, and triple coincidences are impossible). Delete them. Each remaining $D_{ij}'$ is a reduced principal divisor, and interpolation identifies it with an affine bundle over $\operatorname{Conf}_{n - 1}(\mathbb A^1)\times\mathbb C^*\times\mathbb A^{n - 2}$ minus a set of codimension at least two. In particular it is irreducible and the projection to the base diagonal configuration space induces an injection on $H^1$.

Delete the intersections of the diagonals in $\mathbb A^n$, obtaining $B$. The support sequence, since $H^2(B) = 0$, gives an injection
\[
 H^2(\operatorname{Conf}_n(\mathbb A^1),\Q)\longrightarrow
 \bigoplus_{i<j}H^1(\operatorname{Conf}_{n - 1}(\mathbb A^1),\Q)(-1).
\]
Naturality of residue maps for $I\to B$ applies because $x_i - x_j$ vanishes to first order on $D'_{ij}$. The map on the right to the analogous direct sum for the $D'_{ij}$ is injective. Thus the restriction of $H^2(I)$ to $H^2(I_0)$ is zero. Its kernel is generated by the principal divisors $D'_{ij}$, so $H^2(I) = 0$. Similarly the degree-one generators $d\log(x_i - x_j)$ have independent residues, giving $H^1(I) = 0$. All these assertions are unaffected by the codimension-two deletions, since $I$ is smooth (the marks are smooth points of the fibers).

The identity component of the coordinate group $x\mapsto ax + b$, $y\mapsto cy$, $c^2 = a^d$, has a one-dimensional torus and a unipotent radical. For $d = 6$, preserving the two labeled points at infinity requires $c = a^3$. Allowing their exchange only adds a finite quotient. The equivariant cohomology sequence gives $H^1(P_{\mathrm{nod}}) = 0$, $b_2(P_{\mathrm{nod}})\le1$.

\proofstep{Genus three.}

On the nonhyperelliptic open, the canonical model is a plane quartic, also for integral one-nodal curves by the canonical embedding theorem for Gorenstein curves \cite{Rosenlicht52, KleimanMartins09}. For related calculations see \cite{DevkotaLee26}. Here we allow one node and include the relative framing in the case of two double zeros. Place the differential line at infinity and fix the configuration of zeros there. The equation is $F_4(x,y) + F_{\le3}(x,y) = 0$ with prescribed homogeneous top form $F_4$. The full coefficient incidence space for the $n\le4$ ordinary marks is an affine bundle over the configuration space of distinct points in $\mathbb A^2$ by cubic interpolation.

In the coefficient space, two distinct affine singular points impose six independent first-jet conditions: put the points on the $x$-axis, interpolate values and $x$-derivatives by a cubic in $x$, and interpolate $y$-derivatives by $y(a + bx)$. Varying the two points adds four dimensions, leaving codimension at least two. At a non-nodal singularity Hessian degeneracy adds one independent condition to the three first-jet conditions. Adding the marks preserves these bounds since the fibers have dimension at most $n$. Requiring a mark to be singular imposes one further condition on the discriminant. Nonintegral quartics that are smooth at infinity and have at most one ordinary node cannot occur, by B\'ezout.

At each multiple root of the top form, one cubic coefficient is required to be nonzero to ensure smoothness there. The affine coordinate group preserving the configuration at infinity acts by independent characters on these coefficients. For $(4),(3,1),(2,2),(2,1,1)$ the respective torus ranks are $2,2,2,1$, and the numbers of independent characters are $1,1,2,1$. For example in the $(2,2)$ case $F_4 = x^2y^2$, the coefficients $A,B$ of $x^3,y^3$ transform by $d^2/a,a^2/d$ under $(x,y)\mapsto(ax,dy)$. The relative framing in \eqref{eq:torsor} has the explicit equation
\begin{equation}\label{eq:cubic}
 u^3 = A/B.
\end{equation}
Indeed, at the first infinity point use $X = 1$, $v = Y/X$, $z = Z/X$: the curve satisfies $z=-v^2/A + O(v^3)$ and the leading coefficient of the differential is $-A^{-2}$, with analogous expression a nonzero constant times $B^{-2}$ at the other point. Taking a suitable power or inverse of the cube root gives \eqref{eq:cubic}. Hence the two independent characters in the framed case are those of $u,B$ (namely $d/a,a^2/d$).

Normalize the required nonzero coefficients to one (in the framed case use $u,B$). The coordinate group surjects onto the torus of these coefficients, so it suffices to take the quotient of the slice by the smooth kernel. The preceding codimension estimates pass to the slice because locally after a smooth base change the coefficient map is a product with the torus. With the chosen coefficients fixed, quadratic interpolation suffices for at most four distinct ordinary marks unless four are collinear. That exceptional configuration has codimension two in the original incidence space by cubic interpolation. By invariance it also has codimension two in the slice. Before the bad fibers are excluded, the slice over the allowed configurations is an affine bundle. The exclusions remove sets of codimension at least two in its total space. This configuration space has $H^1 = H^2 = 0$ (diagonals in affine space have codimension two). Equivariant cohomology yields $H^1 = 0$ and $b_2\le1,1,0,0$, respectively, for the nonhyperelliptic opens.

The last two cases require adding a hyperelliptic divisor. On smooth curves it is irreducible, parametrized by a hyperelliptic curve with two Weierstrass points for $(2,2)^{\rm odd}$, or with a Weierstrass point and a conjugate pair for $(2,1,1)$, and ordinary marks. For the framed $(2,2)$ case use $y^2 = f_7(x)$ monic with $f_7(0) = 0$, zeros over $0,\infty$, and differential $x\,dx/y$. Using parameters $y$ at zero and $y/x^4$ at infinity, the leading coefficients are $2/f'_7(0)^2$ and a nonzero constant. The framing is therefore obtained by adjoining a cube root of $f'_7(0)^2$ up to inversion and a nonzero constant. This is irreducible over the coefficient field since $f'_7(0)$ is an independent coefficient. Adding ordinary marks preserves irreducibility since the generic configuration fiber is geometrically integral.

For nodal hyperelliptic curves the normalization is a genus-two hyperelliptic curve with one conjugate pair glued. Their dimensions are at most $3 + 1 + 3 = 7$ and $3 + 1 + 1 + 2 = 7$, respectively (choice of the pair of simple zeros adds one dimension in the second case). The dimension of the auxiliary spaces is nine, so these subsets do not affect $H^1,H^2$. Adding the one irreducible smooth hyperelliptic divisor thus adds at most one generator to $H^2$ and cannot add to $H^1$. This proves the desired bounds for all four cases.

\subsection{The low-degree cohomology of the regular open}
Put $Z^\circ=Z\setminus S_{\mathrm{small}}$. Identify $Z$ topologically with $Z_0$ via normalization, and let $\widehat Z,\widehat S$ be the reduced inverse images of $Z_0,S_{\mathrm{small}}$ in $\mathbb P^{20}$ under the finite quotient map. On affine charts the local cohomological dimension of $\widehat Z$ is at most fourteen in a smooth twenty-dimensional ambient variety. By \cite[Theorem~1 and (1.1.2)]{RSW}, its rectified rational homological depth is at least six. Choose a Whitney stratification adapted to $\widehat S$. For the inclusion $i_T$ of any stratum $T\subset\widehat S$, the cosupport condition reads
\[
 \mathcal H^j(i_T^!\Q_{\widehat Z}) = 0\qquad(j<6 - \dim T).
\]
Since $\dim\widehat S\le2$, each stratum has vanishing support cohomology in degrees below four. Filtering $\widehat S$ by closed unions of strata and using the support exact sequences gives $H^i_{\widehat S}(\widehat Z,\Q) = 0$ for $i<4$. Finite-group invariants and the normalization homeomorphism transfer the vanishing to $Z$. Hence
\[
 H^1(Z^\circ,\Q) = 0,\qquad H^2(Z^\circ,\Q) = \Q c_1(H).
\]
Let $M$ denote the coarse space of the smooth locus of the normalized weighted quotient stack over $Z^\circ$, with inclusion $j$. The local vanishing of $H^1,H^2$ on the regular locus follows from Sections~\ref{subsec:radial}, \ref{subsec:cone-top} and~\ref{subsec:aux-topology}. The local analytic product description applies before taking the weighted quotient. A chart defined by a nonzero homogeneous coordinate of weight $d$ has a finite cover given by setting that coordinate to one. After adjoining a $\mathbb C^*$ factor the cover is finite \'etale over the open of the affine cone. Local regular loci correspond, and rational invariants under the finite chart group preserve the vanishing. Normality gives $R^0j_*\Q = \Q$, while the local results give $R^1j_*\Q = R^2j_*\Q = 0$. The low-degree Leray sequence therefore yields
\[
 H^1(M,\Q) = 0,\qquad H^2(M,\Q) = \Q c_1(H).
\]
By Proposition~\ref{prop:dim}, $Z_2$ is obtained from $M$ by deleting loci of codimension at least three. It is contained in $M$ because the local deformation bases of nodes and cusps are smooth. Thus restriction gives $H^1(Z_2,\Q) = 0$ and $H^2(Z_2,\Q) = \Q c_1(H)$, as claimed.

\section{Geometry and topology of the discriminant}\label{app:discriminant}
\subsection{Nodal fibers and monodromy}
For $g=6,7$ let $(Y,p)$ be an integral curve with $k=1,2$ nodes and $\omega_Y\simeq\OO_Y((2g-2)p)$. Normalize $Y$ and label the $k$ pairs of preimages and the points in each pair. The resulting differential belongs to
\[
 \mathbb P\Hm_{g - k}(2g - 2\mid - 1,-1\mid\cdots\mid - 1,-1),
\]
where the two residues in each pair are opposite. Conversely, gluing the paired poles gives a section of $\omega_Y$ with divisor $(2g-2)p$. The theta characteristic $\OO_Y((g-1)p)$ extends over the smoothing obtained by gluing cylinders at the paired poles. By invariance of parity \cite[Theorem~1.10]{Harris82}, its parity agrees with that in \cite[Section~5.3]{Boissy15} for one node and \cite[Definition~1.5 and Theorem~1.6]{LeeWong25} for two nodes.

As in Section~\ref{sec:picard-seven}, the generic semigroup is given by $h^0(Y,(g-1)p)=1$ for odd spin and $h^0(Y,(g-2)p)=1$ for even spin. In the latter case parity gives $h^0(Y,(g-1)p)=2$. These open conditions exclude the hyperelliptic components. Indeed the involution exchanges the poles in each pair by \cite{Boissy15} and \cite[Definition~1.3 and Theorem~1.4]{LeeWong25}, so a degree-two function with sole pole at $p$ would descend to $Y$, contrary to gap two.

For one node the nonhyperelliptic locus of fixed parity with unordered poles is irreducible by \cite[Theorem~1.2 and Section~5.3]{Boissy15}. For two nodes it is irreducible even with all four poles labeled by \cite[Theorem~1.6]{LeeWong25}.

The relative Rees construction of Appendix~\ref{app:mark} identifies the corresponding open loci, modulo the appropriate permutations, with the nodal loci in $Z$. Indeed, in a family with fixed semigroup the associated graded pole filtration has piece $L_p^{-a}$ for $a\in\Gamma$ and zero otherwise, and a cotangent framing identifies it with the semigroup algebra. Gluing and relative normalization are inverse on the equisingular loci with labeled node preimages. The deformation base is smooth at nodal parameters by versality, and the nodal fibers admit smoothings in $T$. Thus normalization of the base preserves the nodal loci and their node-label covers.

In particular the one-node locus is irreducible. For two nodes, quotienting only by the swaps within each pair leaves the nodes ordered. The resulting double cover of the two-node locus $T_2$ is connected if nonempty. Hence for its sign local system $\mathcal L$ we have
\begin{equation}\label{eq:sign-seven}
 H^0(T_2,\mathcal L) = 0.
\end{equation}

\subsection{Unirationality of the one-node normalization}
For $g=6$ the normalization has genus five and the nonhyperelliptic components of $\mathbb P\Hm_5(10,-1,-1)$ are unirational by \cite[Theorem~1.1]{CarascaRobu26}. For $g=7$ we parametrize the genus-six normalizations by plane sextics with four nodes. See also \cite{Barros18,CarascaRobu26} for related plane curve constructions.
\begin{proposition}\label{prop:unirational-seven-boundary}
Both nonhyperelliptic spin components of $\mathbb P\Hm_6(12,-1,-1)$ with the two poles unordered are unirational, where parity is taken after gluing the poles.
\end{proposition}
\begin{proof}
Take a smooth plane quartic $E$, set $L\coloneqq\OO_E(1) = K_E$, and choose a theta characteristic $\theta$ of either parity. Since $E$ is nonhyperelliptic, $h^0(E,\theta)$ is zero or one according to its parity. Choose a general $p\in E$ with $h^0(E,\theta - p) = 0$ such that $L + \theta - 6p\notin E - E\subset\operatorname{Pic}^0(E)$. The difference map $E\times E\to\operatorname{Pic}^0(E)$ is injective off the diagonal since $E$ has no degree-two pencil. If the second condition failed for general $p$, we would therefore obtain rational maps $a,b\colon E\to E$ with $a(p) - b(p)\sim L + \theta - 6p$. These extend to morphisms, each constant or an automorphism by Riemann--Hurwitz. Their induced maps on the Jacobian would satisfy $a_*-b_*=-6\,\mathrm{id}$, impossible since an automorphism has operator norm one for the Hermitian norm given by the principal polarization.

Since $2L+\theta-6p$ has degree four and is not linearly equivalent to $L$, it gives a pencil by Riemann--Roch. It has no base point, since a base point $a$ would imply $2L + \theta - 6p - a\sim L - b$ for some $b\in E$, by Riemann--Roch in degree three. For the same reason no member has three collinear points. Choose a general member $D$ consisting of four distinct points, avoiding $p$, and a general line $\ell$ avoiding $D$ and $p$.

\proofstep{Construction of the genus-six curves.}

As $2D + 12p\sim5L$, consider plane sextics $C_0$ with four prescribed nodes at $D$ and restriction
\[
 C_0\cdot E = 12p + 2D + \ell|_E.
\]
Fix a section on $E$ with this zero divisor. It lifts to a sextic $f_0$ by surjectivity of restriction, and all lifts have the form $f_0+e\,g$, where $e$ defines $E$ and $g$ is a quadratic form. At the four points of $D$ the tangential derivatives already vanish. Vanishing of the normal derivatives imposes four independent linear conditions on $g$ by interpolation, leaving an affine plane of lifts.

Blow up $D$ to obtain a del Pezzo surface $S$ of degree five. Write $h,e_i$ for the line and exceptional classes and $\widetilde E$ for the transform of $E$. The sextics have class $C=6h-2\sum e_i=-2K_S$ on $S$ and vary by $\widetilde E$ times the basepoint-free conic pencil $|A|$, where $A=2h-\sum e_i$. Hence Bertini applies away from $\widetilde E$. The fixed intersection with $\widetilde E$ is $12p+R$, where $R=E\cap\ell$. It is simple along $R$, and the normal derivative at $p$ can be made nonzero by basepoint freeness. Thus a general member is smooth, connected by ampleness and of genus six by adjunction.

On each exceptional curve $e_i$ the pencil $|A|$ restricts to the complete linear system of degree one. Any lift singular at $D$ gives a section nonzero at $\widetilde E\cap e_i$ since the prescribed intersection with $E$ has multiplicity exactly two at the corresponding point. Thus the restrictions span the complete linear system of degree two on $e_i$. A general member meets each $e_i$ in two distinct points, so its plane image has precisely the four prescribed ordinary nodes.

On $\ell$, the four intersections $R$ are fixed and the residual quadratics vary in an affine plane in the space of binary quadratics. Indeed the restriction of the conic pencil to $\ell$ is injective, since a conic containing $\ell$ cannot pass through all four noncollinear points off $\ell$. The quadratic discriminant cone contains no affine plane of dimension two, and the residual polynomial can be made nonzero at each point of $R$ by basepoint freeness. Hence a general member has two distinct residual points $q,r$ off $R$. We have on $C$
\[
 \widetilde E|_C = 12p + R,\qquad \ell|_C = q + r + R,\qquad \widetilde E - \ell\sim - K_S,
\]
so $K_C\sim12p - q - r$.

\proofstep{Spin parity and the generic semigroup.}

The canonical sections on $C$ are represented by cubics through the four nodes. Restriction of these cubics to $E$ gives an isomorphism $H^0(C,K_C)\simeq H^0(E,3L - D)$ since both spaces have dimension six and no nonzero cubic vanishes identically on the quartic. The contact order twelve at $p$ identifies the vanishing filtrations through order six. Since $3L - D\sim\theta + 6p$, Riemann--Roch on $C$ and $E$ gives
\[
 h^0(C,6p) = 1 + h^0(E,\theta),\qquad
 h^0(C,5p) = h^0(E,\theta + p) = 1 + h^0(E,\theta - p) = 1.
\]
Let $\omega$ be the differential with divisor $12p-q-r$. For $f\in H^0(C,ap)$ with $a\le12$, the only possible poles of $f\omega$ are $q,r$. Since the residues of $\omega$ there are opposite and nonzero, the residue theorem gives $f(q)=f(r)$. Thus $h^0(Y,ap)=h^0(C,ap)$ after gluing. The displayed formulas give the generic odd semigroup for even $\theta$ and the generic even semigroup for odd $\theta$.

\proofstep{Dominance.}

The parameters $E,\theta,p,D,\ell,C_0$ have dimensions $14,0,1,1,2,2$ respectively, a total of twenty, or twelve modulo $\operatorname{PGL}_3$. On $S$, $K_C - h|_C = A|_C$ is a basepoint-free degree-four pencil. The canonical map of $C$ is an embedding induced by the anticanonical embedding of $S$, so Clifford's theorem gives $h^0(A|_C) = 2$ and Riemann--Roch gives $h^0(h|_C) = 3$. The kernel of the Petri map for $h|_C$ is $H^0(C,(h - A)|_C)$ by the pencil trick. Set $B\coloneqq h - A=-h + \sum e_i$. Then $H^0(S,B) = 0$ and Serre duality gives $H^1(S,B-C)=H^1(S,2A)^*=0$, where the last vanishing follows from the conic fibration. Thus the Petri map is an isomorphism.

Every plane model in this construction determines an isolated point of $W^2_6(C)$, so there are finitely many such models up to projective equivalence. For a fixed model and pointed curve, $\ell$ is determined by $q,r$. Its residual divisor $R = \ell|_C - q - r$ is then fixed. The curve $\widetilde E$ is determined by its restriction $12p + R$ on $C$, since $H^0(S,\OO_S(\widetilde E - C)) = 0$. Then $\theta$ is determined as well. The fibers modulo projective equivalence are finite. The target component has dimension twelve and is irreducible by \cite[Theorem~1.2 and Section~5.3]{Boissy15}, so the family dominates it.

\proofstep{Rational parameter spaces.}

The auxiliary quartics with ineffective theta characteristic have a rational dominating parameter space by \cite[Proposition~4.2]{Beauville00}. Indeed, write $E$ as the determinant of a symmetric $4\times4$ matrix of linear forms, with $\theta$ given by its cokernel in the appropriate twist. Fix $p$ by projective coordinates. The condition that the matrix at $p$ have rank three gives a rational parameter space (on a dense chart use a nonsingular principal $3\times3$ block and the Schur complement), with the other two coefficient matrices arbitrary.

For an odd theta characteristic, use its bitangent line instead. Fix an ordinary bitangent $Z = 0$ with contact points $[1:0:0],[0:1:0]$, and fix $p=[0:0:1]$ off it by projective coordinates. Quartics with these data have equations $X^2Y^2 + ZG_3(X,Y,Z) = 0$, where $G_3$ is a cubic with $G_3(0,0,1) = 0$. Their smooth open gives a rational dominating parameter space for the quartics with odd theta characteristic and a marked point. In both constructions the line bundle $\theta$ is defined in the family. Over the respective open the choices of $D$ and $\ell$ are projective bundles and the choice of sextic is an affine bundle of rank two. The resulting rational parameter space dominates the constructed family. This proves unirationality of the locus with unordered residual points.
\end{proof}

\subsection{Support cohomology}\label{subsec:support-seven}
Let $F$ be the unique prime boundary divisor in $Z$ and $\widetilde F$ its normalization. The one-node open is dense, and the preceding unirationality results show that $F$ is unirational. By local versality a fiber with a cusp or two nodes is a limit of one-nodal fibers, so $F_2=Z_2\setminus U=F\cap Z_2$. Its normalization $\widetilde F_2$ is a smooth orbifold by the local nodal and cuspidal discriminant models. Since $Z\setminus Z_2$ has codimension at least three, $\widetilde F\setminus\widetilde F_2$ has codimension at least two.

We have $H^1(\widetilde F_2,\Q) = 0$. Indeed, take a projective resolution of $\widetilde F$ that is an isomorphism over the smooth part of $\widetilde F_2$ (discarding its coarse quotient-singular locus does not change rational $H^1$, by codimension-two purity on the smooth finite charts and rational invariants). The resolution is unirational and hence has zero $H^1$. The complement of this open has only exceptional divisors, together with possibly higher-codimension sets. The exceptional divisors have independent classes. Indeed, a combination with class zero and its negative are both relatively nef, so the negativity lemma forces the combination to be zero. The degree-one localization sequence then proves the vanishing.

Let $\nu\colon \widetilde F_2\to F_2$ be normalization. Over the one-node and cusp loci it is a homeomorphism. Over the two-node locus $T_2$ it separates the two local branches, with sign local system $\mathcal L$ (cf. the sign representations in the boundary calculation of \cite[proof of Theorem~10]{ArbarelloCornalba09}). Thus there is an exact sequence of rational sheaves
\[
 0\longrightarrow\Q_{F_2}\longrightarrow\nu_*\Q_{\widetilde F_2}
 \longrightarrow i_*\mathcal L\longrightarrow0,
\]
where $i\colon T_2\hookrightarrow F_2$ is closed since a cusp deforms to at most one node. We take the sign local system on the orbifold, where ordering the nodes gives a double cover. The sequence is exact on orbifold charts and descends to the coarse space by taking rational invariants. Dualizing and using properness of $\nu$ gives the corresponding sequence in Borel--Moore homology. By duality on $Z_2,\widetilde F_2$ and $T_2$ we obtain
\[
 H^1(\widetilde F_2,\Q)(-1)\longrightarrow H^3_{F_2}(Z_2,\Q)
 \longrightarrow H^0(T_2,\mathcal L)(-2).
\]
The first group vanishes by unirationality as just explained, and the last by \eqref{eq:sign-seven}. Consequently $H^3_{F_2}(Z_2,\Q) = 0$, as used in Proposition~\ref{prop:seven-coh}.

\addtocontents{toc}{\protect\hidebackmatterpages}
\addtocontents{toc}{\protect\setcounter{tocdepth}{1}}

\end{document}